\documentclass{amsart}
\usepackage{mathtools,amssymb}
\usepackage{bm}
\usepackage{color}
\usepackage{graphicx}
\usepackage{cite}
\usepackage[normalem]{ulem}
\definecolor{AMSSblue}{cmyk}{0.94,0.75,0.1,0}
\definecolor{AMSSgreen}{RGB}{0, 127, 0}
\definecolor{AMSSyellow}{RGB}{240,140,0}
\definecolor{AMSSred}{RGB}{210, 26, 66}

\usepackage[colorlinks,linkcolor=AMSSred,anchorcolor=AMSSred,citecolor=AMSSgreen,urlcolor=blue]{hyperref}
\newtheorem{theorem}{Theorem}[section]
\newtheorem{lemma}[theorem]{Lemma}
\newtheorem{proposition}[theorem]{Proposition}
\newtheorem{corollary}[theorem]{Corollary}

\theoremstyle{definition}
\newtheorem{definition}[theorem]{Definition}

\theoremstyle{remark}
\newtheorem{remark}[theorem]{Remark}

\numberwithin{equation}{section}

\newcounter{As}[section]
\renewcommand{\theAs}{\textbf{A\arabic{As}}}
\newcommand{\Assumption}[1][]{\noindent\refstepcounter{As}(\theAs)}

\newcounter{St}[section]
\renewcommand{\theSt}{\textit{Step \arabic{St}}}
\newcommand{\Step}[1][]{\noindent\refstepcounter{St}\theSt.}

\newcommand{\Tf}{{\rm Tf}}
\newcommand{\fa}{{\mathfrak{A}}}

\newcommand{\dd}{\;{\rm d}}
\newcommand{\f}{{{}^\flat}}

\newcommand{\LL}{{\mathcal{L}}}

\newcommand{\QQ}{{\mathcal{Q}}}
\newcommand{\RR}{{\mathcal{R}}}

\newcommand{\I}{{\mathbb{I}}}
\newcommand{\di}{{\,\rm div\,}}
\newcommand{\curl}{{\,\rm curl\,}}

\newcommand{\qq}{{\mathfrak{q}}}
\newcommand{\re}{{\mathfrak{Re}}}

\allowdisplaybreaks[4]

\newcommand{\ubar}{\overline{\bm u}}
\newcommand{\Pbar}{\overline{P}}
\newcommand{\Up}{{u_{\rm P}}}
\newcommand{\ep}{\epsilon}
\newcommand{\R}{\mathbb{R}}

\newcommand{\util}{\widetilde{\bm u}}
\newcommand{\uha}{{\hat{\bm u}}}
\newcommand{\ufa}{{ \mathfrak{\bm u}}}
\newcommand{\phitil}{\widetilde{\varphi}}
\newcommand{\Ftil}{\widetilde{\bm F}}
\newcommand{\gtil}{\widetilde{g}}
\newcommand{\pt}{\partial}

\begin{document}
	
	\title[Low Mach Number Limit of Poiseuille-Type Flows]{On the Low Mach Number Limit of Steady Poiseuille-Type Flows in a Rectangular Channel}

	\author{Tuowei Chen}
	\address{School of Mathematics, South China University of Technology, 510640 Guangzhou, P. R. China;}
	\email{chentuowei@scut.edu.cn}

	
	\author{Qiangchang Ju}
	\address{Institute of Applied Physics and Computational Mathematics, 100088 Beijing, P. R. China;}
	\email{ju\_qiangchang@iapcm.ac.cn}

	\author{Yun Pu}
	\address{Academy of Mathematics and Systems Science, Chinese Academy of Sciences, Beijing 100190, China}
	\email{ypu@amss.ac.cn}
	
	
	\date{\today}
	
	
	\begin{abstract}
We study the low Mach number limit of strong solutions to the steady compressible Navier-Stokes equations
without external forces near incompressible Poiseuille-type flows.
The fluid is confined to a two-dimensional rectangular channel, with Mach number dependent perturbations of the
velocity and density imposed at the inlet, and a slip-type boundary condition prescribed on the channel walls. For low Reynolds and Mach numbers, we establish the existence and uniqueness of strong solutions, together with their convergence to the incompressible Poiseuille-type flow with explicit rates. The justification of the low Mach number limit relies on a high-order expansion in the Mach number combined with uniform regularity estimates. In particular, our results rigorously prove the physical observation that the pressure gradient driving the incompressible Poiseuille-type flow arises from the second-order density correction in the compressible flow.
\end{abstract}

\maketitle

    	\section{Introduction}
The low Mach number limit serves as a fundamental bridge connecting the compressible and incompressible fluid systems, and its rigorous justification is a central problem in the mathematical theory of compressible fluids. This paper is concerned with the asymptotic behavior of pressure-driven viscous compressible fluid flows in the low Mach number regime.
Specifically, this paper focuses on steady Poiseuille-type flows restricted on a two-dimensional rectangular channel, with a Mach-number-dependent perturbation imposed at the inlet.  
The governing equations are the two-dimensional dimensionless steady isothermal compressible Navier-Stokes equations without external forcing,
    \begin{equation}
		\label{eq-3DCNS}
		\left\{\begin{aligned}
			&\di (\rho \bm U)=0,\\
			&\di(\rho\bm U\otimes \bm U)+\frac{1}{\ep^2}\nabla P(\rho) =\di \mathbb{T},
		\end{aligned}\right.\qquad \text{in }\Omega,
	\end{equation}
    where \[\Omega=(0,1)\times (-1,1),\]
    $\rho$ is the density, $\bm U = (\bm U^{(1)}, \bm U^{(2)})$ is the velocity field, and $P$ is the pressure. The equation of state is $P(\rho)=\rho$, $\ep$ is the Mach number, and the viscosity stress tensor $\mathbb{T}$ is defined as
    	\begin{equation*}
		\mathbb{T}=2\mu \mathbb{D}(\bm U)+\nu \di \bm U \I, \quad \mathbb{D}(\bm U)=\frac{\nabla \bm U+\nabla \bm U^\top}{2}.
	\end{equation*} 
	In the above equations, $\I$ is the identity matrix, and \(\mu\) is the dynamic viscosity coefficient satisfying $\mu=1/\re$, where $\re$ denotes the Reynolds number. It is assumed that $\mu>0$ and $\mu+\nu\geq0$. 

The system \eqref{eq-3DCNS} is supplemented with the following boundary conditions.
On the channel walls
\begin{equation*}
    \Sigma_0 := \{(x_1, x_2) \in \partial\Omega : x_2 = -1 \text{ or } x_2 = 1\},
\end{equation*}
we impose the slip boundary condition with the tangential friction prescribed by the reference profile
\begin{equation}\label{eq-boundary-condition-sigma-0}
    \begin{aligned}
  \bm n \cdot\bm U=0,\qquad	\bm n \cdot\mathbb{T}(\bm U)\cdot\bm \tau+\alpha\bm u_0\cdot \bm \tau={}&  0,& &\text{on }\Sigma_0,
    \end{aligned}
\end{equation}
where \(\bm n\) is the unit outward normal, \(\bm \tau\) is the unit tangent vector on \(\Sigma_0\), \(\alpha \ge 0\) is the slip coefficient, and $\bm u_0$ is the reference Poiseuille profile defined in \eqref{eq-poi} below. For \(\alpha=0\), \eqref{eq-boundary-condition-sigma-0} reduces to the free-slip condition \(\bm n \cdot\mathbb{T}(\bm U)\cdot\bm \tau=0\); if the friction term $\alpha\bm u_0\cdot \bm \tau$ were evaluated at the solution \(\bm U\) itself, \eqref{eq-boundary-condition-sigma-0} would be the Navier-slip condition. On the inlet 
\begin{equation*}
    \Sigma_1 := \{(x_1, x_2) \in \partial\Omega : x_1 = 0\},
\end{equation*}
we consider the inflow boundary condition,
\begin{equation}\label{eq-incoming-density-condition}
   \bm U = \bm U_{b,1}, \qquad \rho = \rho_{\text{in}}, \quad \text{on } \Sigma_1,
\end{equation}
while on the outlet
\begin{equation*}
    \Sigma_2 := \{(x_1, x_2) \in \partial\Omega : x_1 = 1\},
\end{equation*}
we prescribe the Dirichlet condition
\begin{equation}\label{eq-boundary-condition-sigma-i}
   \bm U = \bm U_{b,2}, \quad \text{on } \Sigma_2.
\end{equation}
In the above equations, $\bm U_{b,1}$, $\bm U_{b,2}$, $\rho_{\text{in}}$ are given functions. 
    
As in \cite{MuchaPiasecki2014}, a Poiseuille-type flow $(\bm u_0,\Pbar)$ is given by
    	\begin{equation}\label{eq-poi}
			\bm u_0=(\Up(x_2),0)^\top,\qquad
			\Pbar=\frac{3\mu\alpha{\rm Tf}}{2(3\mu+\alpha)}\cdot (2-x_1),
		\end{equation}
        where
    \begin{equation}\label{eq-poi-up}
		\Up(x_2)=\frac{3{\rm Tf}}{4(3\mu+\alpha)}(2\mu+\alpha-\alpha{x_2}^2),
	\end{equation}
    and $\rm Tf>0$ is a constant describing the total flux.

	 A direct computation shows that 
    \begin{equation*}
		\int_{-1}^1 \Up\dd x_2={\rm Tf},
	\end{equation*}
    and $(\bm u_0,\Pbar)$ is an exact solution to the steady incompressible Navier-Stokes equations with the Navier-slip boundary conditions in an infinite two-dimensional channel,
	\begin{equation}\label{eq-Poiseuille}
			\begin{aligned}
				(\bm u_0\cdot\nabla )\bm u_0-\mu\Delta \bm u_0+\nabla \Pbar={}&\bm 0,& &\text{in }\R\times (-1,1),\\
				\bm n \cdot\mathbb{T}(\bm u_0)\cdot\bm \tau+\alpha\bm u_0\cdot \bm \tau ={}& 0,& &\text{on }\R\times \{-1,\,1\},\\
				\bm n \cdot\bm u_0={}&  0,& &\text{on }\R\times\{-1,\,1\}.
			\end{aligned}
		\end{equation}
        
		\medskip

\subsection{Related work}
For the initial-boundary value problem of the compressible Navier-Stokes equations, the low Mach number limit of global weak solutions have been studied extensively in the literature. Lions and Masmoudi \cite{LionsMasmoudi1998} proved the low Mach number limit for global weak solutions of the compressible isentropic Navier-Stokes equations in periodic and whole-space settings, and also for bounded smooth domains with slip-type boundary conditions. Desjardins, Grenier, Lions and Masmoudi~\cite{DesjardinsGrenierLionsMasmoudi1999} justified the low Mach number limit for global weak solutions of the compressible isentropic Navier-Stokes equations in a bounded domain with Dirichlet boundary conditions. 
For the Navier-Stokes-Fourier system in a periodic box, Feireisl and Novotn\'y~\cite{FeireislNovotny2007} proved the low Mach number limit of weak solutions on an arbitrary time interval. Recently, Bella, Feireisl and Oschmann~\cite{BellaFeireislOschmann2023} studied the low Mach and low Froude number limit of the compressible Navier-Stokes-Fourier system between two parallel plates and heated from the bottom. Further results on the low Mach number limit of weak solutions can be found in~\cite{BucurFeireisl2009,FeireislFriedmann2012,WroblewskaKaminska2023,BasaricChaudhuri2024} and the references therein.

The low Mach number limit problem has also received substantial attention in the framework of strong solutions. For the isentropic Navier-Stokes equations in a bounded domain with slip boundary conditions, Ou~\cite{Ou2009} and Ou and Yang~\cite{OuYang2022} proved the incompressible limit of strong solutions for well-prepared data and ill-prepared data, respectively. 
Masmoudi, Rousset and Sun~\cite{MasmoudiRoussetSun2022} established uniform regularity estimates with respect to the Mach number for the isentropic Navier-Stokes equations in smooth bounded domains with Navier-slip conditions in the general case of ill-prepared initial data. 
Jiang and Ou~\cite{JiangOu2011} proved the incompressible limit for the non-isentropic compressible Navier-Stokes system with zero heat conductivity in a bounded domain with no-slip boundary conditions and well-prepared initial data. Ju and Ou~\cite{JuOu2022} justified the low Mach number limit for full compressible Navier-Stokes equations with large temperature variations under a vorticity-slip boundary condition. In a recent paper, this result was extended to the case with no-slip boundary conditions by Gu, Jiang, Ju and Ou~\cite{GuJiangJuOu2026}. It is worth noting that all the strong-solution results mentioned above~\cite{Ou2009,OuYang2022,MasmoudiRoussetSun2022,JiangOu2011,JuOu2022,GuJiangJuOu2026} concern Mach-number-dependent perturbations around a background state with zero velocity and constant density, whereas Chen and Ju~\cite{ChenJu2025,ChenJu2026} established the low Mach number limit for strong solutions to the full compressible Navier-Stokes equations around the Couette flow in finite and infinite channels.

We also mention some related results on the hydrodynamic stability of incompressible shear flows. For the Poiseuille flow, Chen, Wei and Zhang~\cite{ChenWeiZhang2023} proved the linear stability of the pipe Poiseuille flow at high Reynolds numbers. Coti Zelati, Elgindi, and Widmayer~\cite{CotiZelatiElgindiWidmayer2020} proved enhanced dissipation for perturbations near the Poiseuille flow. For the two-dimensional plane Poiseuille flow with Navier-slip boundary conditions, Ding and Lin~\cite{DingLin2022} obtained enhanced dissipation and the transition threshold, and later improved the threshold in~\cite{DingLin2025}. More recently, Chen, Ding, Lin and Zhang~\cite{ChenDingLinZhang2026} established the nonlinear stability of the three-dimensional plane Poiseuille flow in a finite channel.
In contrast to the pressure-driven Poiseuille flow, the Couette flow, which is driven by the relative motion of the boundaries, has also been intensively studied in the incompressible setting. 
Bedrossian, Germain and Masmoudi~\cite{BedrossianGermainMasmoudi2017} proved the stability threshold for the three-dimensional Couette flow in Sobolev regularity.
Additional progress on the incompressible Couette flow can be found in \cite{BedrossianGermainMasmoudi2020, BedrossianGermainMasmoudi2022,ChenLiWeiZhang2020,WeiZhang2021,WeiZhang2026,ChenLiMiao2026CMP,ChenLiMiao2026JLMS} and the references therein.

For compressible flows around incompressible shear flows, Kagei, Nagafuchi, and Sudou~\cite{KageiNagafuchiSudou2010,KageiNagafuchiSudou2010Correction} derived decay estimates for the linearized compressible Navier-Stokes equations around a Poiseuille-type flow when both the Reynolds and Mach numbers are small. For related compressible parallel flows, Kagei~\cite{Kagei2011a,Kagei2011b,Kagei2012} obtained asymptotic stability results in the low Reynolds and Mach numbers regime, while Li and Zhang~\cite{LiZhang2017} extended these results to incorporate the effects of slip boundaries. In the high-Reynolds-number regime, the linear stability of compressible Couette flow was established by Antonelli, Dolce and Marcati~\cite{AntonelliDolceMarcati2021} and Zeng, Zhang and Zi~\cite{ZengZhangZi2022}, and subsequently, Huang, Li, and Xu~\cite{HuangLiXu2026} and Li, Wang and Zhang~\cite{LiWangZhang2026} proved the nonlinear stability in the two-dimensional periodic channel \(\mathbb{T} \times \mathbb{R}\). On the other hand, Kagei and Nishida~\cite{KageiNishida2015,KageiNishida2018} showed instability of plane Poiseuille flow in suitable larger-Mach-number regimes and studied the bifurcation of traveling waves.

In the stationary setting, Valli~\cite{Valli1983} constrcted strong solutions to the compressible Navier-Stokes equations in a bounded domain with sufficiently regular boundary, provided that the external force is small. For channel- and pipe-type domains with inhomogeneous inflow-outflow boundary data, Kweon and Kellogg~\cite{KweonKellogg1997} showed the existence of strong solutions. Nazarov, Novotn\'y and Pileckas~\cite{NazarovNovotnyPileckas1996} studied the compressible Navier-Stokes equations in plane domains with corners. Kweon and Kellogg~\cite{KweonKellogg2004} investigated the regularity of solutions to the non-isentropic compressible Navier-Stokes equations on a polygon. Guo, Jiang, and Zhou~\cite{GuoJiangZhou2015} proved the existence of strong solutions to the steady isentropic problem near a uniform flow in a two-dimensional finite channel. Mucha and Piasecki~\cite{MuchaPiasecki2014} studied the stability of Poiseuille-type flows governed by the steady compressible Navier-Stokes equations in a three-dimensional finite pipe-like domain. 

For steady flows in the low Mach number regime, Beir\~ao da Veiga~\cite{BeiraoDaVeiga1987a,BeiraoDaVeiga1987b} developed an \(L^p\)-theory under small external forces for small perturbations of equilibrium in bounded domains, and further gave a rigorous justification of the incompressible limit. For large external forces, Choe and Jin~\cite{ChoeJin2000} proved the existence of strong solutions to the stationary isentropic problem in bounded domains, provided the Mach number is sufficiently small. Dou, Jiang, Jiang and Yang~\cite{DouJiangJiangYang2015} proved strong solvability of the three-dimensional non-isentropic compressible Navier-Stokes equations in bounded domains with large external forces for sufficiently small Mach number and justified the incompressible limit. Recently, Huang, Wang, and Wang~\cite{HuangWangWang2024} proved the existence of strong solutions to the steady non-isentropic system with Dirichlet boundary conditions in bounded domains driven by the wall temperature, and justified the low Mach number limit in the \(L^\infty\) sense.

We point out that previous studies on the low Mach number limit of strong solutions have mainly focused on smooth bounded domains~\cite{BeiraoDaVeiga1987a,BeiraoDaVeiga1987b,ChoeJin2000,DouJiangJiangYang2015,HuangWangWang2024,Ou2009,OuYang2022,MasmoudiRoussetSun2022,JiangOu2011,JuOu2022,GuJiangJuOu2026,ChenJu2025}. The low Mach number limit for strong solutions in domains with corners is still poorly understood. Moreover, although the stability of pipe and channel flows was established in~\cite{KweonKellogg1997,GuoJiangZhou2015,MuchaPiasecki2014}, the low Mach number limit behavior of the strong solutions under Mach-number-dependent perturbations remains largely unexplored. To understand the asymptotic behavior and stability mechanisms near pressure-driven flows in the low Mach number regime, we study the stability of a Poiseuille-type flow in a finite channel, with Mach number dependent perturbations at the inlet and outlet, and further justify the low Mach limit of the compressible solutions.

\subsection{Main results}
Our main theorem is a stationary stability result for the reference profile $(\bm u_0,\Pbar)$. For boundary data close to the traces of a suitably prepared low Mach number expansion, the compressible problem admits a nearby strong steady solution, which is unique within the constructed perturbative class and converges to $\bm u_0$ as $\ep\to0$. To formulate this result, we introduce the expansion
\begin{equation}\label{eq-expansion}
    \rho = \varphi_0 + \sum_{k=1}^4 \ep^{2k} \varphi_{2k} + \ep^{8}\varphi,\qquad
    \bm U = \bm u_0 + \sum_{k=1}^4 \ep^{2k} \bm u_{2k} + \ep^{8} \bm u,
\end{equation}
where 
\begin{equation*}
    \varphi_0\equiv 1, \quad \bm u_0=(u_P,0)^\top.
\end{equation*}   
Inserting \eqref{eq-expansion} into \eqref{eq-3DCNS} and collecting terms of equal powers in \(\ep\), we find that the lower-order perturbations \((\varphi_{2k}, \bm u_{2k})\) for \(k = 1, 2, 3, 4\) satisfy the following recursive system:
\begin{equation}\label{eq-coefficient-singular-1}
    \sum_{\substack{0 \leq i, j \leq m \\ i+j = m}} \di(\varphi_{2i} \bm u_{2j}) = 0,
\end{equation}
and
\begin{equation}\label{eq-coefficient-singular-2}
    \nabla \varphi_{2m} - \mu \Delta \bm u_{2m-2} - (\mu + \nu) \nabla \di \bm u_{2m-2}
    + \sum_{\substack{i+j+l = m-1 \\ i,j,l \geq 0}} \varphi_{2i} \bm u_{2j} \cdot \nabla \bm u_{2l} = \bm 0,
\end{equation}
for \(m = 1, 2, 3, 4\). The existence of solutions \((\varphi_{2k}, \bm u_{2k})\) to \eqref{eq-coefficient-singular-1}--\eqref{eq-coefficient-singular-2} is established in Lemma~\ref{lem-lower-order}.

\smallskip

Before stating the main theorem, we introduce some notation.
For a domain \(\mathcal O\), let \(W^{s,q}(\mathcal O)\)
denote the standard Sobolev space with \(s\geq0\) and
\(1\leq q<\infty\). We write
\[
    H^k(\mathcal O)=W^{k,2}(\mathcal O),\qquad
    L^q(\mathcal O)=W^{0,q}(\mathcal O),
\]
where \(k\) is a nonnegative integer.
For convenience, we use
\[
    \|f\|_{s,q;\mathcal O}
    :=\|f\|_{W^{s,q}(\mathcal O)},\qquad
    \|f\|_{0,q;\mathcal O}
    :=\|f\|_{L^q(\mathcal O)}.
\]
For a boundary segment \(\Gamma\),
we similarly write
\[
    \|f\|_{s,q;\Gamma}
    :=\|f\|_{W^{s,q}(\Gamma)}.
\]

The main theorem is stated as follows.
	\begin{theorem}\label{thm-main}
    For \(2<p<4\), there exists \(\mu_0>0\) such that for every \(\mu>\mu_0\) one can find \(\ep_0>0\) with the
    following property: for every \(0<\ep<\ep_0\), assume that the boundary data satisfy
    \begin{enumerate}
        \item[(i)] \(\displaystyle  \bm U_{b,i}
            -\sum_{k=0}^4\ep^{2k}
            \bm u_{2k}(i-1,\cdot)
            \in W^{2-1/p,p}(\Sigma_i)\),\quad \(i=1,2\);
             \item[(ii)] \(\displaystyle \sum_{i=1}^2
            \left\|\bm U_{b,i}
            -\sum_{k=0}^4\ep^{2k}
            \bm u_{2k}(i-1,\cdot)
            \right\|_{2-1/p,p;\Sigma_i}
                       \allowbreak+
            \left\|\rho_{\rm in}
            -\sum_{k=0}^4\ep^{2k}
            \varphi_{2k}(0,\cdot)
            \right\|_{1,p;\Sigma_1}
            \leq \ep^{10}\).
          \end{enumerate}
        We further assume that the following compatibility conditions hold:
        \begin{equation}\label{compatibility-condition}
            \bm U_{b,i}^{(2)}(\pm1)=0, \quad
             \dfrac{\dd }{\dd x_2}(\bm U_{b,i}^{(1)}-\Up)(\pm1)=0, \quad i=1,2.
        \end{equation}   

    Then, the boundary value problem
    \eqref{eq-3DCNS}--\eqref{eq-boundary-condition-sigma-i}
    admits a unique strong solution
    \[
        (\rho^\ep, \bm U^\ep)
        \in W^{1,p}(\Omega)
        \times W^{2,p}(\Omega;\mathbb R^2)
    \]
    satisfying
    \begin{equation}\label{main-estimate-1}
        \|\bm U^\ep-\bm u_0\|_{2,p;\Omega}
        +\|\rho^\ep-1\|_{1,p;\Omega}
        \leq C\ep^2,
    \end{equation}
     and
      \begin{equation}\label{main-estimate-2}
            \left\|\frac{\bm U^\ep-\bm u_0}{\ep^2}-\bm u_2\right\|_{2,p;\Omega}
            +\left\|\frac{\rho^\ep-1}{\ep^2}-\varphi_2\right\|_{1,p;\Omega}
            \leq C\ep^2,
      \end{equation}
    where \(C\) is a positive constant independent of \(\ep\). 
\end{theorem}

\begin{remark}
    We impose the slip boundary condition to obtain the boundary regularity needed for strong solutions via symmetric reflection. The case for no-slip wall is left for future studies.
\end{remark}

\begin{remark}
   In this paper, we focus on isothermal compressible fluids to simplify the proof. The isentropic compressible case can be proved by a similar argument. The non-isentropic case is left for future work.
\end{remark}   
	
\begin{remark}
   The uniform estimate \eqref{main-estimate-1} indicates that the low Mach number limit of $(\rho^\ep, \bm U^\ep)$ is exactly the incompressible Poiseuille-type flow $(1,\bm u_0)$, while estimate \eqref{main-estimate-2} provides a refined characterization of the corresponding low Mach number behavior.
\end{remark}   

	\subsection{Contributions and ideas of the proof}
In this section we summarize the main contributions of this paper and outline the key ideas behind the proof of Theorem~\ref{thm-main}. 

Theorem~\ref{thm-main} establishes the quantitative low Mach number limit of steady Poiseuille-type flows under suitably Mach-number-dependent boundary perturbations. In particular, the compressible solutions converge strongly to the incompressible Poiseuille-type profile in global Sobolev norms with explicit convergence rates. Furthermore, the asymptotic expansion reveals how the pressure gradient driving the limiting Poiseuille flow emerges from the density variations of the compressible flow. Indeed, since $P(\rho)=\rho$, taking $m=1$ in \eqref{eq-coefficient-singular-2} yields
\[
    \nabla(\varphi_2-\Pbar)=0.
\]
Thus, the incompressible Poiseuille pressure is recovered from the second-order density correction of the compressible flow, rather than from an external forcing term. This distinguishes our setting from the externally forced compressible Poiseuille
flows studied in \cite{MuchaPiasecki2014}. 

A main difficulty in studying the Mach-number-dependent stability arises from the nonuniformity of the background Poiseuille-type flow. The interaction between the perturbations and the nonzero background velocity gradient makes it difficult to obtain estimates that are uniform in the Mach number.
To deal with these interaction terms, we construct higher-order corrections $(\varphi_{2k},\bm u_{2k})$, $k=1,\ldots,4$, up to the eighth order, and then derive uniform estimates for the remainder. Unlike the uniform background flow considered in \cite{GuoJiangZhou2015}, in which the corrections may vanish, the nonuniform background flow requires nontrivial corrections. These corrections are chosen to cancel the singular terms arising from the expansion and are compatible with the prescribed slip wall boundary conditions. The resulting expansion allows the remainder equations to possess suitable estimates with boundary perturbations of size \(O(\ep^{10})\).

The second difficulty lies in establishing uniform regularity estimates with respect to the Mach number up to the corners where the inlet and outlet meet the channel walls. In contrast to previous studies of the steady low Mach number limit in smooth bounded domains \cite{BeiraoDaVeiga1987a,ChoeJin2000,DouJiangJiangYang2015} and to works on the stability of channel flows that do not address the low Mach number limit \cite{GuoJiangZhou2015,MuchaPiasecki2014}, corner effects of the rectangular domain complicate the derivation of the required uniform estimates. 
	
We now outline the proof. To establish the uniform estimates independent of the Mach number $\ep$, we first introduce a streamline coordinate transformation that simplifies the density transport equation and transfers the linear problem to a fixed reference domain, avoiding the loss of derivatives. We then establish $\ep$-weighted $H^1\times H^2$ estimates for the linear system in the transformed coordinates, and combining symmetric reflection with generalized Stokes' estimates. The geometric terms introduced by the transformation are controlled by a contraction mapping argument, yielding a solution to the linear problem in the original domain. We further obtain the required $\ep$-weighted $W^{1,p}\times W^{2,p}$ regularity using symmetric reflection, mollification arguments, elliptic estimates, and boundary vorticity estimates. Finally, another contraction argument closes the nonlinear problem and establishes the low Mach number limit with an explicit convergence rate and the leading compressibility correction.
	
	\subsection{Organization of the paper}
	The rest of the paper is organized as follows. Section~\ref{sect-pre} introduces the notation, the low Mach number expansion, and the streamline transformation. Section~\ref{sect-linear} establishes the $\ep$-weighted $H^1$, $H^2$ and $W^{2,p}$ estimates for the linearized problem. Section~\ref{sect-nonlinear} derives the nonlinear estimates and proves the main theorem. 
	
	\section{Preliminaries}\label{sect-pre}
\subsection{Notations}
  Throughout the paper, we define 
	\begin{equation}\label{eq-region}
		\Omega^*=(0,1)\times (-1,1),\quad 
		\Sigma_0^*=(0,1)\times\{-1,\,1\},\quad 
		\Sigma_i^*=\{i-1\}\times(-1,1),\ i=1,\,2,
	\end{equation}	
	and 
	\begin{align*}
		V={}&\{\bm u\in H^1(\Omega^*;\mathbb R^2)|\, \bm u\cdot \bm n=0\text{ on }\Sigma_0^*,\ \bm u=\bm 0 \text{ on }\Sigma_i^*,\ i=1,\,2\},\\
		\|\bm u\|_{L^\infty(L^2)}={}&{\rm ess\ sup}_{y_1\in(0,1)}\|\bm u(y_1,\cdot)\|_{2;(-1,1)}.
	\end{align*}
	Let \(V^\star\) be the dual space of \(V\), equipped with the norm
    dual to \(\|\cdot\|_{1,2;\Omega^*}\). We write its duality pairing as
    \(\langle\cdot,\cdot\rangle\).

       Set
    \begin{equation}\label{eq-extended-regions}
        \Omega_{\rm ext}^*=(0,1)\times(-3,3),\qquad
        \Omega_{\rm ext}=(0,1)\times(-3,3).
    \end{equation}
    Here \(\Omega_{\rm ext}^*\) is in the transformed
    \(\bm y\)-coordinates and \(\Omega_{\rm ext}\) is in the original
    \(\bm x\)-coordinates. The transformation will be introduced later in \eqref{eq-coordinate-transformation}.

       We now introduce the symmetric reflection that will be used frequently in the rest of this paper. For generic coordinates
        \(\bm z=(z_1,z_2)\), with \(z_1\in(0,1)\), let
		\begin{equation}\label{eq-extension}
			\begin{aligned}
				\mathcal{E}_{{\rm odd}}(f)(z_1,z_2)={}&
			\left\{
			\begin{aligned}
				&-f(z_1,2-z_2),&&z_2\in(1,3),\\
				&f(z_1,z_2),&&z_2\in(-1,1),\\
				&-f(z_1,-2-z_2),&&z_2\in(-3,-1),
			\end{aligned}
			\right.\\
			\mathcal{E}_{{\rm even}}(f)(z_1,z_2)={}&
			\left\{
			\begin{aligned}
				&f(z_1,2-z_2),&&z_2\in(1,3),\\
				&f(z_1,z_2),&&z_2\in(-1,1),\\
				&f(z_1,-2-z_2),&&z_2\in(-3,-1).
			\end{aligned}
			\right.
			\end{aligned}
		\end{equation}

    For convenience, we summarize the notation used in the linear
analysis and the symmetric extensions in
Tables~\ref{tab-linear-notation} and
\ref{tab-symmetric-extension}, respectively.

   \begin{table}[ht]
        \centering
        \caption{Notation for the linear analysis.}
        \label{tab-linear-notation}
        \begin{tabular}{c|p{6.75cm}|c}
            \hline
            Notation & Meaning & Definition / occurrence\\
            \hline
            \(\Up\) & Poiseuille horizontal velocity profile
            & \eqref{eq-poi-up}\\
            \(\Phi^\ep\) & Truncated density background profile
            & \eqref{eq-expansion-0}\\
            \((\varphi,\bm u)\) & Density and velocity remainders after subtracting the lower-order expansion
            & \eqref{eq-remainder-decomposition}\\
            \(\varphi_{\rm in}\) & Prescribed inlet datum for \(\varphi\)
            & \eqref{eq-varphi-in}\\
            \(\uha\) & Fixed transport/geometry field in the linear problem
            & \eqref{eq-uha}\\
            \(h\) & Scalar forcing in the principal transformed linear problem
            & \eqref{eq-linear-problem-1}\\
            \(\bm H\) & Momentum forcing in the principal transformed linear problem
            & \eqref{eq-linear-problem-1}\\
            \(\gtil\) & Scalar forcing in the full original-domain fixed-geometry problem
            & \eqref{eq-full-linear-original}\\
            \(\Ftil\) & Momentum forcing in the full original-domain fixed-geometry problem
            & \eqref{eq-full-linear-original}\\
            \hline
        \end{tabular}
    \end{table}

    \begin{table}[ht]
        \centering
        \caption{Extended domains and symmetric extensions.}
        \label{tab-symmetric-extension}
        \begin{tabular}{c|l}
            \hline
            Extended notation & Definition\\
            \hline
            \(\Omega_{\rm ext}^*,\ \Omega_{\rm ext}\)
            & \eqref{eq-extended-regions}\\
            \(\Sigma_{1,\rm ext}\)
            & \(\{0\}\times(-3,3)\) in \(\bm x\)-coordinates\\
            \(\varphi_{\rm ext}\)
            & \(\mathcal E_{{\rm even}}(\varphi)\)\\
            \(h_{\rm ext}\)
            & \(\mathcal E_{{\rm even}}(h)\)\\
            \(\gtil_{\rm ext}\)
            & \(\mathcal E_{{\rm even}}(\gtil)\)\\
            \(\Phi^\ep_{\rm ext}\)
            & \(\mathcal E_{{\rm even}}(\Phi^\ep)\)\\
            \(\Up_{\rm ext}\)
            & \(\mathcal E_{{\rm even}}(\Up)\)\\
            \(\bm u_{\rm ext}\)
            & \(\bigl(\mathcal E_{{\rm even}}(u^{(1)}),
                \mathcal E_{{\rm odd}}(u^{(2)})\bigr)\)\\
            \(\bm H_{\rm ext}\)
            & \(\bigl(\mathcal E_{{\rm even}}(H^{(1)}),
                \mathcal E_{{\rm odd}}(H^{(2)})\bigr)\)\\
            \(\Ftil_{\rm ext}\)
            & \(\bigl(\mathcal E_{{\rm even}}(\Ftil^{(1)}),
                \mathcal E_{{\rm odd}}(\Ftil^{(2)})\bigr)\)\\
            \(\uha_{\rm ext}\)
            & \(\bigl(\mathcal E_{{\rm even}}(\uha^{(1)}),
                \mathcal E_{{\rm odd}}(\uha^{(2)})\bigr)\)\\
            \(\varphi_{{\rm in},{\rm ext}}\)
            & \(\mathcal E_{{\rm even}}(\varphi_{\rm in})\)\\
            \hline
        \end{tabular}
           \end{table}

	\subsection{Reformulation of the Problem}
    We first remove the inhomogeneity from the boundary conditions. Let 
	\begin{equation}\label{eq-expansion-0}
		\bm V^\ep=\sum_{k=0}^4\ep^{2k}\bm u_{2k},\qquad
		\Phi^\ep=\sum_{k=0}^4\ep^{2k}\varphi_{2k}.
	\end{equation}
Based on \eqref{compatibility-condition}, there exists \(\ubar\in W^{2,p}(\Omega)\) satisfying
        \begin{equation*}
               \ubar
            = \bm U_{b,i}
            -\sum_{k=0}^4\ep^{2k}\bm u_{2k},\quad \text{on }\Sigma_i,\quad i=1,2,\qquad
               \bm n\cdot\ubar
            = \bm n\cdot\mathbb T(\ubar)
            \cdot\bm\tau=0, \quad
               \text{on }\Sigma_0,
        \end{equation*}
        and 
        \begin{equation*}
          \|\ubar\|_{2,p;\Omega}
            \leq C(p)\sum_{i=1}^2
            \left\|\bm U_{b,i}
            -\sum_{k=0}^4\ep^{2k}
            \bm u_{2k}(i-1,\cdot)
            \right\|_{2-1/p,p;\Sigma_i}.
        \end{equation*}
     We denote	
	\begin{equation}\label{eq-remainder-decomposition}
		\rho^\ep=\Phi^\ep+\ep^8\varphi, \qquad
        \bm U^\ep=\bm V^\ep+\ubar+\ep^8\bm u,
	\end{equation}
    where \(\varphi\) and \(\bm u\) are unknowns. Replacing $\bm U$ and $\rho$ in \eqref{eq-3DCNS}--\eqref{eq-boundary-condition-sigma-i} by $\bm U^\ep$ and $\rho^\ep$, respectively, we get
	\begin{equation}\label{eq-nonlinear}
    \begin{aligned}
        (\ubar+\bm V^\ep+\ep^8\bm u)\cdot\nabla\varphi
        +\Phi^\ep\di\bm u
        ={}&-g(\varphi,\bm u),
        &&\text{in }\Omega,\\
        \ep^2\Up\pt_1\bm u+\nabla\varphi
        -\ep^2\mu\Delta\bm u
        -\ep^2(\mu+\nu)\nabla\di\bm u
        ={}&-\bm F(\varphi,\bm u),
        &&\text{in }\Omega,\\
        \bm n\cdot\bm u
        ={}&\bm n\cdot\mathbb T(\bm u)\cdot\bm\tau=0,
        &&\text{on }\Sigma_0,\\
        \bm u={}&\bm 0,
        &&\text{on }\Sigma_i,\\
        \varphi={}&\varphi_{\rm in},
        &&\text{on }\Sigma_1,
    \end{aligned}
\end{equation}
	
	  In the above, the terms \(g(\varphi,\bm u)\) and \(\bm F(\varphi,\bm u)\) are defined by
	  \begin{equation}\label{eq-m-g-F-0}
		g(\varphi,\bm u)= \LL_{1}(\varphi,\bm u)+\QQ_1(\varphi,\bm u)+\RR_1+\mathcal{S}_1,\qquad
			\bm F(\varphi,\bm u) 
			= {\bm \LL}_{2}(\varphi,\bm u)+{\bm \QQ}_{2}(\varphi,\bm u)+{\bm \RR}_{2}+\bm{ \mathcal{S}}_2,
	\end{equation}
	with 
	\begin{equation}\label{eq-singular-terms}
		\begin{aligned}
			\mathcal{S}_1={}&\sum_{m=1}^4\ep^{2m-8}\sum_{\substack{0\leq i,\,j\leq m\\
		i+j=m}}\di(\varphi_{2i}\bm u_{2j}),\\
			\bm{\mathcal{S}}_2={}&\sum_{m=1}^4\ep^{2m-8}	
			\Bigg(\nabla\varphi_{2m} 
			- \mu\Delta\bm u_{2m-2} - (\mu+\nu)\nabla\di\bm u_{2m-2}
			+ \sum_{\substack{i+j+l=m-1\\ i,j,l\ge 0}} \varphi_{2i}\bm u_{2j}\cdot \nabla\bm u_{2l}\Bigg),
		\end{aligned}
	\end{equation}
	and 
	\begin{align*}
		\LL_{1}(\varphi,\bm u)={}&\varphi\di \bm V^\ep+\nabla\Phi^\ep\cdot \bm u,\\
		\QQ_{1}(\varphi,\bm u)={}&\ep^{-8}\nabla\Phi^\ep\cdot\ubar
		+\ep^{-8}(\Phi^\ep+\ep^8\varphi)\di\ubar
		+\ep^{8}\varphi\di\bm u,\qquad
		\RR_1={} \sum_{m=1}^{4}\ep^{2m}\sum_{\substack{1\leq i,\,j\leq 4\\i+j=4+m}} \di (\varphi_{2i}\bm u_{2j}),\\
		{\bm \LL}_{2}(\varphi,\bm u)={}&\ep^2\varphi\bm V^\ep\cdot\nabla \bm V^\ep
		+\ep^2\bm u\cdot\nabla\bm V^\ep
		+\ep^2(\bm V^\ep-\bm u_0)\cdot\nabla\bm u
		+\ep^2(\Phi^\ep-1)\Big(
		\bm u\cdot\nabla\bm V^\ep
		+\bm V^\ep\cdot\nabla\bm u 
		\Big),\\
		{\bm \QQ}_{2}(\varphi,\bm u)
		={}&\ep^{10}\varphi\Big(
		\bm u\cdot\nabla\bm V^\ep
		+\bm V^\ep\cdot\nabla\bm u
		\Big)
		+\ep^{10}\Phi^\ep\bm u\cdot\nabla\bm u+\ep^{18}\varphi\bm u\cdot\nabla\bm u	\\
		&+\ep^{-6}(\Phi^\ep+\ep^8\varphi) \ubar\cdot\nabla(\bm V^\ep+\ep^8\bm u)
		+\ep^{-6}(\Phi^\ep+\ep^8\varphi) (\bm V^\ep+\ep^8\bm u)\cdot\nabla\ubar\\
		&+\ep^{-6}(\Phi^\ep+\ep^8\varphi) \ubar\cdot\nabla\ubar-\ep^{-6}\mu\Delta\ubar-\ep^{-6}(\mu+\nu)\nabla\di\ubar,\\
		{\bm \RR}_{2}={}&\varepsilon^2\bigl(-\mu\Delta\bm u_8-(\mu+\nu)\nabla\di\bm u_8\bigr)
		+ \sum_{m=1}^{9} \varepsilon^{2m} \sum_{\substack{0\leq i,j,l\leq 4\\ i+j+l=m+3}} \varphi_{2i}\bm u_{2j}\cdot\nabla\bm u_{2l},
	\end{align*}	
    and the inlet datum $\varphi_{\rm in}$ is given by
    \begin{equation}\label{eq-varphi-in}
    \varphi_{\rm in}
    =\ep^{-8}\left[
        \rho_{\rm in}
        -\left.\sum_{m=0}^4
        \ep^{2m}\varphi_{2m}\right|_{x_1=0}
    \right].
\end{equation}

	By Lemma \ref{lem-lower-order}, we know that there exist $(\varphi_{2k},\bm u_{2k})$, $k=1,\,2,\,3,\,4$, such that \(\mathcal{S}_1=0\) and \(\bm{\mathcal{S}}_2=\bm 0\). As a  consequence, \eqref{eq-m-g-F-0} is reduced to
	\begin{equation}\label{eq-g-F}
		g(\varphi,\bm u)= \LL_{1}(\varphi,\bm u)+\QQ_1(\varphi,\bm u)+\RR_1,\qquad
			\bm F(\varphi,\bm u) 
			= {\bm \LL}_{2}(\varphi,\bm u)+{\bm \QQ}_{2}(\varphi,\bm u)+{\bm \RR}_{2}.
	\end{equation}

It suffices to find $(\varphi,\bm u)$ satisfying the boundary value problem \eqref{eq-nonlinear} with \eqref{eq-g-F}.

		\subsection{Coordinate transformation}
    Before applying the fixed point argument to solve \eqref{eq-nonlinear}, a coordinate transformation is introduced to straighten the streamlines of the transport operator. For a given vector field \(\ufa\in W^{2,p}(\Omega;\mathbb R^2)\) with \(\ufa\cdot\bm n=0\) on \(\Sigma_0\), we define the transformation \(\mathcal{T}_{\ufa}\colon\Omega^*\to \Omega\) by
	\begin{equation}\label{eq-coordinate-transformation}
		x_1 = y_1,\qquad
		x_2 = y_2+\int_{0}^{y_1}\frac{\ufa^{(2)}}{\Up+\ufa^{(1)}}(s,x_2(s,y_2))\dd s.
	\end{equation}
	
	From \eqref{eq-poi-up} it holds that
		\begin{equation}\label{eq-poisseuille-bound}
			\frac{6\mu\Tf}{4(3\mu+\alpha)}\leq 
			\Up\leq\frac{3(2\mu+\alpha)\Tf}{4(3\mu+\alpha)}.
		\end{equation}

	\begin{lemma}\label{lem-transformation}
		For $p>2$ and $\mu\ge\max\{1,\alpha\}$,
suppose that $\|\ufa\|_{2,p;\Omega}
\leq\fa\ep^2$ for some $\fa>0$
and that $\ufa\cdot\bm n=0$ on $\Sigma_0$. As \(\ep\) is sufficiently small, \(\mathcal{T}_\ufa\) is a diffeomorphism from \(\Omega^*\) onto \(\Omega\). Moreover, it holds that 
		\begin{equation}\label{eq-transformation-estimate-1}
			 \left\|\left(\frac{\pt(y_1,y_2)}{\pt(x_1,x_2)}-\mathbb{I}_{2\times2}\right)\circ\mathcal{T}_{\ufa}\right\|_{1,p;\Omega^*}
 \le C\|\ufa\|_{2,p;\Omega}.
		\end{equation}
				Here, \(C=C(p,\fa,\Tf,\Omega)>0\) is a constant. 
	\end{lemma}
	\begin{remark}
		Consequently, since $p>2$, the Sobolev embedding
$W^{1,p}(\Omega^*)\hookrightarrow L^\infty(\Omega^*)$,
the chain rule, and the algebra property of $W^{1,p}(\Omega^*)$
imply
\begin{equation}\label{eq-transformation-coefficient-bound}
\left\|
\left(D_{\bm x}\bm y-\mathbb I\right)
\circ\mathcal T_{\ufa}
\right\|_{0,\infty;\Omega^*}
+
\left\|
D_{\bm y}
\left[
\left(D_{\bm x}\bm y-\mathbb I\right)
\circ\mathcal T_{\ufa}
\right]
\right\|_{0,p;\Omega^*}
+
\left\|
(D_{\bm x}^2\bm y)\circ\mathcal T_{\ufa}
\right\|_{0,p;\Omega^*}
\le
C\|\ufa\|_{2,p;\Omega}.
\end{equation}
	\end{remark}
	\begin{proof}
		It holds that
		\begin{equation*}
			\frac{\pt(x_1,x_2)}{\pt(y_1,y_2)}=
			\begin{pmatrix}
				1&0\\
				J_{21}&J_{22}
			\end{pmatrix},\qquad
			\frac{\pt(y_1,y_2)}{\pt(x_1,x_2)}=
			\begin{pmatrix}
				1&0\\
				-\frac{J_{21}}{J_{22}}&\frac{1}{J_{22}}
			\end{pmatrix},
		\end{equation*}
		where
		\begingroup\small
		\begin{equation}\label{eq-jacobi}
			J_{21}=\frac{\ufa^{(2)}}{\Up+\ufa^{(1)}}(y_1,x_2(y_1,y_2)),\quad
			J_{22}=\exp\left(\int_{0}^{y_1}\pt_{x_2}\left(\frac{\ufa^{(2)}}{\Up+\ufa^{(1)}}\right)(s,x_2(s,y_2))\dd s\right).
		\end{equation}
		\endgroup

		Furthermore, 
		from \eqref{eq-poisseuille-bound} and the smallness of \(\ep\), we deduce \eqref{eq-transformation-estimate-1}. The proof is complete.
	\end{proof}

   Set  
	\begin{equation}\label{eq-u-dagger}
		\bm u^\dagger=\ubar+\sum\limits_{k=1}^4\ep^{2k}\bm u_{2k}+\ep^8\bm u.
	\end{equation}
	When \(\left\|\bm u^\dagger\right\|_{2,p;\Omega}\leq \fa \ep^2\),  it follows from Lemma \eqref{lem-transformation} that
	\begin{equation*}
		\Sigma_1^*=\mathcal{T}_{\bm u^\dagger}^{-1}(\Sigma_1),\qquad \Sigma_2^*=\mathcal{T}_{\bm u^\dagger}^{-1}(\Sigma_2),\qquad \Sigma_0^*=\mathcal{T}_{\bm u^\dagger}^{-1}(\Sigma_0).
	\end{equation*}	
Since $\frac{\partial y_2}{\partial x_1}=0$ on $\Sigma_0^*$ and
$\frac{\partial y_2}{\partial x_2}$ is bounded away from zero, the conditions
$\bm u^{(2)}=0$ and $\partial_{x_2}\bm u^{(1)}=0$ are transformed into
$\bm u^{(2)}=0$ and $\partial_{y_2}\bm u^{(1)}=0$, respectively.
Hence, the free-slip boundary condition preserves its form.

	Then system \eqref{eq-nonlinear} is reduced to (for notational convenience,
	we use the same notation for the pullbacks of the functions to \(\Omega^*\))	
	\begin{equation}\label{eq-linear-problem-2}
		\begin{aligned}
			\left(\Up+{\bm u^\dagger}^{(1)}\right)\pt_1\varphi+\Phi^\ep\di\bm u={}&-g(\varphi,\bm u)+\mathcal C_{\bm u^\dagger}[\bm u],&&\text{in }\Omega^*,\\
			\ep^2(\Up\pt_1\bm u-\mu\Delta\bm u - (\mu+\nu)\nabla\di\bm u)+\nabla\varphi
			={}&-\bm F(\varphi,\bm u)+\ep^2\mathcal M_{{\rm ve},\bm u^\dagger}[\bm u]
			+\mathcal M_{{\rm pr},\bm u^\dagger}[\varphi],&&\text{in }\Omega^*,\\
			\bm n \cdot\mathbb{T}(\bm u)\cdot\bm \tau={}&\bm n \cdot\bm u=  0,& &\text{on }\Sigma_0^*,\\
			\bm u={}& \bm 0,      &&\text{on }\Sigma_i^*,\\
			\varphi={}&\varphi_{\rm in},&&\text{on }\Sigma_1^*,
		\end{aligned}
	\end{equation}
    where
	\begingroup\small
	\begin{equation}\label{eq-geometric-correction}
		\begin{aligned}
			\mathcal C_{\bm u^\dagger}[\bm u]={}&-\Phi^\ep\left(\pt_{y_2}\bm u^{(1)}\frac{\pt y_2}{\pt x_1}
		+\left(\frac{\pt y_2}{\pt x_2}-1\right)\pt_{y_2}\bm u^{(2)}\right),\\
		\bigl(\mathcal M_{{\rm ve},\bm u^\dagger}[\bm u]\bigr)^{(1)}={}&-\Up\pt_{y_2}\bm u^{(1)}\frac{\pt y_2}{\pt x_1}
		+2(2\mu+\nu)\pt_{y_1y_2}\bm u^{(1)}\frac{\pt y_2}{\pt x_1}
		+\pt_{y_2}\bm u^{(1)}\left(\mu\Delta_{\bm x}y_2+(\mu+\nu)\frac{\pt^2 y_2}{\pt x_1^2}\right)\\
		&+(\mu+\nu)\left(\pt_{y_1y_2}\bm u^{(2)}\left(\frac{\pt y_2}{\pt x_2}-1\right)
		+\pt_{y_2}^2\bm u^{(2)}\frac{\pt y_2}{\pt x_1}\frac{\pt y_2}{\pt x_2}
		+\pt_{y_2}\bm u^{(2)}\frac{\pt^2 y_2}{\pt x_1\pt x_2}\right)\\
		&+\left((2\mu+\nu)\left(\frac{\pt y_2}{\pt x_1}\right)^2+\mu\left(\left(\frac{\pt y_2}{\pt x_2}\right)^2-1\right)\right)\pt_{y_2}^2\bm u^{(1)},\\
		\bigl(\mathcal M_{{\rm ve},\bm u^\dagger}[\bm u]\bigr)^{(2)}={}&-\Up\pt_{y_2}\bm u^{(2)}\frac{\pt y_2}{\pt x_1}
		+2\mu\pt_{y_1y_2}\bm u^{(2)}\frac{\pt y_2}{\pt x_1}
		+\pt_{y_2}\bm u^{(2)}\left(\mu\Delta_{\bm x}y_2+(\mu+\nu)\frac{\pt^2 y_2}{\pt x_2^2}\right)\\
		&+(\mu+\nu)\left(\pt_{y_1y_2}\bm u^{(1)}\left(\frac{\pt y_2}{\pt x_2}-1\right)
		+\pt_{y_2}^2\bm u^{(1)}\frac{\pt y_2}{\pt x_1}\frac{\pt y_2}{\pt x_2}
		+\pt_{y_2}\bm u^{(1)}\frac{\pt^2 y_2}{\pt x_1\pt x_2}\right)\\
		&+\left(\mu\left(\frac{\pt y_2}{\pt x_1}\right)^2+(2\mu+\nu)\left(\left(\frac{\pt y_2}{\pt x_2}\right)^2-1\right)\right)\pt_{y_2}^2\bm u^{(2)},\\
		\bigl(\mathcal M_{{\rm pr},\bm u^\dagger}[\varphi]\bigr)^{(1)}={}&-\pt_{y_2} \varphi\frac{\pt y_2}{\pt x_1},\qquad
		\bigl(\mathcal M_{{\rm pr},\bm u^\dagger}[\varphi]\bigr)^{(2)}={} -\pt_{y_2} \varphi\left(\frac{\pt y_2}{\pt x_2}-1\right).
		\end{aligned}
	\end{equation}
	\endgroup
   	
	\section{Linearized Problems}\label{sect-linear}
   We first linearize \eqref{eq-linear-problem-2}. Given
	\begin{equation}\label{eq-phi-u-tilde}
		\phitil\in W^{1,p}(\Omega^*),\quad
			\phitil|_{\Sigma_1^*}=\varphi_{\rm in},\qquad
			\util\in W^{2,p}(\Omega^*),\quad   \util^{(2)}=0,\quad \pt_2\util^{(1)} =0,\quad \text{on }\Sigma_0^*.
	\end{equation}      
	Denote 
	\begin{equation}\label{eq-uha}
		\uha=\ubar+\sum\limits_{k=1}^4\ep^{2k}\bm u_{2k}+\ep^8\util.
	\end{equation} 
	Then, the boundary conditions on \(\ubar\) and \(\util\), together with \eqref{eq-expansion-boundary-condition}
 give
	\begin{equation}\label{eq-hat-u-reflection-boundary}
		\uha^{(2)}=0,	\qquad \pt_2\uha^{(1)}=0
		\qquad\text{on }\Sigma_0.
	\end{equation}

	When \(\|\uha\|_{{2,p;\Omega}}\leq \fa \ep^2\), Lemma \ref{lem-transformation} suggest that \(\mathcal{T}_{\uha}\) is a diffeomorphism so that \(\mathcal C_{\uha}[\util]\), \(\mathcal M_{{\rm ve},\uha}[\util]\), and \(\mathcal M_{{\rm pr},\uha}[\phitil]\) are well-defined; see \eqref{eq-geometric-correction}.
	
	To solve \eqref{eq-nonlinear}, we consider the system
	\begin{equation}\label{eq-linear-problem-0}
		\begin{aligned}
			(\Up+\uha^{(1)})\pt_1\varphi+\Phi^\ep\di\bm u={}&-g(\phitil,\util)+\mathcal C_{\uha}[\bm u],&&\text{in }\Omega^*,\\
			\ep^2(\Up\pt_1\bm u-\mu\Delta\bm u - (\mu+\nu)\nabla\di\bm u)+\nabla\varphi
			={}&-\bm F(\phitil,\util)+\ep^2\mathcal M_{{\rm ve},\uha}[\bm u]
			+\mathcal M_{{\rm pr},\uha}[\varphi],&&\text{in }\Omega^*,\\
			\bm n \cdot\mathbb{T}(\bm u)\cdot\bm \tau={}&\bm n \cdot\bm u=  0,& &\text{on }\Sigma_0^*,\\
			\bm u={}& \bm 0,      &&\text{on }\Sigma_i^*,\\
			\varphi={}&\varphi_{\rm in},&&\text{on }\Sigma_1^*,
		\end{aligned}
	\end{equation}
	for \((\varphi,\bm u)\), where \((g,\bm F)\) is given in
	\eqref{eq-g-F}.

     We start with solving the following linearized system of \eqref{eq-linear-problem-0}:
	\begin{equation}\label{eq-linear-problem-1}
		\begin{aligned}
			(\Up+\uha^{(1)})\pt_1\varphi+\Phi^\ep\di\bm u={}&\ep^2 h,&&\text{in }\Omega^*,\\
			\ep^2(\Up\pt_1\bm u-\mu\Delta\bm u - (\mu+\nu)\nabla\di\bm u)+\nabla\varphi
			={}&\ep^2 \bm H,&&\text{in }\Omega^*,\\
			\bm n \cdot\mathbb{T}(\bm u)\cdot\bm \tau={}&\bm n \cdot\bm u=  0,& &\text{on }\Sigma_0^*,\\
			\bm u={}& \bm 0,      &&\text{on }\Sigma_i^*,\\
			\varphi={}&\varphi_{\rm in},&&\text{on }\Sigma_1^*.
		\end{aligned}
	\end{equation}

	\subsection{Weak solution}   
	\begin{definition}[Weak solution]\label{def-weak-solution}
A pair
\[
(\varphi,\bm u)
\in
L^\infty(0,1;L^2(-1,1))
\times V
\]
is called a weak solution to \eqref{eq-linear-problem-1} if:

\begin{itemize}
\item[(i)] for every
$\xi\in C^1(\overline{\Omega^*})$
satisfying $\xi|_{\Sigma_2^*}=0$,
\begin{align}
&-\int_{\Sigma_1^*}
(\Up+\uha^{(1)})(0,s)
\varphi_{\rm in}(s)\xi(0,s)\,\dd s
\nonumber\\
&\quad
+\int_{\Omega^*}
\left[
\Phi^\ep\xi\,\di\bm u
-
\varphi\,
\pt_1\Bigl(
(\Up+\uha^{(1)})\xi
\Bigr)
\right]\dd\bm y
=
\ep^2\int_{\Omega^*}h\xi\,\dd\bm y;
\label{eq-weak-continuity-transformed}
\end{align}

\item[(ii)] for every $\bm\eta\in V$,
\begin{equation}
\int_{\Omega^*}
\left(
\ep^2\Up\pt_1\bm u\cdot\bm\eta
-\varphi\,\di\bm\eta
\right)\dd\bm y
+\ep^2\int_{\Omega^*}
\left[
\mu\nabla\bm u:\nabla\bm\eta
+(\mu+\nu)\di\bm u\,\di\bm\eta
\right]\dd\bm y
=
\ep^2\langle\bm H,\bm\eta\rangle.
\label{eq-weak-momentum-transformed}
\end{equation}
\end{itemize}
\end{definition}

\medskip

	In the sequel of the section, we adopt the following
    assumptions:
    \begin{itemize}
        \item[\Assumption\label{as:1}]
        \(\varphi_{\rm in}\in H^1(\Sigma_1^*)\),
        \(h\in L^2(\Omega^*)\), \(\bm H\in V^\star\).
		\item[\Assumption\label{as:2}]
        \(\uha\in W^{2,p}(\Omega^*;\mathbb R^2)\) with \(\|\uha\|_{2,p;\Omega^*}\leq\fa\ep^2\), for some \(p\in(2,4)\), and
        \[            
            \uha^{(2)}=0,\quad\pt_2\uha^{(1)}=0
            \quad\text{on }\Sigma_0^*,
        \]
        where \(\fa>0\) is independent of \(\ep\).
        \item[\Assumption\label{as:3}]
        \(h\in H^1(\Omega^*)\) and \(\bm H\in L^2(\Omega^*)\).
    \end{itemize}
       From \eqref{eq-expansion-0}, we have a basic observation that for sufficiently small \(\ep\),
        \begin{equation}\label{eq-Phi-smallness}
            \|\Phi^\ep-1\|_{2,p;\Omega^*}\leq C\ep^2,
            \qquad \frac12\leq\Phi^\ep\leq\frac32.
        \end{equation}

    \begin{proposition}\label{prop-linear-equation}
		Assume \eqref{as:1}--\eqref{as:2}. Then there exists
		\(\mu_1>0\) such that, for every \(\mu>\mu_1\), there is
		\(\ep_1=\ep_1(\mu,\nu,\fa)>0\) such that, whenever
		\(0<\ep<\ep_1\), system \eqref{eq-linear-problem-1} admits a unique weak
		solution \((\varphi,\bm u)\in L^\infty(0,1;L^2(-1,1))\times V\) satisfying
		\begin{align*}
				\|\varphi\|_{L^\infty(0,1;L^2(-1,1))}\leq{}&  C(\ep^2+\mu^{-\frac{1}{2}})\|h\|_{0,2;\Omega^*}+C\mu^{-\frac{1}{2}}\|\bm H\|_{V^\star}+C\ep^{-1}\mu^{-\frac{1}{2}}\|\varphi_{\rm in}\|_{1,2;\Sigma_1^*},\\
               \|\bm u\|_{1,2;\Omega^*}\leq{}& C\ep^{-1}\mu^{-\frac{1}{2}}\|\varphi_{\rm in}\|_{1,2;\Sigma_1^*}+C\mu^{-\frac{1}{2}}\left(\|h\|_{0,2;\Omega^*}+\|\bm H\|_{V^\star}\right),
		\end{align*}
		where \(C=C(p,\fa,\Tf,\Omega^*)\).
	\end{proposition}
	\begin{proof}
        The bounds \eqref{eq-poisseuille-bound},
        \eqref{eq-transformation-coefficient-bound}, \eqref{eq-Phi-smallness},
        and the fact that \(W^{1,p}(\Omega^*)\hookrightarrow L^\infty(\Omega^*)\) control
        the coefficients uniformly for small \(\ep\). By \eqref{eq-jacobi}, it holds that
        \(\pt_1\Up=((\pt_{x_2}\Up)\circ\mathcal T_{\uha})J_{21}\).
        Consequently,
        \begin{equation}\label{eq-up-uha-bounds}
            0<c_0<\Up+\uha^{(1)}< C_0,\qquad
            \|\nabla\Phi^\ep\|_{0,\infty;\Omega^*}
                   +\|\pt_1\uha^{(1)}\|_{0,\infty;\Omega^*}+\|\pt_1\Up\|_{0,\infty;\Omega^*}\leq C\ep^2.
        \end{equation}
              
        We take \(\mu\) sufficiently large first, and then require \( (1+\mu+|\nu|)\ep^2\leq1\), which implies \(\ep\leq1\) and \(\ep\sqrt\mu\leq1\).
        For \(0<\delta\leq\min\{\ep^2,c_0/4\}\), we consider
		\begin{equation}\label{eq-linear-approximation}
			\begin{aligned}
				(\Up+\uha^{(1)})\pt_1\varphi_{\delta}-\delta\Delta\varphi_{\delta}
				+\Phi^\ep\di\bm u_{\delta}={}&\ep^2h,&&\text{in }\Omega^*,\\
				\ep^2(\Up\pt_1\bm u_{\delta}-\mu\Delta\bm u_{\delta} - (\mu+\nu)\nabla\di\bm u_{\delta})+\nabla\varphi_{\delta}
				={}&\ep^2\bm H,&&\text{in }\Omega^*,\\
				\bm n \cdot\mathbb{T}(\bm u_{\delta})\cdot\bm \tau={}&\bm n \cdot\bm u_{\delta}=  0,& &\text{on }\Sigma_0^*,\\
				\bm u_{\delta}={}& \bm 0,      &&\text{on }\Sigma_i^*,\\
				\varphi_{\delta}={}&\varphi_{\rm in},&&\text{on }\Sigma_1^*,\\
				\frac{\pt\varphi_{\delta}}{\pt\bm n}={}&0,&&\text{on }\Sigma_0^*\cup\Sigma_2^*.
			\end{aligned}
		\end{equation}
		
		Let
\[
X=\{\phi\in H^1(\Omega^*):\phi|_{\Sigma_1^*}=0\}.
\]
For $\phi,\psi\in X$, define
\[
\mathcal B(\phi,\psi)
=
\int_{\Omega^*}
(\Up+\uha^{(1)})\pt_1\phi\,e^{-y_1}\psi\,\dd\bm y
+
\delta\int_{\Omega^*}
\nabla\phi\cdot\nabla(e^{-y_1}\psi)\,\dd\bm y.
\]
Integration by parts gives
\[
\begin{aligned}
\mathcal B(\phi,\phi)
\ge
\frac{\delta}{2}
\int_{\Omega^*}e^{-y_1}|\nabla\phi|^2\,\dd\bm y
+
\frac{c_0}{4}
\int_{\Omega^*}e^{-y_1}\phi^2\,\dd\bm y,
\end{aligned}
\]
provided
\[
\|\pt_1(\Up+\uha^{(1)})\|_{0,\infty;\Omega^*}
\le \frac{c_0}{4},
\qquad
0<\delta\le \frac{c_0}{4}.
\]
Moreover, the map
\[
X\ni\psi\longmapsto e^{-y_1}\psi\in X
\]
is a boundedly invertible linear map.

Extending $\varphi_{\rm in}$ constantly in the $y_1$-direction, we reduce the problem to one with homogeneous inlet data. The coercivity of $\mathcal B$ and the Lax--Milgram theorem then yield a unique solution $\varphi_\delta\in H^1(\Omega^*)$ for each fixed $\bm v$. 
Consequently, for every $\bm v\in H^1(\Omega^*;\mathbb R^2)$,
we obtain a continuous affine map
        \begin{equation*}
			S\colon H^1(\Omega^*;\mathbb R^2)\to H^1(\Omega^*)\qquad
			\bm v\mapsto \varphi_{\delta},
        \end{equation*}
		so that
		\begin{equation}\label{eq-linear-approximation-phi}
			\begin{aligned}
				(\Up+\uha^{(1)})\pt_1\varphi_{\delta}-\delta\Delta\varphi_{\delta}+\Phi^\ep\di\bm v={}&\ep^2h,&&\text{in }\Omega^*,\\
				\varphi_{\delta}={}&\varphi_{\rm in},&&\text{on }\Sigma_1^*,\\
				\frac{\pt\varphi_{\delta}}{\pt\bm n}={}&0,&&\text{on }\Sigma_0^*\cup\Sigma_2^*.
			\end{aligned}
		\end{equation}
		The right-hand side \(-\Phi^\ep\di\bm v+\ep^2h\) belongs to
        \(L^2(\Omega^*)\). 
		
		Then, we test the bilinear form of the second equation in \eqref{eq-linear-approximation} by \(\bm w\in V\). Since \(\mu+\nu\geq0\), it holds that 
		\begin{equation}\label{eq-L-M-u}
			\begin{aligned}
				&\mu\int_{\Omega^*}\nabla\bm w\colon\nabla\bm w\,\dd\bm y+(\mu+\nu)\int_{\Omega^*}|\di\bm w|^2\,\dd\bm y+\int_{\Omega^*}\Up\pt_1\bm w\cdot\bm w\,\dd\bm y\\
			={}&\mu\int_{\Omega^*}\nabla\bm w\colon\nabla\bm w\,\dd\bm y+(\mu+\nu)\int_{\Omega^*}|\di\bm w|^2\,\dd\bm y-\frac{1}{2}\int_{\Omega^*}\pt_1(\Up)|\bm w|^2\,\dd\bm y
			\geq {} \frac\mu2\|\nabla\bm w\|_{0,2;\Omega^*}^2.
			\end{aligned}
		\end{equation}
	        For given \(\bm v\), the velocity forcing is the bounded functional
        \[
            \bm w\longmapsto
            \int_{\Omega^*}S(\bm v)\di\bm w\,\dd\bm y
            +\ep^2\langle\bm H,\bm w\rangle,\qquad \bm w\in V,
        \]
        where
        \[
            |\langle\bm H,\bm w\rangle|
            \leq\|\bm H\|_{V^\star}\|\bm w\|_{1,2;\Omega^*}.
        \]
        Thus, Lax--Milgram defines a continuous affine map
        \begin{equation*}
			T\colon H^1(\Omega^*;\mathbb R^2)\to H^1(\Omega^*;\mathbb R^2)\qquad
			\bm v\mapsto \bm u_{\delta},
        \end{equation*}
		so that
		\begin{equation}\label{eq-linear-approximation-u}
			\begin{aligned}
				\ep^2\Up\pt_1\bm u_{\delta}-\ep^2\mu\Delta\bm u_{\delta} - \ep^2(\mu+\nu)\nabla\di\bm u_{\delta}
				={}&-\nabla S(\bm v)+\ep^2\bm H,&&\text{in }\Omega^*,\\
				\bm n \cdot\mathbb{T}(\bm u_{\delta})\cdot\bm \tau={}&\bm n \cdot\bm u_{\delta}=  0,& &\text{on }\Sigma_0^*,\\
				\bm u_{\delta}={}& \bm 0,      &&\text{on }\Sigma_i^*.
			\end{aligned}
		\end{equation}
		
        To prove compactness, let \((\bm v_n)\) be bounded in
        \(H^1(\Omega^*;\mathbb R^2)\). The scalar solution map gives a
        bounded sequence \(S(\bm v_n)\) in \(H^1(\Omega^*)\), for fixed
        \(\delta>0\). By Rellich's theorem, a subsequence converges strongly
        in \(L^2(\Omega^*)\). Subtract the two weak velocity equations and
        test by \(T\bm v_n-T\bm v_m\in V\). Then, \eqref{eq-L-M-u} gives
        \begin{equation}\label{eq-u-enhance-regularity}
            \begin{aligned}
                \frac{\ep^2\mu}{2}\|\nabla(T\bm v_n-T\bm v_m)\|_{0,2;\Omega^*}^2
                &\leq\left|\int_{\Omega^*}
                (S(\bm v_n)-S(\bm v_m))\di(T\bm v_n-T\bm v_m)\,\dd\bm y\right|\\
                &\leq C\|S(\bm v_n)-S(\bm v_m)\|_{0,2;\Omega^*}
                \|T\bm v_n-T\bm v_m\|_{1,2;\Omega^*}.
            \end{aligned}
        \end{equation}
        Poincar\'e's inequality yields
        \[
            \|T\bm v_n-T\bm v_m\|_{1,2;\Omega^*}
            \leq C\ep^{-2}\mu^{-1}\|S(\bm v_n)-S(\bm v_m)\|_{0,2;\Omega^*}.
        \]
        Therefore, \(T\bm v_n\) has a strongly convergent subsequence in
        \(H^1(\Omega^*;\mathbb R^2)\).
        As a result, \(T\) is a compact mapping from \(H^1\) into itself. Taking \(\mathfrak{B}=H^1(\Omega^*;\mathbb R^2)\) in Theorem~\ref{thm-shauder-fixed-point}, then the equation \(\bm u_{\delta}=\sigma T\bm u_{\delta}\) reads
		\begin{equation}\label{eq-linear-approximation-u-fix-point}
			\begin{aligned}
				\ep^2\Up\pt_1\bm u_{\delta}-\ep^2\mu\Delta\bm u_{\delta} -\ep^2 (\mu+\nu)\nabla\di\bm u_{\delta}
				={}&\sigma\left(-\nabla S(\bm u_{\delta})+\ep^2\bm H\right),&&\text{in }\Omega^*,\\
				\bm n \cdot\mathbb{T}(\bm u_{\delta})\cdot\bm \tau={}&\bm n \cdot\bm u_{\delta}=  0,& &\text{on }\Sigma_0^*,\\
				\bm u_{\delta}={}& \bm 0,      &&\text{on }\Sigma_i^*.
			\end{aligned}
		\end{equation}		
		Here, \(S(\bm u_\delta)=\varphi_\delta\), and \(0\leq\sigma\leq1\).

        To justify the scalar integrations below for \(H^1\) inlet data,
        first approximate \(\varphi_{\rm in}\) in \(H^1(\Sigma_1^*)\) by
        smooth functions with vanishing derivative at the endpoints,
        and approximate \(\ep^2h-\Phi^\ep\di\bm u_\delta\) in
        \(L^2(\Omega^*)\). For these scalar problems, even reflection at
        the horizontal walls and mixed Dirichlet--Neumann elliptic
        regularity give \(H^2\) solutions. Coercivity gives convergence
        in \(H^1(\Omega^*)\) for fixed \(\delta\); the estimate below,
        applied to differences, also gives convergence of the displayed
        derivative traces. Thus, testing the first equation in \eqref{eq-linear-approximation} by \(\pt_1\varphi_\delta\) yields
        \begin{align*}
			&\int_{\Omega^*}(\Up+\uha^{(1)})(\pt_1\varphi_{\delta})^2\dd \bm y+\frac{\delta}{2}\int_{-1}^1\left((\pt_1\varphi_{\delta})^2(0,y_2)+(\pt_2\varphi_{\delta})^2(1,y_2)\right)\dd y_2\\
			={}&\frac{\delta}{2}\int_{-1}^1(\pt_2\varphi_{\delta})^2(0,y_2)\dd y_2
			+\int_{\Omega^*}(-\Phi^\ep\di \bm u_{\delta}+\ep^2h)\pt_1\varphi_{\delta}\dd \bm y,
		\end{align*}	
		which gives
		\begin{equation}\label{eq-linear-approximation-phi-energy-1}
			\begin{aligned}
				&\|\pt_1\varphi_{\delta}\|_{0,2;\Omega^*}+\sqrt{\delta}\left(\|\pt_1\varphi_{\delta}(0,\cdot)\|_{0,2;\Sigma_1^*}+\|\pt_2\varphi_{\delta}(1,\cdot)\|_{0,2;\Sigma_2^*}\right)
				\\
				\leq{}&C\left(\ep^2\|h\|_{0,2;\Omega^*}+\sqrt{\delta}\|\pt_2\varphi_{\rm in}\|_{0,2;\Sigma_1^*}+\|\bm u_{\delta}\|_{1,2;\Omega^*}\right).
			\end{aligned}
		\end{equation}
		Testing the first equation in \eqref{eq-linear-approximation} by \(\varphi_\delta\) gives
		\begin{equation}\label{eq-linear-approximation-phi-energy-0}
			\begin{aligned}
				&\frac{1}{2}\int_{-1}^1(\Up+\uha^{(1)})\varphi_{\delta}^2(1,y_2)\dd y_2
				-\frac{1}{2}\int_{-1}^1(\Up+\uha^{(1)})\varphi_{\delta}^2(0,y_2)\dd y_2\\
				&+\delta\int_{-1}^1\varphi_{\delta}\pt_1\varphi_{\delta}(0,y_2)\dd y_2
				+\delta\int_{\Omega^*}|\nabla\varphi_{\delta}|^2\dd\bm y+\int_{\Omega^*}\Phi^\ep\varphi_{\delta}\di \bm u_{\delta}\dd\bm y\\
				={}&\frac{1}{2}\int_{\Omega^*}\varphi_{\delta}^2\pt_1(\Up+\uha^{(1)})\dd \bm y
				+\int_{\Omega^*}(\ep^2h)\varphi_{\delta}\dd \bm y.
			\end{aligned}
		\end{equation}
		
        Note that 
        \(\Phi^\ep\bm u_\delta\in V\) and 
        \[
            \|\Phi^\ep\bm u_\delta\|_{1,2;\Omega^*}
            \leq C\|\bm u_\delta\|_{1,2;\Omega^*}.
        \]
        Therefore, we have
        \[
            \sigma\ep^2|\langle\bm H,\Phi^\ep\bm u_\delta\rangle|
            \leq C\sigma\ep^2\|\bm H\|_{V^\star}\|\bm u_\delta\|_{1,2;\Omega^*}.
        \]
        For the transport term, integration in \(y_1\) gives
        \begin{align*}
            \ep^2\int_{\Omega^*}\Phi^\ep\Up\pt_1\bm u_\delta\cdot\bm u_\delta\,\dd\bm y
            ={}&\frac{\ep^2}{2}\left[\int_{-1}^{1}
            \Phi^\ep\Up|\bm u_\delta|^2(y_1,y_2)\,\dd y_2\right]_{y_1=0}^{y_1=1}\\
            -\frac{\ep^2}{2}\int_{\Omega^*}\pt_1(\Phi^\ep\Up)
            |\bm u_\delta|^2\,\dd\bm y ={}&-\frac{\ep^2}{2}\int_{\Omega^*}\pt_1(\Phi^\ep\Up)
            |\bm u_\delta|^2\,\dd\bm y,
        \end{align*}
        since \(\bm u_\delta=\bm0\) at \(y_1=0,1\).
        Testing the weak form of \eqref{eq-linear-approximation-u-fix-point}
        by \(\Phi^\ep\bm u_\delta\) leads to
        \begin{align*}
			&-\sigma\int_{\Omega^*}\Phi^\ep\varphi_{\delta}\di \bm u_{\delta}\dd \bm y
			+\ep^2\mu\int_{\Omega^*}\Phi^\ep|\nabla \bm u_{\delta}|^2\dd \bm y
			+\ep^2(\mu+\nu)\int_{\Omega^*}\Phi^\ep(\di\bm u_{\delta})^2\dd \bm y\\
			={}&\sigma\ep^2\langle\bm H,\Phi^\ep\bm u_\delta\rangle
			+\sigma\int_{\Omega^*}\varphi_\delta\nabla\Phi^\ep
            \cdot\bm u_\delta\,\dd\bm y
			+\frac{\ep^2}{2}\int_{\Omega^*}\pt_1(\Phi^\ep\Up)
            |\bm u_\delta|^2\,\dd\bm y\\
			&-\ep^2\mu\int_{\Omega^*}\nabla\bm u_\delta:
            (\bm u_\delta\otimes\nabla\Phi^\ep)\,\dd\bm y-\ep^2(\mu+\nu)\int_{\Omega^*}\di\bm u_\delta\,
            \bm u_\delta\cdot\nabla\Phi^\ep\,\dd\bm y\\
			\coloneq{}&\sigma\ep^2\langle\bm H,\Phi^\ep\bm u_\delta\rangle+\sum_{i=1}^4I_{\Phi,i}.
		\end{align*}
      
        By \eqref{eq-Phi-smallness}, \eqref{eq-up-uha-bounds}, H\"older's
        inequality, and Poincar\'e's inequality,
        \begin{equation*}
            |I_{\Phi,1}| \leq\sigma\|\nabla\Phi^\ep\|_{0,\infty;\Omega^*}
            \|\varphi_\delta\|_{0,2;\Omega^*}\|\bm u_\delta\|_{0,2;\Omega^*}
            \leq C\sigma\ep^2\|\varphi_\delta\|_{0,2;\Omega^*}
            \|\bm u_\delta\|_{1,2;\Omega^*}.
        \end{equation*}
        For the second term, the product rule reads
        \[
            \pt_1(\Phi^\ep\Up)=\Up\pt_1\Phi^\ep+\Phi^\ep\pt_1\Up.
        \]
        Note that
        \(\|\pt_1\Up\|_{0,\infty;\Omega^*}\leq C\ep^2\) and
        \(\|\pt_1\Phi^\ep\|_{0,\infty;\Omega^*}\leq C\ep^2\).
        The uniform bounds on \(\Up\) and \(\Phi^\ep\) give
        \begin{equation*}
            |I_{\Phi,2}| \leq C\ep^2\bigl(\|\pt_1\Phi^\ep\|_{0,\infty;\Omega^*}
            +\|\pt_1\Up\|_{0,\infty;\Omega^*}\bigr)
            \|\bm u_\delta\|_{0,2;\Omega^*}^2
            \leq C\ep^4\|\bm u_\delta\|_{1,2;\Omega^*}^2.
        \end{equation*}
        For the two viscous remainders,
        \begin{align*}
            |I_{\Phi,3}|
            &\leq\ep^2\mu\|\nabla\Phi^\ep\|_{0,\infty;\Omega^*}
            \|\nabla\bm u_\delta\|_{0,2;\Omega^*}\|\bm u_\delta\|_{0,2;\Omega^*}
            \leq C\ep^4\mu\|\bm u_\delta\|_{1,2;\Omega^*}^2,\\
            |I_{\Phi,4}|
            &\leq\ep^2|\mu+\nu|\|\nabla\Phi^\ep\|_{0,\infty;\Omega^*}
            \|\di\bm u_\delta\|_{0,2;\Omega^*}\|\bm u_\delta\|_{0,2;\Omega^*}\\
            &\leq C\ep^4|\mu+\nu|\|\bm u_\delta\|_{1,2;\Omega^*}^2
            \leq C\ep^4(\mu+|\nu|)\|\bm u_\delta\|_{1,2;\Omega^*}^2.
        \end{align*}
        
        Combining the above four bounds yields
		\begin{equation*}
			   \left|\sum_{i=1}^4I_{\Phi,i}\right|
            \leq C\sigma\ep^2\|\varphi_\delta\|_{0,2;\Omega^*}
            \|\bm u_\delta\|_{1,2;\Omega^*}
			+C\ep^4(1+\mu+|\nu|)\|\bm u_\delta\|_{1,2;\Omega^*}^2.
		\end{equation*}
 
       As a result, we obtain
        \begin{equation}\label{eq-linear-approximation-u-energy-0}
			\begin{aligned}
				&-\sigma\int_{\Omega^*}\Phi^\ep\varphi_{\delta}\di \bm u_{\delta}\dd \bm y
				+\frac{\ep^2\mu}{2}\|\nabla \bm u_{\delta}\|_{0,2;\Omega^*}^2\\
				\leq{}&C\sigma\ep^2\|\bm H\|_{V^\star}\|\bm u_{\delta}\|_{1,2;\Omega^*}
				+C\ep^2\|\bm u_{\delta}\|_{1,2;\Omega^*}\|\varphi_{\delta}\|_{0,2;\Omega^*}
				+C\ep^4(1+\mu+|\nu|)\|\bm u_{\delta}\|_{1,2;\Omega^*}^2.
			\end{aligned}
		\end{equation}
		
		Adding \(\sigma\) times \eqref{eq-linear-approximation-phi-energy-0}
        to \eqref{eq-linear-approximation-u-energy-0} cancels the pressure term. The estimates in \eqref{eq-up-uha-bounds} and the restriction that \( (1+\mu+|\nu|)\ep^2\leq1\) give
        \begin{align*}
			&\frac{\sigma}{2}c_0\int_{-1}^1\varphi_{\delta}^2(1,y_2)\dd y_2
			+\sigma\delta\int_{\Omega^*}|\nabla\varphi_{\delta}|^2\dd\bm y+\frac{\ep^2\mu}{2}\int_{\Omega^*}|\nabla \bm u_{\delta}|^2\dd \bm y\\
			\leq{}&\frac{\sigma}{2}C_0\int_{-1}^1\varphi_{\delta}^2(0,y_2)\dd y_2+C\ep^2\int_{\Omega^*}\varphi_{\delta}^2\dd \bm y
			+\int_{\Omega^*}\sigma(\ep^2h)\varphi_{\delta}\dd \bm y-\sigma\delta\int_{-1}^1\varphi_{\delta}\pt_1\varphi_{\delta}(0,y_2)\dd y_2\\
			&
			+C\ep^2\|\bm u_{\delta}\|_{1,2;\Omega^*}(\|\varphi_{\delta}\|_{0,2;\Omega^*}+\|\bm u_{\delta}\|_{1,2;\Omega^*})
			+C\ep^2\|\bm H\|_{V^\star}\|\bm u_{\delta}\|_{1,2;\Omega^*}\\
			\coloneq{}&\frac{C_0\sigma}{2}\int_{-1}^1\varphi_{\delta}^2(0,y_2)\dd y_2+C\ep^2\int_{\Omega^*}\varphi_{\delta}^2\dd \bm y+\sum_{i=1}^4I_{{\rm low},i},
		\end{align*}
		where
\begin{align*}
I_{{\rm low},1}
&=\sigma\ep^2\int_{\Omega^*}
h\varphi_\delta\,\dd\bm y,\qquad
I_{{\rm low},2} =-\sigma\delta\int_{-1}^1
\varphi_\delta\pt_1\varphi_\delta(0,y_2)\,\dd y_2,\\
I_{{\rm low},3}
&=C\ep^2\|\bm u_\delta\|_{1,2;\Omega^*}
\left(
\|\varphi_\delta\|_{0,2;\Omega^*}
+\|\bm u_\delta\|_{1,2;\Omega^*}
\right),\qquad
I_{{\rm low},4} =C\ep^2\|\bm H\|_{V^\star}
\|\bm u_\delta\|_{1,2;\Omega^*}.
\end{align*}
		By Cauchy--Schwarz and Young's inequality,
\begin{align*}
|I_{{\rm low},1}|
&\leq
\sigma\ep^2
\|h\|_{0,2;\Omega^*}
\|\varphi_\delta\|_{0,2;\Omega^*}
\leq
C\ep^2\|h\|_{0,2;\Omega^*}^2
+C\ep^2\|\varphi_\delta\|_{0,2;\Omega^*}^2,\\
|I_{{\rm low},2}|
&\leq
\sigma\delta
\|\varphi_\delta(0,\cdot)\|_{0,2;\Sigma_1^*}
\|\pt_1\varphi_\delta(0,\cdot)\|_{0,2;\Sigma_1^*}\\
&\leq
\frac{\sigma\delta}{2\ep^2}
\|\varphi_\delta(0,\cdot)\|_{0,2;\Sigma_1^*}^2
+\frac{\sigma\delta\ep^2}{2}
\|\pt_1\varphi_\delta(0,\cdot)\|_{0,2;\Sigma_1^*}^2
\leq
\frac{\sigma}{2}
\|\varphi_{\rm in}\|_{0,2;\Sigma_1^*}^2
+\frac{\sigma\delta\ep^2}{2}
\|\pt_1\varphi_\delta(0,\cdot)\|_{0,2;\Sigma_1^*}^2,\\
|I_{{\rm low},3}|
&\leq
C\ep^2
\|\bm u_\delta\|_{1,2;\Omega^*}
\|\varphi_\delta\|_{0,2;\Omega^*}
+C\ep^2
\|\bm u_\delta\|_{1,2;\Omega^*}^2
\leq
C\ep^2
\|\varphi_\delta\|_{0,2;\Omega^*}^2
+C\ep^2
\|\bm u_\delta\|_{1,2;\Omega^*}^2,\\
|I_{{\rm low},4}|
&\leq
C\ep^2
\|\bm H\|_{V^\star}
\|\bm u_\delta\|_{1,2;\Omega^*}
\leq
\ep^2
\|\bm u_\delta\|_{1,2;\Omega^*}^2
+C\ep^2
\|\bm H\|_{V^\star}^2,
\end{align*}
where the estimate of \(I_{{\rm low},2}\) uses
\(\delta\leq\ep^2\) and
\(\varphi_\delta=\varphi_{\rm in}\) on \(\Sigma_1^*\).

		Substituting the preceding four estimates and using
\(\varphi_\delta=\varphi_{\rm in}\) on \(\Sigma_1^*\), we obtain
		\begin{equation}\label{eq-linear-approximation-phi-u-energy}
			\begin{aligned}
				&\sigma\delta\int_{\Omega^*}|\nabla\varphi_{\delta}|^2\dd\bm y+\frac{\ep^2\mu}{4}\int_{\Omega^*}|\nabla \bm u_{\delta}|^2\dd \bm y
				\\
				\leq{}&C\|\varphi_{\rm in}\|_{0,2;\Sigma_1^*}^2+C\ep^2\left(\|h\|_{0,2;\Omega^*}^2+\|\bm H\|_{V^\star}^2\right)+C\ep^2\|\varphi_{\delta}\|_{0,2;\Omega^*}^2+C\ep^2\|\bm u_{\delta}\|_{1,2;\Omega^*}^2\\
				&+\frac{\ep^2\sigma\delta}{2}\|\pt_1\varphi_{\delta}\|_{0,2;\Sigma_1^*}^2,
			\end{aligned}
		\end{equation}
		where we used the fact that \(0\le \delta\le \ep^2\).
				
		From \eqref{eq-linear-approximation-phi-energy-1}, it holds that
		\begin{equation*}
            \ep\|\varphi_{\delta}\|_{0,2;\Omega^*}+\ep\sqrt{\delta}\|\pt_1\varphi_{\delta}\|_{0,2;\Sigma_1^*} \leq C\ep\bigl(\ep^2\|h\|_{0,2;\Omega^*}+\sqrt{\delta}\|\pt_2\varphi_{\rm in}\|_{0,2;\Sigma_1^*}
            +\|\bm u_{\delta}\|_{1,2;\Omega^*}+\|\varphi_{\rm in}\|_{0,2;\Sigma_1^*}\bigr).
		\end{equation*}
					Substituting the above inequality into \eqref{eq-linear-approximation-phi-u-energy},
        together with using Poincar\'e's inequality and \(\delta\leq\ep^2\leq1\), gives
        \[
            \sigma\delta\|\nabla\varphi_\delta\|_{0,2;\Omega^*}^2
            +(c_1\mu-C_1)\ep^2\|\bm u_\delta\|_{1,2;\Omega^*}^2
            \leq C\|\varphi_{\rm in}\|_{1,2;\Sigma_1^*}^2
            +C\ep^2\bigl(\|h\|_{0,2;\Omega^*}^2
            +\|\bm H\|_{V^\star}^2\bigr),
        \]
        with \(c_1,C_1>0\) independent of \(\sigma,\delta,\ep,\mu,\nu\). Since \(\sigma\in[0,1]\) and \(0<\delta\leq\min\{\ep^2,c_0/4\}\),
        choosing \(\mu_1\geq\max\{1,2C_1/c_1\}\) yields, 
        \begin{equation*}
					\|\bm u_\delta\|_{1,2;\Omega^*}\leq C\ep^{-1}\mu^{-\frac{1}{2}}\|\varphi_{\rm in}\|_{1,2;\Sigma_1^*}+C\mu^{-\frac{1}{2}}\left(\|h\|_{0,2;\Omega^*}+\|\bm H\|_{V^\star}\right).
				\end{equation*}
			Using \(\ep\sqrt\mu\leq1\) and \(\sqrt\delta\leq1\) to absorb
        the unweighted inlet terms gives
				\begin{equation}\label{eq-energy-estimate-linear-equation}
				\|\varphi_{\delta}\|_{0,2;\Omega^*}+\sqrt{\delta}\|\pt_1\varphi_{\delta}\|_{0,2;\Sigma_1^*}
			\leq C(\ep^2+\mu^{-\frac{1}{2}})\|h\|_{0,2;\Omega^*}+C\mu^{-\frac{1}{2}}\|\bm H\|_{V^\star}
						+C\ep^{-1}\mu^{-\frac{1}{2}}\|\varphi_{\rm in}\|_{1,2;\Sigma_1^*},
			\end{equation}
		ensuring \(T\) satisfies the condition of Theorem~\ref{thm-shauder-fixed-point}. Thus, \(T\) has a fixed point \(\bm u_{\delta}\) in \(H^1\). Furthermore, there exist \(\varphi\in L^2(\Omega^*)\) and \(\bm u\in V\) such that
		\begin{equation*}
			\varphi_{\delta}\rightharpoonup \varphi\text{ weakly in }L^2(\Omega^*),\qquad
			\bm u_{\delta}\rightharpoonup \bm u\text{ weakly in }H^1(\Omega^*),
		\end{equation*}
		and
		\begin{align*}
				\|\nabla\bm u\|_{0,2;\Omega^*}\leq{}& C\ep^{-1}\mu^{-\frac{1}{2}}\|\varphi_{\rm in}\|_{1,2;\Sigma_1^*}+C\mu^{-\frac{1}{2}}\left(\|h\|_{0,2;\Omega^*}+\|\bm H\|_{V^\star}\right),\\
\|\varphi\|_{0,2;\Omega^*}
			\leq{}& C(\ep^2+\mu^{-\frac{1}{2}})\|h\|_{0,2;\Omega^*}+C\mu^{-\frac{1}{2}}\|\bm H\|_{V^\star}
			+C\ep^{-1}\mu^{-\frac{1}{2}}\|\varphi_{\rm in}\|_{1,2;\Sigma_1^*}.
		\end{align*}
			
		For these fixed points with \(\sigma=1\). The preceding estimates give
        \(\sqrt\delta\|\nabla\varphi_\delta\|_{0,2;\Omega^*}\leq C_{\ep,\mu,\nu}\)
        and \(\sqrt\delta\|\pt_1\varphi_\delta\|_{0,2;\Sigma_1^*}
        \leq C_{\ep,\mu,\nu}\). Consequently, 
        \[
            \|\delta\Delta\varphi_\delta\|_{H^{-1}(\Omega^*)}
            \leq\delta\|\nabla\varphi_\delta\|_{0,2;\Omega^*}\to0,
            \quad
            \delta\|\pt_1\varphi_\delta\|_{0,2;\Sigma_1^*}\to0,\qquad \text{as }\delta\to 0.
         \]

        For \(\xi\in C^1(\overline{\Omega^*})\) with
        \(\xi|_{\Sigma_2^*}=0\), integration of the approximate continuity
        equation in \eqref{eq-linear-approximation} leads to
        \begin{align*}
            &-\int_{\Sigma_1^*}(\Up+\uha^{(1)})\varphi_{\rm in}\xi\,\dd s
            +\int_{\Omega^*}\left[\Phi^\ep\xi\di\bm u_\delta
            -\varphi_\delta\pt_1\bigl((\Up+\uha^{(1)})\xi\bigr)\right]\dd\bm y\\
            &\quad+\delta\int_{\Omega^*}\nabla\varphi_\delta\cdot\nabla\xi\,\dd\bm y
            +\delta\int_{\Sigma_1^*}\pt_1\varphi_\delta\xi\,\dd s
            =\ep^2\int_{\Omega^*}h\xi\,\dd\bm y.
        \end{align*}
        Both viscous terms vanish as \(\delta \to 0\). Weak convergence then gives
        exactly \eqref{eq-weak-continuity-transformed}. Testing the
        approximate momentum equation in \eqref{eq-linear-approximation} by any fixed \(\bm\eta\in V\), its
        right-hand side is \(\ep^2\langle\bm H,\bm\eta\rangle\),
        independent of \(\delta\). The weak convergences of \(\bm u_\delta\)
        in \(H^1(\Omega^*)\) and of \(\varphi_\delta\) in \(L^2(\Omega^*)\)
        therefore yields \eqref{eq-weak-momentum-transformed}.

        The continuity equation of \eqref{eq-linear-problem-1} implies
        \(\pt_1\varphi\in L^2(\Omega^*)\) and the inlet trace of \(\varphi\) is
        \(\varphi_{\rm in}\) by \eqref{eq-weak-continuity-transformed}. Hence,
        \[
            \varphi(y_1,y_2)=\varphi_{\rm in}(y_2)
            +\int_0^{y_1}\frac{\ep^2h-\Phi^\ep\di\bm u}
            {\Up+\uha^{(1)}}(s,y_2)\,\dd s,
        \]
        and
        \begin{align*}
            \|\varphi\|_{L^\infty(0,1;L^2(-1,1))}
            &\leq C\bigl(\|\varphi_{\rm in}\|_{0,2;\Sigma_1^*}
            +\ep^2\|h\|_{0,2;\Omega^*}+\|\bm u\|_{1,2;\Omega^*}\bigr)\\
            &\leq C(\ep^2+\mu^{-1/2})\|h\|_{0,2;\Omega^*}
            +C\mu^{-1/2}\|\bm H\|_{V^\star}
            +C\ep^{-1}\mu^{-1/2}\|\varphi_{\rm in}\|_{1,2;\Sigma_1^*}.
        \end{align*}

     Applying these estimates to the difference of two weak solutions with the same data yields $\varphi=0$ and $\bm u=\bm0$, proving uniqueness.
    \end{proof}
	\subsection{Higher regularity}

    \begin{proposition}\label{prop-H-2}
        Assume \eqref{as:1}--\eqref{as:3}. Let
        \((\varphi,\bm u)\in L^\infty(L^2(\Omega^*))\times V\) be the
        unique weak solution of \eqref{eq-linear-problem-1}. There exists
        \(\mu_2>0\) such that, for each
        \(\mu>\mu_2\), there is
        \(\ep_2=\ep_2(\mu,\nu,\fa)>0\) such that, for \(0<\ep<\ep_2\),
        \[
            (\varphi,\bm u)\in H^1(\Omega^*)\times H^2(\Omega^*)
        \]
        and
        \begin{equation}\label{eq-H-2}
            \begin{aligned}
                \ep^2\|\nabla\varphi\|_{0,2;\Omega^*}
                \leq{}&C\ep^{-1}\mu^{-1/2}
                \|\varphi_{\rm in}\|_{1,2;\Sigma_1^*}
                +C(\ep^2+\mu^{-1/2})\ep^2\|\pt_2h\|_{0,2;\Omega^*}\\
                &+C(\mu^{-1}+\ep^2\mu^{-1/2})\|\bm H\|_{V^\star}
                +C\ep^2\mu^{-1/2}\|\bm H\|_{0,2;\Omega^*}
                +C(\ep^2+\mu^{-1/2})\|h\|_{0,2;\Omega^*},\\
                \ep^2\|\nabla^2\bm u\|_{0,2;\Omega^*}
                \leq{}&C\ep^{-1}\mu^{-1}
                \|\varphi_{\rm in}\|_{1,2;\Sigma_1^*}
                +C\mu^{-1/2}\ep^2\|\pt_2h\|_{0,2;\Omega^*}\\
                &+C(\mu^{-1}+\ep^2\mu^{-1/2})\|\bm H\|_{V^\star}
                +C\ep^2\mu^{-1/2}\|\bm H\|_{0,2;\Omega^*}
                +C\mu^{-1/2}\|h\|_{0,2;\Omega^*}.
            \end{aligned}
        \end{equation}
        Here, \(C=C(\fa,\Tf,\Omega^*)\) is independent of
        \(\ep,\mu,\nu\).
            \end{proposition}
    \begin{proof}
          Proposition~\ref{prop-linear-equation} and the continuity equation of \eqref{eq-linear-problem-1} give
        \begin{align}
            \|\bm u\|_{1,2;\Omega^*}
            &\leq C\ep^{-1}\mu^{-1/2}
            \|\varphi_{\rm in}\|_{1,2;\Sigma_1^*}
            +C\mu^{-1/2}\bigl(\|h\|_{0,2;\Omega^*}
            +\|\bm H\|_{V^\star}\bigr),
            \label{eq-H2-first-order}\\
            \|\pt_1\varphi\|_{0,2;\Omega^*}
            &\leq C\ep^2\|h\|_{0,2;\Omega^*}
            +C\|\bm u\|_{1,2;\Omega^*}.
            \label{eq-phi-derivative-1}
        \end{align}
       
        In addition to the restrictions in Proposition~\ref{prop-linear-equation},
        we require
        \begin{equation}\label{eq-H2-parameter-choice}
            \mu\geq1,\qquad \ep\leq1,\qquad
            \ep\sqrt\mu\leq1,\qquad
            \ep^2(1+\mu+|\nu|)\leq1.
        \end{equation}
        
        On \(\Omega_{\rm ext}^*\), we use the extensions defined in
        Table \ref{tab-symmetric-extension}. By the boundary conditions on \(\Sigma_0^*\) and the standard
properties of even-odd reflection, we have
\begin{align*}
    &\bm u_{\rm ext}\in H^1(\Omega_{\rm ext}^*;\mathbb R^2),
&&
\bm H_{\rm ext}\in L^2(\Omega_{\rm ext}^*;\mathbb R^2),&
&
h_{\rm ext}\in H^1(\Omega_{\rm ext}^*),\\
    &\uha_{\rm ext}^{(1)}
\in W^{2,p}(\Omega_{\rm ext}^*),&&\Up_{\rm ext}\in W^{1,\infty}(\Omega_{\rm ext}^*),&&\Phi^\ep_{\rm ext}\in W^{1,\infty}(\Omega_{\rm ext}^*),\\
&\varphi_{\rm ext}\in L^2(\Omega_{\rm ext}^*),&
&\pt_1\varphi_{\rm ext}\in L^2(\Omega_{\rm ext}^*),
\end{align*}
and 
\begin{align*}
    \|\uha_{\rm ext}^{(1)}\|_{2,p;\Omega_{\rm ext}^*}
\leq{}& C\ep^2,&
\|\Up_{\rm ext}\|_{1,\infty;\Omega_{\rm ext}^*}\leq{}& C,&
\|\Phi^\ep_{\rm ext}-1\|_{1,\infty;\Omega_{\rm ext}^*}
\leq{}& C\ep^2.
\end{align*}

By the above extensions and the weak formulation of
\eqref{eq-linear-problem-1}, the reflected functions satisfy the
momentum equation on \(\Omega_{\rm ext}^*\) in the weak sense, namely,
for every
\(\bm\eta\in H_0^1(\Omega_{\rm ext}^*;\mathbb R^2)\),
\begin{equation}\label{eq-weak-solution-extended}
\begin{aligned}
&\ep^2\int_{\Omega_{\rm ext}^*}
\left[
\mu\nabla\bm u_{\rm ext}:\nabla\bm\eta
+(\mu+\nu)\di\bm u_{\rm ext}\di\bm\eta
\right]\dd\bm y
-\int_{\Omega_{\rm ext}^*}
\varphi_{\rm ext}\di\bm\eta\,\dd\bm y
\\
&\qquad=
\ep^2\int_{\Omega_{\rm ext}^*}
\left(
\bm H_{\rm ext}
-\Up_{\rm ext}\pt_1\bm u_{\rm ext}
\right)\cdot\bm\eta\,\dd\bm y.
\end{aligned}
\end{equation}

     Then, fix \(0<|r|<1/2\). On \(\Omega_r^*=(0,1)\times(-3+|r|,3-|r|)\), we introduce the notation
	 \[\triangle_2^rf(y_1,y_2)
            \coloneq\frac{f(y_1,y_2+r)-f(y_1,y_2)}{r}.\]
             The product rule
        \(\triangle_2^r(fg)=f\triangle_2^rg
        +(\triangle_2^rf)g(y_1,y_2+r)\) yields
        \begin{equation}\label{eq-weak-solution-extended-2}
            \begin{aligned}
                &(\Up_{\rm ext}+\uha_{\rm ext}^{(1)})\pt_1\triangle_2^r\varphi_{\rm ext}
                +\Phi^\ep_{\rm ext}\di\triangle_2^r\bm u_{\rm ext}\\
                ={}&\ep^2\triangle_2^rh_{\rm ext}
                -\triangle_2^r(\Up_{\rm ext}+\uha_{\rm ext}^{(1)})\,
                \pt_1\varphi_{\rm ext}(y_1,y_2+r)
                -\triangle_2^r\Phi^\ep_{\rm ext}\,
                \di\bm u_{\rm ext}(y_1,y_2+r)
                \quad\text{in }\Omega_r^*.
            \end{aligned}
        \end{equation}
        Choose \(\psi\in C_0^\infty(-2,2)\), with \(0\leq\psi\leq1\)
        and \(\psi=1\) on \([-1,1]\), and set
        \[
            \bm v(y_1,y_2)=\psi(y_2)^2\Phi^\ep_{\rm ext}(y_1,y_2)(\triangle_2^r\bm u_{\rm ext})(y_1,y_2).
        \]
        For fixed \(r\), \(\triangle_2^r\bm u_{\rm ext}\in H^1(\Omega_r^*)\) and vanishes
        on \(y_1=0,1\). Thus, \(\bm v\), extended by zero, and
        \(-\triangle_2^{-r}\bm v\) belong to
        \(H_0^1(\Omega_{\rm ext}^*)\); the latter has transverse support
        in \((-5/2,5/2)\). Using it in \eqref{eq-weak-solution-extended} gives
        \begin{equation}\label{eq-weak-solution-extended-1}
            \begin{aligned}
                &\ep^2\int_{\Omega_r^*}
                \bigl[\mu\nabla\triangle_2^r\bm u_{\rm ext}:\nabla\bm v
                +(\mu+\nu)\di\triangle_2^r\bm u_{\rm ext}\di\bm v\bigr]\,\dd\bm y
                -\int_{\Omega_r^*}\triangle_2^r\varphi_{\rm ext}\di\bm v\,\dd\bm y\\
                ={}&-\ep^2\int_{\Omega_{\rm ext}^*}
                (\bm H_{\rm ext}-\Up_{\rm ext}\pt_1\bm u_{\rm ext})
                \cdot\triangle_2^{-r}\bm v\,\dd\bm y.
            \end{aligned}
        \end{equation}
        Since \(\pt_1\varphi_{\rm ext}\in L^2(\Omega_{\rm ext}^*)\), for each fixed \(r\)
        we have \(\triangle_2^r\varphi_{\rm ext}\in H^1((0,1);L^2(-2,2))\). Integration in \(y_1\)
        is therefore justified before any uniform bound is obtained.
     It follows from \eqref{eq-weak-solution-extended-2} that
        \begin{align*}
            &\int_{\Omega_r^*} \triangle_2^r\varphi_{\rm ext}\di\bm v\,\dd\bm y\\
            ={}&-\frac12\left[\int_{-3+|r|}^{3-|r|}
            (\Up_{\rm ext}+\uha_{\rm ext}^{(1)})(y_1,y_2)\psi^2|\triangle_2^r\varphi_{\rm ext}(y_1,y_2)|^2\,\dd y_2\right]_{y_1=0}^{y_1=1}\\
            &+\frac12\int_{\Omega_r^*}(\pt_1(\Up_{\rm ext}+\uha_{\rm ext}^{(1)}))\psi^2|\triangle_2^r\varphi_{\rm ext}|^2\,\dd\bm y\\
            &+\ep^2\int_{\Omega_r^*}\psi^2\triangle_2^r\varphi_{\rm ext}\triangle_2^rh_{\rm ext}\,\dd\bm y
            -\int_{\Omega_r^*}\psi^2\triangle_2^r\varphi_{\rm ext}\triangle_2^r(\Up_{\rm ext}+\uha_{\rm ext}^{(1)})\,
            \pt_1\varphi_{\rm ext}(y_1,y_2+r)\,\dd\bm y\\
            &-\int_{\Omega_r^*}\psi^2\triangle_2^r\varphi_{\rm ext}\triangle_2^r\Phi^\ep_{\rm ext}\,
            \di\bm u_{\rm ext}(y_1,y_2+r)\,\dd\bm y\\
            &+\int_{\Omega_r^*}\psi^2\triangle_2^r\varphi_{\rm ext}\triangle_2^r\bm u_{\rm ext}\cdot\nabla\Phi^\ep_{\rm ext}\,\dd\bm y
            +2\int_{\Omega_r^*}\Phi^\ep_{\rm ext}\psi\triangle_2^r\varphi_{\rm ext}\triangle_2^r\bm u_{\rm ext}\cdot\nabla\psi\,\dd\bm y\\
            \eqcolon{}&-\frac12\left[\int_{-3+|r|}^{3-|r|}
            (\Up_{\rm ext}+\uha_{\rm ext}^{(1)})(y_1,y_2)\psi^2|\triangle_2^r\varphi_{\rm ext}(y_1,y_2)|^2\,\dd y_2\right]_{y_1=0}^{y_1=1}
            +\sum_{j=1}^{6}I_{\varphi,r,j}.
        \end{align*}
        Also,
        \begin{align*}
            &\ep^2\int_{\Omega_r^*}\bigl[\mu\nabla\triangle_2^r\bm u_{\rm ext}:\nabla\bm v
            +(\mu+\nu)\di\triangle_2^r\bm u_{\rm ext}\di\bm v\bigr]\,\dd\bm y\\
            ={}&\ep^2\int_{\Omega_r^*}\Phi^\ep_{\rm ext}\psi^2
            \bigl[\mu|\nabla\triangle_2^r\bm u_{\rm ext}|^2+(\mu+\nu)(\di\triangle_2^r\bm u_{\rm ext})^2\bigr]\,\dd\bm y\\
            &+\ep^2\mu\int_{\Omega_r^*}\psi^2\nabla\triangle_2^r\bm u_{\rm ext}:
            (\triangle_2^r\bm u_{\rm ext}\otimes\nabla\Phi^\ep_{\rm ext})\,\dd\bm y\\
            &+2\ep^2\mu\int_{\Omega_r^*}\Phi^\ep_{\rm ext}\psi\nabla\triangle_2^r\bm u_{\rm ext}:
            (\triangle_2^r\bm u_{\rm ext}\otimes\nabla\psi)\,\dd\bm y\\
            &+\ep^2(\mu+\nu)\int_{\Omega_r^*}\psi^2\di\triangle_2^r\bm u_{\rm ext}\,
            \triangle_2^r\bm u_{\rm ext}\cdot\nabla\Phi^\ep_{\rm ext}\,\dd\bm y\\
            &+2\ep^2(\mu+\nu)\int_{\Omega_r^*}\Phi^\ep_{\rm ext}\psi\di\triangle_2^r\bm u_{\rm ext}\,
            \triangle_2^r\bm u_{\rm ext}\cdot\nabla\psi\,\dd\bm y\\
            \eqcolon{}&\ep^2\int_{\Omega_r^*}\Phi^\ep_{\rm ext}\psi^2
            \bigl[\mu|\nabla\triangle_2^r\bm u_{\rm ext}|^2+(\mu+\nu)(\di\triangle_2^r\bm u_{\rm ext})^2\bigr]\,\dd\bm y
            +\sum_{j=1}^{4}I_{u,r,j}.
        \end{align*}        
        The remaining terms \(I_{\varphi,r,j}\) and \(I_{u,r,j}\) in the above equalities will be estimated as follows.

        The difference-quotient inequality and reflection give
         \[
            \|\triangle_2^r\bm u_{\rm ext}\|_{0,2;\Omega_r^*}\leq C\|\bm u\|_{1,2;\Omega^*},
            \qquad
            \|\triangle_2^rh_{\rm ext}\|_{0,2;\Omega_r^*}
            \leq C\|\pt_2h\|_{0,2;\Omega^*}.
        \]
Noting that \(\pt_1\psi=0\), Poincar\'e's inequality in \(y_1\) gives
        \[
            \|\psi\triangle_2^r\bm u_{\rm ext}\|_{0,2;\Omega_r^*}\leq C\|\psi\pt_1\triangle_2^r\bm u_{\rm ext}\|_{0,2;\Omega_r^*}
            \leq C\|\psi\nabla\triangle_2^r\bm u_{\rm ext}\|_{0,2;\Omega_r^*}.
        \]
        Moreover, note that the reflected coefficients satisfy the following bounds, uniformly in \(r\):
        \begin{align*}
              &0<c_0\leq (\Up_{\rm ext}+\uha_{\rm ext}^{(1)})\leq C_0,\qquad
                \tfrac12\leq\Phi^\ep_{\rm ext}\leq\tfrac32,\qquad
                \|\Up_{\rm ext}\|_{1,\infty;\Omega_{\rm ext}^*}\leq C,\\
                &\|\pt_1(\Up_{\rm ext}+\uha_{\rm ext}^{(1)})\|_{L^\infty(\Omega_{\rm ext}^*)}
                +\|\nabla\Phi^\ep_{\rm ext}\|_{L^\infty(\Omega_{\rm ext}^*)}
                \leq C\ep^2,\\
                &\|\triangle_2^r(\Up_{\rm ext}+\uha_{\rm ext}^{(1)})\|_{L^\infty(\Omega_r^*)}\leq C,
                \qquad
                \|\triangle_2^r\Phi^\ep_{\rm ext}\|_{L^\infty(\Omega_r^*)}
                \leq C\ep^2.
        \end{align*}
        Then, we obtain
               \begin{equation}
            \label{eq-H-2-1}
            \begin{aligned}
                 \left|I_{\varphi,r,1}\right|
            &\leq C\ep^2\|\psi\triangle_2^r\varphi_{\rm ext}\|_{0,2;\Omega_r^*}^2,\\
            \left|I_{\varphi,r,2}\right|
			\leq{}& C\ep^2\|\psi\triangle_2^r\varphi_{\rm ext}\|_{0,2;\Omega_r^*}\|\pt_2h\|_{0,2;\Omega^*}
            \leq{} C\ep^2\|\psi\triangle_2^r\varphi_{\rm ext}\|_{0,2;\Omega_r^*}^2+C\ep^2\|\pt_2h\|_{0,2;\Omega^*}^2,\\
            \left|I_{\varphi,r,3}\right|
            &\leq C\|\psi\triangle_2^r\varphi_{\rm ext}\|_{0,2;\Omega_r^*}\|\pt_1\varphi\|_{0,2;\Omega^*}
            \leq C\ep^2\|\psi\triangle_2^r\varphi_{\rm ext}\|_{0,2;\Omega_r^*}^2
            +C\ep^{-2}\|\pt_1\varphi\|_{0,2;\Omega^*}^2,
            \end{aligned}
        \end{equation}
              and 
                \begin{equation}
            \label{eq-H-2-2}
            \begin{aligned}
              \left|I_{\varphi,r,4}\right|
            +\left|I_{\varphi,r,5}\right|
			\leq{}& C\ep^2\|\psi\triangle_2^r\varphi_{\rm ext}\|_{0,2;\Omega_r^*}\|\bm u\|_{1,2;\Omega^*}
              \leq{} C\ep^2\|\psi\triangle_2^r\varphi_{\rm ext}\|_{0,2;\Omega_r^*}^2+C\ep^2\|\bm u\|_{1,2;\Omega^*}^2,\\
            \left|I_{\varphi,r,6}\right|
			\leq{}& C\|\psi\triangle_2^r\varphi_{\rm ext}\|_{0,2;\Omega_r^*}\|\bm u\|_{1,2;\Omega^*}
            \leq{} C\ep^2\|\psi\triangle_2^r\varphi_{\rm ext}\|_{0,2;\Omega_r^*}^2+C\ep^{-2}\|\bm u\|_{1,2;\Omega^*}^2.
            \end{aligned}
        \end{equation}

     Since \(\mu+\nu\geq0\), it holds that
             \begin{equation}
            \label{eq-H-2-3}
            \begin{aligned}
              \left|I_{u,r,1}\right|
			\leq{}& C\ep^4\mu\|\psi\nabla\triangle_2^r\bm u_{\rm ext}\|_{0,2;\Omega_r^*}\|\bm u\|_{1,2;\Omega^*}
              \leq{} \frac{\ep^2\mu}{32}\|\psi\nabla\triangle_2^r\bm u_{\rm ext}\|_{0,2;\Omega_r^*}^2
            +C\ep^6\mu\|\bm u\|_{1,2;\Omega^*}^2,\\
            \left|I_{u,r,2}\right|
			\leq{}& C\ep^2\mu\|\psi\nabla\triangle_2^r\bm u_{\rm ext}\|_{0,2;\Omega_r^*}\|\bm u\|_{1,2;\Omega^*}
            \leq{} \frac{\ep^2\mu}{32}\|\psi\nabla\triangle_2^r\bm u_{\rm ext}\|_{0,2;\Omega_r^*}^2
            +C\ep^2\mu\|\bm u\|_{1,2;\Omega^*}^2,\\
            \left|I_{u,r,3}\right|
			\leq{}& C\ep^4(\mu+\nu)\|\psi\di\triangle_2^r\bm u_{\rm ext}\|_{0,2;\Omega_r^*}\|\bm u\|_{1,2;\Omega^*}\\
            \leq{}&\frac{\ep^2(\mu+\nu)}{32}\|\psi\di\triangle_2^r\bm u_{\rm ext}\|_{0,2;\Omega_r^*}^2
            +C\ep^6(\mu+\nu)\|\bm u\|_{1,2;\Omega^*}^2,\\
            \left|I_{u,r,4}\right|
            \leq{}& C\ep^2(\mu+\nu)\|\psi\di\triangle_2^r\bm u_{\rm ext}\|_{0,2;\Omega_r^*}\|\bm u\|_{1,2;\Omega^*}\\
            \leq{}&\frac{\ep^2(\mu+\nu)}{32}\|\psi\di\triangle_2^r\bm u_{\rm ext}\|_{0,2;\Omega_r^*}^2
            +C\ep^2(\mu+\nu)\|\bm u\|_{1,2;\Omega^*}^2.
            \end{aligned}
        \end{equation}
          
        Furthermore, we have
             \begin{equation}
            \label{eq-H-2-4}
            \|\triangle_2^{-r}\bm v\|_{0,2;\Omega_{\rm ext}^*}
            \leq \|\pt_2\bm v\|_{0,2;\Omega_{\rm ext}^*}
             \leq C\bigl(\|\psi\nabla\triangle_2^r\bm u_{\rm ext}\|_{0,2;\Omega_r^*}
            +\|\bm u\|_{1,2;\Omega^*}\bigr),
        \end{equation}
     		and 
              \begin{equation}
            \label{eq-H-2-5}
            \begin{aligned}
             &\left|\ep^2\int_{\Omega_{\rm ext}^*}(\bm H_{\rm ext}
            -\Up_{\rm ext}\pt_1\bm u_{\rm ext})
            \cdot\triangle_2^{-r}\bm v\,\dd\bm y\right|\\
			\leq{}& C\ep^2\bigl(\|\bm H\|_{0,2;\Omega^*}
            +\|\bm u\|_{1,2;\Omega^*}\bigr)
            \bigl(\|\psi\nabla\triangle_2^r\bm u_{\rm ext}\|_{0,2;\Omega_r^*}+\|\bm u\|_{1,2;\Omega^*}\bigr)\\
          \leq{}&\frac{\ep^2\mu}{32}\|\psi\nabla\triangle_2^r\bm u_{\rm ext}\|_{0,2;\Omega_r^*}^2
            +C\ep^2(1+\mu^{-1})
            \bigl(\|\bm H\|_{0,2;\Omega^*}^2+\|\bm u\|_{1,2;\Omega^*}^2\bigr).
            \end{aligned}
        \end{equation}

     Since
        \(\triangle_2^r\varphi_{\rm ext}(0,\cdot)=\triangle_2^r\varphi_{{\rm in},{\rm ext}}\),
        the estimates \eqref{eq-H-2-1}--\eqref{eq-H-2-5} give
        \begin{equation}\label{eq-H2-dq-energy}
            \begin{aligned}
                &\frac{c_0}{2}\int_{-3+|r|}^{3-|r|}\psi^2|\triangle_2^r\varphi_{\rm ext}(1,y_2)|^2\,\dd y_2
                +\frac{\ep^2\mu}{4}\|\psi\nabla\triangle_2^r\bm u_{\rm ext}\|_{0,2;\Omega_r^*}^2\\
                &\quad\leq C\|\pt_2\varphi_{\rm in}\|_{0,2;\Sigma_1^*}^2
                +C\ep^2\|\psi\triangle_2^r\varphi_{\rm ext}\|_{0,2;\Omega_r^*}^2
                +C\ep^{-2}\bigl(\|\bm u\|_{1,2;\Omega^*}^2
                +\|\pt_1\varphi\|_{0,2;\Omega^*}^2\bigr)\\
                &\qquad\quad+C\ep^2\bigl(\|\pt_2h\|_{0,2;\Omega^*}^2
                +\|\bm H\|_{0,2;\Omega^*}^2\bigr).
            \end{aligned}
        \end{equation}
        Next, integrating
        \eqref{eq-weak-solution-extended-2} in \(y_1\) gives exactly
        \begin{align*}
            \psi\triangle_2^r\varphi_{\rm ext}(y_1,y_2)
            ={}&\psi\triangle_2^r\varphi_{{\rm in},{\rm ext}}(y_2)\\
            &+\int_0^{y_1}\frac{\psi(y_2)}{(\Up_{\rm ext}+\uha_{\rm ext}^{(1)})(s,y_2)}\bigl[
            \ep^2\triangle_2^rh_{\rm ext}(s,y_2)
            -\Phi^\ep_{\rm ext}(s,y_2)\di\triangle_2^r\bm u_{\rm ext}(s,y_2)\\
            &\hspace{6em}-\triangle_2^r(\Up_{\rm ext}+\uha_{\rm ext}^{(1)})(s,y_2)\,
            \pt_1\varphi_{\rm ext}(s,y_2+r)\\
            &\hspace{6em}-\triangle_2^r\Phi^\ep_{\rm ext}(s,y_2)\,
            \di\bm u_{\rm ext}(s,y_2+r)\bigr]\,\dd s.
        \end{align*}
        Hence,
        \begin{equation}\label{eq-H2-dq-density}
            \begin{aligned}
                \|\psi\triangle_2^r\varphi_{\rm ext}\|_{0,2;\Omega_r^*}\leq{}&C\|\pt_2\varphi_{\rm in}\|_{0,2;\Sigma_1^*}
                +C\|\psi\nabla\triangle_2^r\bm u_{\rm ext}\|_{0,2;\Omega_r^*}+C\ep^2\|\pt_2h\|_{0,2;\Omega^*}\\
                &+C\|\pt_1\varphi\|_{0,2;\Omega^*}
                +C\ep^2\|\bm u\|_{1,2;\Omega^*}.
            \end{aligned}
        \end{equation}
        Substituting \eqref{eq-H2-dq-density} into \eqref{eq-H2-dq-energy} and choosing \(\mu_2\) large enough, we obtain the uniform estimate
        \begin{equation}\label{eq-H2-dq-closed}
            \begin{aligned}
                \ep^2\|\psi\nabla\triangle_2^r\bm u_{\rm ext}\|_{0,2;\Omega_r^*}
                \leq{}&C\ep\mu^{-1/2}\|\pt_2\varphi_{\rm in}\|_{0,2;\Sigma_1^*}
                +C\mu^{-1/2}\bigl(\|\bm u\|_{1,2;\Omega^*}
                +\|\pt_1\varphi\|_{0,2;\Omega^*}\bigr)\\
                &+C\ep^2\mu^{-1/2}\bigl(\|\pt_2h\|_{0,2;\Omega^*}
                +\|\bm H\|_{0,2;\Omega^*}\bigr).
            \end{aligned}
        \end{equation}       
By \eqref{eq-H2-dq-density}--\eqref{eq-H2-dq-closed} and the standard
difference-quotient argument, we obtain
\[
    \pt_2\varphi\in L^2(\Omega^*),\qquad
    \pt_2\bm u\in H^1(\Omega^*).
\]

Moreover, letting \(r\to0\) in
\eqref{eq-weak-solution-extended-2} yields
\begin{equation}
    \label{eq-weak-solution-extended-limit}
    (\Up+\uha^{(1)})\pt_1\pt_2\varphi
    +\Phi^\ep\di\pt_2\bm u
  =\ep^2\pt_2h
    -\pt_2(\Up+\uha^{(1)})\pt_1\varphi
    -(\pt_2\Phi^\ep)\di\bm u,
\end{equation}
with the inlet trace
$\pt_2\varphi|_{\Sigma_1^*}=\pt_2\varphi_{\rm in}$. Integrating \eqref{eq-weak-solution-extended-limit} in \(y_1\) thus leads to
\begin{equation}
    \label{eq-phi-derivative-2}
    \|\pt_2\varphi\|_{0,2;\Omega^*} \leq C\bigl(\|\pt_2\varphi_{\rm in}\|_{0,2;\Sigma_1^*}
            +\|\nabla\pt_2\bm u\|_{0,2;\Omega^*}
            +\ep^2\|\pt_2h\|_{0,2;\Omega^*}
            +\|\pt_1\varphi\|_{0,2;\Omega^*}
            +\ep^2\|\bm u\|_{1,2;\Omega^*}\bigr).
\end{equation}

        Substituting \eqref{eq-phi-derivative-1} and then
        \eqref{eq-H2-first-order} into \eqref{eq-H2-dq-closed} gives
        \begin{align*}
            \ep^2\|\nabla\pt_2\bm u\|_{0,2;\Omega^*}
            \leq{}&C\ep\mu^{-1/2}\|\varphi_{\rm in}\|_{1,2;\Sigma_1^*}
            +C\mu^{-1/2}\bigl(\|\bm u\|_{1,2;\Omega^*}
            +\ep^2\|h\|_{0,2;\Omega^*}\bigr)\\
            +C\ep^2\mu^{-1/2}\bigl(\|\pt_2h\|_{0,2;\Omega^*}
            +\|\bm H\|_{0,2;\Omega^*}\bigr) \leq{}&C\ep\mu^{-1/2}\|\varphi_{\rm in}\|_{1,2;\Sigma_1^*}
            +C\mu^{-1/2}\Bigl[\ep^{-1}\mu^{-1/2}\|\varphi_{\rm in}\|_{1,2;\Sigma_1^*}\\
            &\hspace{5em}+(\ep^2+\mu^{-1/2})\|h\|_{0,2;\Omega^*}
            +\mu^{-1/2}\|\bm H\|_{V^\star}\Bigr]\\
            &+C\ep^2\mu^{-1/2}\bigl(\|\pt_2h\|_{0,2;\Omega^*}
            +\|\bm H\|_{0,2;\Omega^*}\bigr).
        \end{align*}
        Hence, using \(\ep^2\sqrt\mu\leq1\), we obtain from the above inequality that 
        \begin{equation}\label{eq-H2-transverse-velocity}
            \begin{aligned}
                \ep^2\|\nabla\pt_2\bm u\|_{0,2;\Omega^*}
                \leq{}&C(\ep\mu^{-1/2}+\ep^{-1}\mu^{-1})
                \|\varphi_{\rm in}\|_{1,2;\Sigma_1^*}
                +C\ep^2\mu^{-1/2}\|\pt_2h\|_{0,2;\Omega^*}\\
                &+C(\mu^{-1}+\ep^2\mu^{-1/2})\|h\|_{0,2;\Omega^*}
                +C\mu^{-1}\|\bm H\|_{V^\star}
                +C\ep^2\mu^{-1/2}\|\bm H\|_{0,2;\Omega^*}\\
                \leq{}&C\ep^{-1}\mu^{-1}\|\varphi_{\rm in}\|_{1,2;\Sigma_1^*}
                +C\ep^2\mu^{-1/2}\|\pt_2h\|_{0,2;\Omega^*}\\
                &+C(\mu^{-1}+\ep^2\mu^{-1/2})\|h\|_{0,2;\Omega^*}
                +C\mu^{-1}\|\bm H\|_{V^\star}
                +C\ep^2\mu^{-1/2}\|\bm H\|_{0,2;\Omega^*}.
            \end{aligned}
        \end{equation}
        Combining \eqref{eq-phi-derivative-1}, \eqref{eq-phi-derivative-2}, and \eqref{eq-H2-transverse-velocity}, we get
        \begin{align*}
            \ep^2\|\nabla\varphi\|_{0,2;\Omega^*}
            \leq{}&C\ep^2\|\varphi_{\rm in}\|_{1,2;\Sigma_1^*}
            +C\ep^2\|\nabla\pt_2\bm u\|_{0,2;\Omega^*}
            +C\ep^4\|\pt_2h\|_{0,2;\Omega^*}\\
            &+C\ep^2\|\pt_1\varphi\|_{0,2;\Omega^*}
            +C\ep^4\|\bm u\|_{1,2;\Omega^*}\\
            \leq{}&C(\ep^2+\ep^{-1}\mu^{-1}+\ep\mu^{-1/2}+\ep^3\mu^{-1/2})
            \|\varphi_{\rm in}\|_{1,2;\Sigma_1^*}\\
            &+C(\ep^4+\ep^2\mu^{-1/2})\|\pt_2h\|_{0,2;\Omega^*}
            +C(\mu^{-1}+\ep^2\mu^{-1/2}+\ep^4+\ep^4\mu^{-1/2})
            \|h\|_{0,2;\Omega^*}\\
            &+C(\mu^{-1}+\ep^2\mu^{-1/2}+\ep^4\mu^{-1/2})
            \|\bm H\|_{V^\star}
            +C\ep^2\mu^{-1/2}\|\bm H\|_{0,2;\Omega^*},
        \end{align*}
        which, together with the restrictions \(\mu\geq1\), \(\ep\leq1\), and
        \(\ep\sqrt\mu\leq1\), proves the first estimate in \eqref{eq-H-2}.

       Rearranging the first component of the momentum equation in \eqref{eq-linear-problem-1}, we obtain
        \[
            \ep^2(2\mu+\nu)\pt_{11}u^{(1)}
            =\pt_1\varphi+\ep^2\Up\pt_1u^{(1)}
            -\ep^2\mu\pt_{22}u^{(1)}
            -\ep^2(\mu+\nu)\pt_{12}u^{(2)}-\ep^2H^{(1)}.
        \]
        Since \(2\mu+\nu\geq\mu>0\) and
        \(0\leq(\mu+\nu)/(2\mu+\nu)<1\), it follows that
        \begin{equation*}
            \ep^2\|\pt_{11}u^{(1)}\|_{0,2;\Omega^*}
            \leq C\mu^{-1}\|\pt_1\varphi\|_{0,2;\Omega^*}
            +C\ep^2\|\nabla\pt_2\bm u\|_{0,2;\Omega^*}
            +C\ep^2\mu^{-1}\bigl(\|\bm u\|_{1,2;\Omega^*}
            +\|\bm H\|_{0,2;\Omega^*}\bigr).
        \end{equation*}
        Since
        \[
            \pt_1\di\bm u=\pt_{11}u^{(1)}+\pt_{12}u^{(2)},\qquad
            \pt_2\di\bm u=\pt_{12}u^{(1)}+\pt_{22}u^{(2)},
        \]
        it holds that \(\di\bm u\in H^1(\Omega^*)\) and
        \begin{equation}\label{eq-H2-divergence}
            \begin{aligned}
                \ep^2\|\di\bm u\|_{1,2;\Omega^*}
                \leq{}&C\ep^2\|\nabla\pt_2\bm u\|_{0,2;\Omega^*}
                +C\mu^{-1}\|\pt_1\varphi\|_{0,2;\Omega^*}\\
                &+C\ep^2(1+\mu^{-1})\|\bm u\|_{1,2;\Omega^*}
                +C\ep^2\mu^{-1}\|\bm H\|_{0,2;\Omega^*}.
            \end{aligned}
        \end{equation}

     It is observed that the momentum equation in \eqref{eq-linear-problem-1} can be rewritten as the generalized Stokes system
\[\left\{
    \begin{aligned}
        -\mu\Delta\bm u+\nabla q={}&\bm H-\Up\pt_1\bm u,&& \text{in }\Omega^*,\\
        \di\bm u={}&\di\bm u,&& \text{in }\Omega^*,
    \end{aligned}
\right.
\]
where \(q=\ep^{-2}\varphi-(\mu+\nu)\di\bm u\), and the prescribed divergence \(\di\bm u\in H^1(\Omega^*)\) satisfies
        the compatibility condition
        \[
            \int_{\Omega^*}\di\bm u\,\dd\bm y
            =\int_{\partial\Omega^*}\bm u\cdot\bm n\,\dd s=0.
        \]
        Applying Lemma \ref{lem-generalized-stokes-H2} with
        \[
            \bm F=\bm H-\Up\pt_1\bm u,\qquad g=\di\bm u,
        \]
        gives
        \begin{equation}\label{eq-u-H-2}
            \mu\|\bm u\|_{2,2;\Omega^*}
            +\inf_{b\in\mathbb R}\|q-b\|_{1,2;\Omega^*}
            \leq C\bigl(\|\bm H-\Up\pt_1\bm u\|_{0,2;\Omega^*}
            +\mu\|\di\bm u\|_{1,2;\Omega^*}\bigr).
        \end{equation}
    
        Therefore, \(\bm u\in H^2(\Omega^*)\).
        Combining \eqref{eq-H2-divergence} with  \eqref{eq-u-H-2}  and then substituting
        \eqref{eq-H2-first-order}--\eqref{eq-phi-derivative-1} gives
        \begin{align*}
            \ep^2\|\nabla^2\bm u\|_{0,2;\Omega^*}
            \leq{}&C\ep^2\|\nabla\pt_2\bm u\|_{0,2;\Omega^*}
            +C\mu^{-1}\|\pt_1\varphi\|_{0,2;\Omega^*}
            +C\ep^2(1+\mu^{-1})\|\bm u\|_{1,2;\Omega^*}
            +C\ep^2\mu^{-1}\|\bm H\|_{0,2;\Omega^*}\\
            \leq{}&C\ep^2\|\nabla\pt_2\bm u\|_{0,2;\Omega^*}
            +C(\ep^{-1}\mu^{-3/2}+\ep\mu^{-1/2}+\ep\mu^{-3/2})
            \|\varphi_{\rm in}\|_{1,2;\Sigma_1^*}\\
            &+C(\mu^{-3/2}+\ep^2\mu^{-1/2}+\ep^2\mu^{-3/2})
            \bigl(\|h\|_{0,2;\Omega^*}+\|\bm H\|_{V^\star}\bigr)\\
            &+C\ep^2\mu^{-1}\bigl(\|h\|_{0,2;\Omega^*}
            +\|\bm H\|_{0,2;\Omega^*}\bigr).
        \end{align*}
      Substituting \eqref{eq-H2-transverse-velocity} into the preceding estimate and using $\mu\geq1$ and $\ep^2\sqrt{\mu}\leq1$, in particular $\ep\mu^{-1/2}\leq\ep^{-1}\mu^{-1}$, we obtain the second estimate in \eqref{eq-H-2}.

      The proof is complete.
    \end{proof}

	\subsection{Linear problem in the original domain with fixed geometry}
   Now, we consider the linearized problem of \eqref{eq-nonlinear} in the original domain \(\Omega\). Let \(\uha\) be the same as in \eqref{eq-uha} and consider the linear problem:
    \begin{equation}\label{eq-full-linear-original}
        \left\{\begin{aligned}
            \Up\pt_1\varphi+\uha\cdot\nabla\varphi+\Phi^\ep\di\bm u
            &=\ep^2\gtil,&&\text{in }\Omega,\\
            \ep^2\bigl(\Up\pt_1\bm u-\mu\Delta\bm u
            -(\mu+\nu)\nabla\di\bm u\bigr)+\nabla\varphi
            &=\ep^2\Ftil,&&\text{in }\Omega,\\
            \bm n\cdot\mathbb T(\bm u)\cdot\bm\tau
            =\bm n\cdot\bm u&=0,&&\text{on }\Sigma_0,\\
            \bm u&=\bm0,&&\text{on }\Sigma_i,\quad i=1,2,\\
            \varphi&=\varphi_{\rm in},&&\text{on }\Sigma_1.
        \end{aligned}\right.
    \end{equation}

    To solve \eqref{eq-full-linear-original}, we pull the system back
    to \(\Omega^*\) by the diffeomorphism
    \(\mathcal T_{\uha}\colon\Omega^*\to\Omega\) from
    Lemma~\ref{lem-transformation} and the resulted system is
     \begingroup\small
     \begin{equation}\label{eq-inner-geometric-problem}
            \left\{\begin{aligned}
                (\Up+\uha^{(1)})\pt_1\varphi+\Phi^\ep\di\bm u
                & =\ep^2\gtil+\mathcal C_{\uha}[\bm u],&&\text{in }\Omega^*,\\
                \ep^2\bigl(\Up\pt_1\bm u-\mu\Delta\bm u
                -(\mu+\nu)\nabla\di\bm u\bigr)+\nabla\varphi
                & =\ep^2\Ftil+\ep^2\mathcal M_{{\rm ve},\uha}[\bm u]
                +\mathcal M_{{\rm pr},\uha}[\varphi],&&\text{in }\Omega^*,\\
                \bm n\cdot\mathbb T(\bm u)\cdot\bm\tau
                =\bm n\cdot\bm u&=0,&&\text{on }\Sigma_0^*,\\
                \bm u&=\bm0,&&\text{on }\Sigma_i^*,\\
                \varphi&=\varphi_{\rm in},&&\text{on }\Sigma_1^*.
            \end{aligned}\right.
        \end{equation}
        \endgroup
        Here, we use the same symbols for
    \(\varphi\circ\mathcal T_{\uha}\),
    \(\bm u\circ\mathcal T_{\uha}\),
    \(\gtil\circ\mathcal T_{\uha}\), and
    \(\Ftil\circ\mathcal T_{\uha}\), and likewise for the pulled-back
    coefficients \(\Up,\uha,\Phi^\ep\). 

    Indeed, the coordinate identities in \eqref{eq-geometric-correction}, with
    \(\bm u^\dagger\) replaced by the fixed \(\uha\), show that
    \eqref{eq-inner-geometric-problem} is exactly the pullback of
    \eqref{eq-full-linear-original}. In particular,
    \(\mathcal T_{\uha}(\Sigma_i^*)=\Sigma_i\), \(i=0,1,2\).
    On \(\Sigma_0^*\), it holds that \(J_{21}=0\), \(J_{22}>0\), and
    \[
        (\pt_{x_2}u^{(1)})\circ\mathcal T_{\uha}
        =J_{22}^{-1}\pt_{y_2}u^{(1)}.
    \]
    Hence, \(u^{(2)}=0\), \(\pt_{x_2}u^{(1)}=0\) are equivalent to
    \(u^{(2)}=0\), \(\pt_{y_2}u^{(1)}=0\); the free-slip and
    inlet/outlet conditions are preserved.

		Let 
		\begin{equation}\label{eq-space-Y}
			Y=\left\{(\phi,\bm v)\in H^1(\Omega^*)\times H^2(\Omega^*)\left|\begin{aligned}
				&\phi=\varphi_{\rm in},&&\text{on }\Sigma_1^*\\
				&\bm v^{(2)}=0,\quad \pt_2\bm v^{(1)} =0,&& \text{on }\Sigma_0^*\\
				&\bm v=\bm 0,&&\text{on }\Sigma_i^*
			\end{aligned}\right.\right\},
		\end{equation}
		which is a complete metric space equipped with the metric
		\begin{equation}\label{eq-metric-Y}
			\dd_Y((\phi_1,\bm v_1),(\phi_2,\bm v_2))= \|(\phi_1-\phi_2,\bm v_1-\bm v_2)\|_{Y}.
		\end{equation}
		Here, \begin{equation}\label{eq-norm-Y}
			\|(\phi,\bm v)\|_{Y} \coloneq\|\phi\|_{0,2;\Omega^*}+\|\bm v\|_{1,2;\Omega^*}
			+\ep^2\|\nabla\phi\|_{0,2;\Omega^*}
            +\ep^2\|\nabla^2\bm v\|_{0,2;\Omega^*},
		\end{equation}
        which is equivalent to the usual \(H^1\times H^2\) norm for each fixed \(\ep>0\).

		    \begin{lemma} \label{lem-full-geometric-linear-H2}
        Assume \eqref{as:2}, and let
        \[
            \varphi_{\rm in}\in H^1(\Sigma_1^*),\qquad
            \gtil\in H^1(\Omega^*),\qquad\Ftil\in L^2(\Omega^*).
        \]
        There exists
        \(\mu_3>0\) such that, for each
        \(\mu>\mu_3\), there is
        \(\ep_3=\ep_3(\mu,\nu,\fa)>0\) so that, for \(0<\ep<\ep_3\), the problem \eqref{eq-inner-geometric-problem} has a unique solution in \(H^1(\Omega^*)\times H^2(\Omega^*)\).
         Moreover,
        \begin{equation}\label{eq-inner-geometric-low-estimate}
            \begin{aligned}
                \|\bm u\|_{1,2;\Omega^*}
                \leq{}&C\ep^{-1}\mu^{-1/2}\|\varphi_{\rm in}\|_{1,2;\Sigma_1^*}
                +C\mu^{-1/2}\bigl(\|\gtil\|_{0,2;\Omega^*}+\|\Ftil\|_{0,2;\Omega^*}\bigr),\\
                \|\varphi\|_{L^\infty(L^2(\Omega^*))}
                \leq{}&C(\ep^2+\mu^{-1/2})\|\gtil\|_{0,2;\Omega^*}
                +C\mu^{-1/2}\|\Ftil\|_{0,2;\Omega^*}
                +C\ep^{-1}\mu^{-1/2}\|\varphi_{\rm in}\|_{1,2;\Sigma_1^*},
            \end{aligned}
        \end{equation}
        and
        \begin{equation}\label{eq-inner-geometric-strong-estimate}
            \begin{aligned}
                \ep^2\|\nabla\varphi\|_{0,2;\Omega^*}
                \leq{}&C\ep^{-1}\mu^{-1/2}\|\varphi_{\rm in}\|_{1,2;\Sigma_1^*}
                +C(\ep^2+\mu^{-1/2})\ep^2\|\pt_2\gtil\|_{0,2;\Omega^*}\\
                &+C\mu^{-1/2}\|\Ftil\|_{0,2;\Omega^*}
                +C(\ep^2+\mu^{-1/2})\|\gtil\|_{0,2;\Omega^*},\\
                \ep^2\|\nabla^2\bm u\|_{0,2;\Omega^*}
                \leq{}&C\ep^{-1}\mu^{-1}\|\varphi_{\rm in}\|_{1,2;\Sigma_1^*}
                +C\mu^{-1/2}\ep^2\|\pt_2\gtil\|_{0,2;\Omega^*}
                +C\mu^{-1/2}\bigl(\|\gtil\|_{0,2;\Omega^*}+\|\Ftil\|_{0,2;\Omega^*}\bigr).
            \end{aligned}
        \end{equation}
        Here, \(C=C(\fa,\Tf,\Omega^*)\).
    \end{lemma}
    \begin{proof}
		In the rest of this proof, we denote by
        \(C_{\fa}\) the constants depending only on \(\fa,\Tf,\Omega^*\), and impose
        \[
            \mu\geq1,\qquad\ep\leq1,\qquad\ep\sqrt\mu\leq1,
            \qquad\ep^2(1+\mu+|\nu|)\leq1.
        \]

		Assume that \((\f\varphi,\f\bm u)\in Y\). It follows from  \eqref{eq-inner-geometric-source-bounds} that
            \[
            \ep^2\gtil+\mathcal C_{\uha}[\f\bm u]\in H^1(\Omega^*),\qquad
            \ep^2\Ftil+\ep^2\mathcal M_{{\rm ve},\uha}[\f\bm u]
            +\mathcal M_{{\rm pr},\uha}[\f\varphi]\in L^2(\Omega^*).
        \]

For each fixed $(\f\varphi,\f\bm u)\in Y$,
Propositions~\ref{prop-linear-equation}--\ref{prop-H-2}
yield a unique solution $(\varphi,\bm u)\in Y$
to \eqref{eq-linear-problem-1} with
\[
h =\gtil+\ep^{-2}\mathcal C_{\uha}[\f\bm u],\qquad
\bm H =\Ftil+\mathcal M_{{\rm ve},\uha}[\f\bm u]
+\ep^{-2}\mathcal M_{{\rm pr},\uha}[\f\varphi],
\]
which defines a map
			\begin{equation}\label{eq-full-geometric-linear-H2-map}
				\mathfrak T_{\uha}\colon Y\to Y,\qquad
				(\f\varphi,\f\bm u)\mapsto (\varphi,\bm u).
				\end{equation}
   
				For any \((\f\varphi_{*},\,\f\bm u_{*}),\,(\f\varphi_{**},\,\f\bm u_{**})\in Y\), let \(\delta\varpi=\varpi_{*}-\varpi_{**}\) with \(\varpi\in\{\varphi,\,\bm u,\,\f\varphi,\,\f\bm u\}\). A straightforward calculation gives
        \begingroup\small
        \begin{equation}\label{eq-inner-geometric-difference}
            \begin{aligned}
                (\Up+\uha^{(1)})\pt_1\delta\varphi+\Phi^\ep\di\delta\bm u
                &=\mathcal C_{\uha}[\delta\f\bm u]&&\text{in }\Omega^*,\\
                \ep^2\bigl(\Up\pt_1\delta\bm u-\mu\Delta\delta\bm u
                -(\mu+\nu)\nabla\di\delta\bm u\bigr)+\nabla\delta\varphi
                &=\ep^2\mathcal M_{{\rm ve},\uha}[\delta\f\bm u]
                +\mathcal M_{{\rm pr},\uha}[\delta\f\varphi]
                &&\text{in }\Omega^*,\\
				\bm n\cdot\mathbb T(\delta\bm u)\cdot\bm\tau
                =\bm n\cdot\delta\bm u&=0,&&\text{on }\Sigma_0^*,\\
                \delta\bm u&=\bm0,&&\text{on }\Sigma_i^*,\\
                \delta\varphi&=0,&&\text{on }\Sigma_1^*.
            \end{aligned}
        \end{equation}
        \endgroup

		 \medskip
          We begin to derive estimates from \eqref{eq-inner-geometric-difference}. 

        \Step\label{st-1} \textit{Low-order difference estimates.}
        
        Set \(h_{\rm eff}=\ep^{-2}\mathcal C_{\uha}[\delta\f\bm u]\) and \(\bm H_{\rm eff}=\mathcal M_{{\rm ve},\uha}[\delta\f\bm u] +\ep^{-2}\mathcal M_{{\rm pr},\uha}[\delta\f\varphi]\). By \eqref{eq-inner-geometric-source-bounds} and
        \eqref{eq-geometric-correction-dual-bounds}, we have
        \begin{equation}\label{eq-inner-geometric-effective-data}
            \begin{aligned}
                \|h_{\rm eff}\|_{0,2;\Omega^*}
                &\leq C_{\fa}\|\delta\f\bm u\|_{1,2;\Omega^*},\qquad
                \ep^{-2}\|\mathcal M_{{\rm pr},\uha}[\delta\f\varphi]\|_{V^\star} \leq C_{\fa}\|\delta\f\varphi\|_{0,2;\Omega^*},\\
                \|\bm H_{\rm eff}\|_{V^\star}
                &\leq C_{\fa}\|\delta\f\varphi\|_{0,2;\Omega^*}
                +C_{\fa}\ep^2(1+\mu+|\nu|)\|\delta\f\bm u\|_{1,2;\Omega^*}.
            \end{aligned}
        \end{equation}       
Applying Proposition~\ref{prop-linear-equation}
to \eqref{eq-inner-geometric-difference},
with zero inlet density and the bounds
\eqref{eq-inner-geometric-effective-data}, yields
\begin{equation}\label{eq-inner-geometric-velocity-low}
    \begin{aligned}
          \|\delta\bm u\|_{1,2;\Omega^*}
            &\leq C\mu^{-1/2}\bigl(\|h_{\rm eff}\|_{0,2;\Omega^*}
            +\|\bm H_{\rm eff}\|_{V^\star}\bigr)\\
            &\leq C_{\fa}\mu^{-1/2}\Bigl[\|\delta\f\varphi\|_{0,2;\Omega^*}
            +\bigl(1+\ep^2(1+\mu+|\nu|)\bigr)
            \|\delta\f\bm u\|_{1,2;\Omega^*}\Bigr]\\
            &\leq C_{\fa}\mu^{-1/2}\bigl(\|\delta\f\varphi\|_{0,2;\Omega^*}
            +\|\delta\f\bm u\|_{1,2;\Omega^*}\bigr),
    \end{aligned}
\end{equation}
       where the existing condition \(\ep^2(1+\mu+|\nu|)\leq1\) is used.
        Moreover, by Proposition~\ref{prop-linear-equation} we get
        \begin{equation}\label{eq-inner-geometric-density-low}
            \begin{aligned}
                \|\delta\varphi\|_{L^\infty(0,1;L^2(-1,1))}
                &\leq C(\ep^2+\mu^{-1/2})\|h_{\rm eff}\|_{0,2;\Omega^*}
                +C\mu^{-1/2}\|\bm H_{\rm eff}\|_{V^\star}\\
                &\leq C_{\fa}(\mu^{-1/2}+\ep^2)
                \bigl(\|\delta\f\varphi\|_{0,2;\Omega^*}
                +\|\delta\f\bm u\|_{1,2;\Omega^*}\bigr).
            \end{aligned}
        \end{equation}
        The first equation of \eqref{eq-inner-geometric-difference} gives
        \[
            \pt_1\delta\varphi
            =\frac{\mathcal C_{\uha}[\delta\f\bm u]-\Phi^\ep\di\delta\bm u}
            {\Up+\uha^{(1)}},
        \]
        which, together with \eqref{eq-inner-geometric-effective-data} and
        \eqref{eq-up-uha-bounds}, implies
        \begin{equation}\label{eq-inner-geometric-density-derivative}
            \|\pt_1\delta\varphi\|_{0,2;\Omega^*}
            \leq C\|\delta\bm u\|_{1,2;\Omega^*}
            +C_{\fa}\ep^2\|\delta\f\bm u\|_{1,2;\Omega^*}.
        \end{equation}
        Combining \eqref{eq-inner-geometric-velocity-low}--\eqref{eq-inner-geometric-density-derivative} leads to
        \begin{equation}\label{eq-inner-geometric-low-difference}
            \|\delta\bm u\|_{1,2;\Omega^*}
                +\|\delta\varphi\|_{0,2;\Omega^*}
                +\|\pt_1\delta\varphi\|_{0,2;\Omega^*}
                \leq C_{\fa}(\mu^{-1/2}+\ep^2)
                \bigl(\|\delta\f\varphi\|_{0,2;\Omega^*}
                +\|\delta\f\bm u\|_{1,2;\Omega^*}\bigr).
        \end{equation}

        \medskip
        \Step\label{st-2} \textit{Higher-order difference estimates.}

         Lemma~\ref{lem-geometric-correction-basic} also gives
        \begin{equation}\label{eq-inner-geometric-effective-strong-data}
            \begin{aligned}
                \|h_{\rm eff}\|_{0,2;\Omega^*}
                &\leq C_{\fa}\|\delta\f\bm u\|_{1,2;\Omega^*},\\
                \ep^2\|\pt_2h_{\rm eff}\|_{0,2;\Omega^*}
                &=\|\pt_2\mathcal C_{\uha}[\delta\f\bm u]\|_{0,2;\Omega^*}
                \leq C_{\fa}\ep^4\|\delta\f\bm u\|_{1,2;\Omega^*}
                +C_{\fa}\ep^2\|\delta\f\bm u\|_{2,2;\Omega^*},\\
                \|\bm H_{\rm eff}\|_{V^\star}
                &\leq C_{\fa}\|\delta\f\varphi\|_{0,2;\Omega^*}
                +C_{\fa}\ep^2(1+\mu+|\nu|)\|\delta\f\bm u\|_{1,2;\Omega^*},\\
                \ep^2\|\bm H_{\rm eff}\|_{0,2;\Omega^*}
                &\leq C_{\fa}\ep^4(1+\mu+|\nu|)\|\delta\f\bm u\|_{2,2;\Omega^*}
                +C_{\fa}\ep^2\|\nabla\delta\f\varphi\|_{0,2;\Omega^*}.
            \end{aligned}
        \end{equation}
        Then, applying
        \eqref{eq-H-2} with zero inlet density, yields
        \begin{equation}\label{eq-inner-geometric-effective-strong-data-1}
            \begin{aligned}
                 &\ep^2\|\nabla\delta\varphi\|_{0,2;\Omega^*}
            +\ep^2\|\nabla^2\delta\bm u\|_{0,2;\Omega^*}
                 \leq C(\ep^2+\mu^{-1/2})
            \bigl(\|h_{\rm eff}\|_{0,2;\Omega^*}
            +\ep^2\|\pt_2h_{\rm eff}\|_{0,2;\Omega^*}\bigr)\\
            &\qquad+C(\mu^{-1}+\ep^2\mu^{-1/2})\|\bm H_{\rm eff}\|_{V^\star}
            +C\mu^{-1/2}\ep^2\|\bm H_{\rm eff}\|_{0,2;\Omega^*}\\
            &\quad\leq C_{\fa}(\ep^2+\mu^{-1/2})
            \bigl[(1+\ep^4)\|\delta\f\bm u\|_{1,2;\Omega^*}
            +\ep^2\|\delta\f\bm u\|_{2,2;\Omega^*}\bigr]\\
            &\qquad+C_{\fa}(\mu^{-1}+\ep^2\mu^{-1/2})
            \bigl[\|\delta\f\varphi\|_{0,2;\Omega^*}
            +\ep^2(1+\mu+|\nu|)\|\delta\f\bm u\|_{1,2;\Omega^*}\bigr]\\
            &\qquad+C_{\fa}\mu^{-1/2}
            \bigl[\ep^4(1+\mu+|\nu|)\|\delta\f\bm u\|_{2,2;\Omega^*}
            +\ep^2\|\nabla\delta\f\varphi\|_{0,2;\Omega^*}\bigr].
                   \end{aligned}
        \end{equation}
                   Combining \eqref{eq-H-2}, \eqref{eq-norm-Y}, \eqref{eq-inner-geometric-low-difference}--\eqref{eq-inner-geometric-effective-strong-data-1}, we obtain
        \begin{equation}\label{eq-inner-geometric-Y-contraction}
            \|(\delta\varphi,\delta\bm u)\|_Y
            \leq C_{\fa}\bigl(\mu^{-1/2}+\ep^2(1+\mu+|\nu|)\bigr)
            \|(\delta\f\varphi,\delta\f\bm u)\|_Y.
        \end{equation}
        Now, choose \(\mu\) so that \(C_{\fa}\mu^{-1/2}\leq1/4\),
        and then choose \(\ep\) so that
        \(C_{\fa}\ep^2(1+\mu+|\nu|)\leq1/4\).
        It follows from \eqref{eq-inner-geometric-Y-contraction} that the map
        \(\mathfrak T_{\uha}\) in \eqref{eq-full-geometric-linear-H2-map}
        is a contraction on \(Y\), with a contraction constant at most \(1/2\).
        Banach's theorem gives a fixed point \((\varphi,\bm u)\in Y\),
        which solves \eqref{eq-inner-geometric-problem}.

       Integrating the first equation of
        \eqref{eq-inner-geometric-problem} gives
        \[
            \|\varphi\|_{L^\infty(L^2(\Omega^*))}
            +\|\pt_1\varphi\|_{0,2;\Omega^*}
            \leq C_{\fa}\bigl(\|\varphi_{\rm in}\|_{1,2;\Sigma_1^*}
            +\ep^2\|\gtil\|_{0,2;\Omega^*}+\|\bm u\|_{1,2;\Omega^*}\bigr).
        \]
      Testing the first two equations in \eqref{eq-inner-geometric-problem} by
        \(\varphi\) and \(\Phi^\ep\bm u\), respectively, as in the proof of Proposition~\ref{prop-linear-equation}, and using
        \eqref{eq-geometric-correction-weak-bounds}, we have
        \begin{align*}
            \ep^2\mu\|\bm u\|_{1,2;\Omega^*}^2
            \leq{}&C\|\varphi_{\rm in}\|_{0,2;\Sigma_1^*}^2
            +C\ep^2\bigl(\|\gtil\|_{0,2;\Omega^*}^2+\|\Ftil\|_{0,2;\Omega^*}^2\bigr)\\
            &+C_{\fa}\ep^2\bigl(\|\varphi\|_{0,2;\Omega^*}^2
            +\|\bm u\|_{1,2;\Omega^*}^2\bigr)
            +C_{\fa}\ep^4(1+\mu+|\nu|)\|\bm u\|_{1,2;\Omega^*}^2.
        \end{align*}
        Using
        \(\ep^2(1+\mu+|\nu|)\leq1\), we obtain
        \[
            \ep^2(\mu-C_{\fa})\|\bm u\|_{1,2;\Omega^*}^2
            \leq C_{\fa}\|\varphi_{\rm in}\|_{1,2;\Sigma_1^*}^2
            +C_{\fa}\ep^2\bigl(\|\gtil\|_{0,2;\Omega^*}^2
            +\|\Ftil\|_{0,2;\Omega^*}^2\bigr).
        \]
        Taking \(\mu\geq2C_{\fa}\) proves the velocity estimate in
        \eqref{eq-inner-geometric-low-estimate}. 
The bound for \(\varphi\) follows directly.
Combining \eqref{eq-H-2}, \eqref{eq-inner-geometric-low-estimate}, and \eqref{eq-inner-geometric-effective-strong-data} leads to
\[
\begin{aligned}
&\ep^2\bigl(
\|\nabla\varphi\|_{0,2;\Omega^*}
+\|\nabla^2\bm u\|_{0,2;\Omega^*}\bigr)\\
&\leq C_{\fa}\Bigl(
\ep^{-1}\mu^{-1/2}\|\varphi_{\rm in}\|_{1,2;\Sigma_1^*}
+(\ep^2+\mu^{-1/2})\|\gtil\|_{0,2;\Omega^*}
+\ep^2(\ep^2+\mu^{-1/2})
\|\pt_2\gtil\|_{0,2;\Omega^*}
+\mu^{-1/2}\|\Ftil\|_{0,2;\Omega^*}
\Bigr)\\
&\quad
+C_{\fa}\bigl(\mu^{-1/2}
+\ep^2(1+\mu+|\nu|)\bigr)
\ep^2\|\nabla^2\bm u\|_{0,2;\Omega^*}
+C_{\fa}\mu^{-1/2}
\ep^2\|\nabla\varphi\|_{0,2;\Omega^*}.
\end{aligned}
\]
Taking $\mu$ sufficiently large and then $\ep$
sufficiently small, we absorb the last two terms
and obtain \eqref{eq-inner-geometric-strong-estimate}.
Uniqueness follows from
\eqref{eq-inner-geometric-Y-contraction},
since every strong solution is a fixed point of
$\mathfrak T_{\uha}$. 

The proof is complete.
    \end{proof}

    \begin{proposition}\label{prop-full-linear-H2-original}
        Assume \(\uha\in W^{2,p}(\Omega;\mathbb R^2)\) with \(\|\uha\|_{2,p;\Omega}\leq\fa\ep^2\), for some \(p\in(2,4)\), and
        \[            
            \uha^{(2)}=0,\quad\pt_2\uha^{(1)}=0
            \quad\text{on }\Sigma_0,
        \]
        where \(\fa>0\) is independent of \(\ep\). Let
        \[
            \varphi_{\rm in}\in H^1(\Sigma_1),\qquad
            \gtil\in H^1(\Omega),\qquad
            \Ftil\in L^2(\Omega;\mathbb R^2).
        \]
        Then, there exists \(\mu_3>0\) so that, for each
        \(\mu>\mu_3\), there is
        \(\ep_3=\ep_3(\mu,\nu,\fa)>0\) such that, for
        \(0<\ep<\ep_3\), problem \eqref{eq-full-linear-original}
        has a unique strong solution
        \((\varphi,\bm u)\in H^1(\Omega)\times H^2(\Omega;\mathbb R^2)\).
        Moreover,
        \begin{equation}\label{eq-full-linear-original-low-estimate}
            \begin{aligned}
                \|\bm u\|_{1,2;\Omega}
                \leq{}&C\ep^{-1}\mu^{-1/2}\|\varphi_{\rm in}\|_{1,2;\Sigma_1}
                +C\mu^{-1/2}\bigl(\|\gtil\|_{0,2;\Omega}
                +\|\Ftil\|_{0,2;\Omega}\bigr),\\
                \|\varphi\|_{L^\infty(L^2(\Omega))}
                \leq{}&C(\ep^2+\mu^{-1/2})\|\gtil\|_{0,2;\Omega}
                +C\mu^{-1/2}\|\Ftil\|_{0,2;\Omega}
                +C\ep^{-1}\mu^{-1/2}\|\varphi_{\rm in}\|_{1,2;\Sigma_1},
            \end{aligned}
        \end{equation}
        and
        \begin{equation}\label{eq-full-linear-original-strong-estimate}
            \begin{aligned}
                \ep^2\|\nabla\varphi\|_{0,2;\Omega}
                \leq{}&C\ep^{-1}\mu^{-1/2}\|\varphi_{\rm in}\|_{1,2;\Sigma_1}
                +C(\ep^2+\mu^{-1/2})\ep^2\|\pt_2\gtil\|_{0,2;\Omega}\\
                &+C\mu^{-1/2}\|\Ftil\|_{0,2;\Omega}
                +C(\ep^2+\mu^{-1/2})\|\gtil\|_{0,2;\Omega},\\
                \ep^2\|\nabla^2\bm u\|_{0,2;\Omega}
                \leq{}&C\ep^{-1}\mu^{-1}\|\varphi_{\rm in}\|_{1,2;\Sigma_1}
                +C\mu^{-1/2}\ep^2\|\pt_2\gtil\|_{0,2;\Omega}
                +C\mu^{-1/2}\bigl(\|\gtil\|_{0,2;\Omega}
                +\|\Ftil\|_{0,2;\Omega}\bigr).
            \end{aligned}
        \end{equation}
        Here, \(C=C(\fa,\Tf,\Omega)\) is independent of
        \(\ep,\mu,\nu\). 
    \end{proposition}
   
\begin{proof}
    By Lemma \ref{lem-transformation} and
    \eqref{eq-transformation-coefficient-bound},
    for sufficiently small $\ep$,
    \[
    \|D\mathcal T_{\uha}\|_{0,\infty;\Omega^*}
        +\|D\mathcal T_{\uha}^{-1}\|_{0,\infty;\Omega}
        \leq C,\qquad C^{-1}\leq J_{22}\leq C,\qquad
        \|D^2\mathcal T_{\uha}\|_{0,p;\Omega^*}
        +\|D^2\mathcal T_{\uha}^{-1}\|_{0,p;\Omega}
        \leq C\fa\ep^2.
    \]
    The chain rule and
    $W^{2,p}\hookrightarrow W^{1,\infty}$ yield
    \[
        \|\uha\circ\mathcal T_{\uha}\|_{2,p;\Omega^*}
        \leq C\fa\ep^2.
    \]
    Together with the wall conditions established above,
    this verifies \eqref{as:2} with a fixed multiple of
    $\fa$. The coefficient bound \eqref{eq-Phi-smallness}
    is preserved as well.

    By the change of variables and the chain rule,
    \[
        C^{-1}\|f\|_{j,2;\Omega^*}
        \leq\|f\circ\mathcal T_{\uha}^{-1}\|_{j,2;\Omega}
        \leq C\|f\|_{j,2;\Omega^*},
        \qquad j=0,1.
    \]
    Moreover, for $f\in H^2(\Omega^*)$,
    H\"older's inequality and
    $H^1\hookrightarrow L^{2p/(p-2)}$ give
    \[
    \begin{aligned}
        \|D^2(f\circ\mathcal T_{\uha}^{-1})\|_{0,2;\Omega}
        \leq{}&
        C\|D^2f\|_{0,2;\Omega^*}
        +C\fa\ep^2\|f\|_{1,2;\Omega^*}.
    \end{aligned}
    \]
    The reverse $H^2$ estimate follows similarly.
    Since $x_1=y_1$, the slice $L^\infty(L^2)$ norms
    are also equivalent. The inlet trace is unchanged,
    and
    \[
        \|\pt_{y_2}(\gtil\circ\mathcal T_{\uha})\|_{0,2;\Omega^*}
        \leq C\|\pt_{x_2}\gtil\|_{0,2;\Omega}.
    \]

    Pulling back \eqref{eq-full-linear-original}
    gives \eqref{eq-inner-geometric-problem}.
    Lemma \ref{lem-full-geometric-linear-H2} therefore
    leads to a unique strong solution in the transformed
    domain. Composing with $\mathcal T_{\uha}^{-1}$
    and using the preceding norm estimates transfers
    \eqref{eq-inner-geometric-low-estimate} and
    \eqref{eq-inner-geometric-strong-estimate}
    to the original domain.
    The additional term in the Hessian estimate
    satisfies
    \[
    C\fa\ep^4\|\bm u\|_{1,2;\Omega^*}
        \leq C\ep^{-1}\mu^{-1}
        \|\varphi_{\rm in}\|_{1,2;\Sigma_1}
        +C\mu^{-1/2}
        \bigl(\|\gtil\|_{0,2;\Omega}
        +\|\Ftil\|_{0,2;\Omega}\bigr),
    \]
    by the low-order estimate and
    $\ep\leq1$, $\ep\sqrt\mu\leq1$.
    This proves \eqref{eq-full-linear-original-strong-estimate}.
    Uniqueness follows by pulling back two solutions
    and applying Lemma \ref{lem-full-geometric-linear-H2}.
\end{proof}

	\subsection{\texorpdfstring{\(W^{2,p}\)}{W²,ᵖ} estimates}

	By Proposition \ref{prop-full-linear-H2-original}, problem
    \eqref{eq-full-linear-original} has a unique strong solution in
    \(H^1(\Omega)\times H^2(\Omega)\). We now improve this solution to
    \(W^{1,p}(\Omega)\times W^{2,p}(\Omega)\), \(2<p<4\).

	\begin{proposition}\label{prop-w-2-p}
		Let \((\varphi,\bm u)\in H^1(\Omega)\times H^2(\Omega)\) be a solution to the system \eqref{eq-full-linear-original}, and let \(2<p<4\). Suppose that
		\[
			\gtil\in W^{1,p}(\Omega),\qquad \Ftil\in L^p(\Omega),\qquad
			\varphi_{\rm in}\in W^{1,p}(\Sigma_1),
		\]
		and that \(\uha\in W^{2,p}(\Omega)\) satisfies
		\[
			\|\uha\|_{2,p;\Omega}\leq\fa\ep^2,\qquad
			\uha^{(2)}=0,\qquad \pt_2\uha^{(1)}=0
			\quad\text{on }\Sigma_0.
		\]
	     Then, there exists \(\mu_4>0\) such that, for every \(\mu>\mu_4\),
        there is \(\ep_4=\ep_4(\mu,\nu,p,\fa)>0\) so that
        for every \(0<\ep<\ep_4\), the solution \((\varphi,\bm u)\) belongs to
        \(W^{1,p}(\Omega)\times W^{2,p}(\Omega)\) and satisfies
        \begin{equation}\label{eq-w-2-p}
			\begin{aligned}
				&\ep^2\|\nabla\varphi\|_{0,p;\Omega}+\ep^{4}\mu\|\nabla^2\bm u\|_{0,p;\Omega}\\
			\leq{}& C\ep^{-1}\|\varphi_{\rm in}\|_{1,p;\Sigma_1}
			+C(\ep^2+\mu^{-\frac{1}{2}})\ep^2\|\pt_2\gtil\|_{0,p;\Omega}
				 +C(\ep^2+\mu^{-\frac{1}{2}})\|\gtil\|_{0,p;\Omega}
				+C\mu^{-\frac{1}{2}}\|\Ftil\|_{0,p;\Omega},
			\end{aligned}
		\end{equation}
		where the constant $C=C(\fa,\Tf,\Omega,p)$ is independent of \(\ep\).
	\end{proposition}

      To proceed further, we approximate the solution \((\varphi,\bm u)\) via mollification arguments as follows.

      Choose an even mollifier
    \[
        \jmath\in C_c^\infty((-1,1)),\qquad \jmath\geq0,\qquad
        \jmath(s)=\jmath(-s),\qquad
        \int_{\mathbb R}\jmath(s)\dd s=1,
    \]
    and set
    \[
        \jmath_n(s)\eqcolon n\jmath(ns),\qquad
        \mathcal J_n(x_1,x_2)\eqcolon\jmath_n(x_1)\jmath_n(x_2).
    \]
    It is seen that \(\int_{\mathbb R}\jmath_n(s)\dd s=1\). 
    
    Let \(E_1\) be a
    fixed linear Sobolev extension acting only in \(x_1\), from \((0,1)\)
    to \((-1,2)\), with \(E_1(1)=1\). For \(m=0,1,2\), choose it so that
    \[
        \|E_1 f\|_{m,p;(-1,2)\times(-4,4)}
        \leq C\|f\|_{m,p;(0,1)\times(-4,4)}.
    \]
    Choose the same operator bounded in \(W^{m,2}\), \(m=0,1,2\),
    and \(W^{1,\infty}\) on these rectangles. 

    For \(\varpi\in\{\gtil,\Ftil,\uha,\Phi^\ep\}\), use Table
    \ref{tab-symmetric-extension} and continue the same reflections to
    \(-4<x_2<4\). Define, for \(\bm z\in\Omega_{\rm ext}\),
    \[
        \varpi^n(\bm z)\eqcolon
        \int_{\mathbb R^2}E_1(\varpi_{\rm ext})(\bm z-\bm x)
        \mathcal J_n(\bm x)\dd\bm x.
    \]
    These operations are componentwise for vectors, with even
    first component and odd second component. Write \(\Phi^{\ep,n}\)
    for \((\Phi^\ep)^n\). Reflect \(\Up\) and \(\varphi_{\rm in}\)
    evenly to \((-4,4)\) and mollify them only transversely:
    \[
        \Up^n(z_2)\eqcolon
        \int_{\mathbb R}\Up_{\rm ext}(z_2-s)\jmath_n(s)\dd s,
        \qquad \pt_1\Up^n=0,
    \]
    \[
        \varphi_{\rm in}^n(z_2)\eqcolon
        \int_{\mathbb R}\varphi_{{\rm in},{\rm ext}}(z_2-s)
        \jmath_n(s)\dd s.
    \]
    The same symbols denote the smooth reflected ones and their
    restrictions. Then, it follows that
    \begin{gather*}
        \gtil^n\to\gtil\ \text{in }W^{1,p}(\Omega),\qquad
        \Ftil^n\to\Ftil\ \text{in }L^p(\Omega),\qquad
        \varphi_{\rm in}^n\to\varphi_{\rm in}\ \text{in }W^{1,p}(\Sigma_1),\\
        \uha^n\to\uha\ \text{in }W^{2,p}(\Omega),\qquad
        \Up^n\to\Up,\quad\Phi^{\ep,n}\to\Phi^\ep
        \quad\text{in }L^\infty(\Omega),
    \end{gather*}
    as $n\to\infty$.

    For \(q=2,p\) and \(k=0,1\), the reflection, extension \(E_1\) and mollification give
    \begin{gather*}
        \|\gtil^n\|_{1,q;\Omega_{\rm ext}}
        \leq C\|\gtil\|_{1,q;\Omega},\\
        \|\pt_2^k\gtil^n\|_{0,q;\Omega_{\rm ext}}
        \leq C\|\pt_2^k\gtil\|_{0,q;\Omega},\qquad
        \|\Ftil^n\|_{0,q;\Omega_{\rm ext}}
        \leq C\|\Ftil\|_{0,q;\Omega},\qquad
        \|\varphi_{\rm in}^n\|_{1,q;\Sigma_{1,\rm ext}}
        \leq C\|\varphi_{\rm in}\|_{1,q;\Sigma_1}.
    \end{gather*}
    Here, \(C\) depends on the fixed extension geometry, not on
    \(n,\ep,\mu\). Moreover, it holds uniformly in \(n\) that
    \begin{gather*}
        \|\uha^n\|_{2,p;\Omega_{\rm ext}}\leq C\fa\ep^2,\qquad
        \pt_1\Up^n=0,\qquad\|\Up^n\|_{1,\infty;\Omega_{\rm ext}}\leq C,\\
        \|\Phi^{\ep,n}-1\|_{1,\infty;\Omega_{\rm ext}}\leq C\ep^2,
        \qquad\tfrac12\leq\Phi^{\ep,n}\leq\tfrac32,\qquad
        0<c_0'\leq\Up^n+(\uha^n)^{(1)}\leq C_0',
    \end{gather*}
    where \(c_0',\,C_0'>0\) are constants independent of \(n\).

       On \(\Omega_{\rm ext}=(0,1)\times(-3,3)\), the boundary sets are
    \begin{equation*}
        \Sigma_{0,\rm ext}=(0,1)\times\{-3,3\},\qquad
        \Sigma_{1,\rm ext}=\{0\}\times(-3,3),\qquad
        \Sigma_{2,\rm ext}=\{1\}\times(-3,3).
    \end{equation*}
    We are in a position to consider the smooth approximate problem
    \begin{equation}\label{eq-w2p-smooth-extended-system}
        \left\{\begin{aligned}
            (\Up^n+(\uha^n)^{(1)})\pt_1\varphi^n
            +(\uha^n)^{(2)}\pt_2\varphi^n
            +\Phi^{\ep,n}\di\bm u^n&=\ep^2\gtil^n,
            &&\text{in }\Omega_{\rm ext},\\
            \ep^2\bigl(\Up^n\pt_1\bm u^n-\mu\Delta\bm u^n
            -(\mu+\nu)\nabla\di\bm u^n\bigr)+\nabla\varphi^n
            &=\ep^2\Ftil^n,&&\text{in }\Omega_{\rm ext},\\
            \bm n\cdot\mathbb T(\bm u^n)\cdot\bm\tau
            =\bm n\cdot\bm u^n&=0,&&\text{on }\Sigma_{0,\rm ext},\\
            \bm u^n&=0,&&\text{on }\Sigma_{i,\rm ext},\ i=1,2,\\
            \varphi^n&=\varphi_{\rm in}^n,&&\text{on }\Sigma_{1,\rm ext}.
        \end{aligned}\right.
    \end{equation}
    \begin{lemma}\label{lem-w2p-smooth-extended-regularity}
        There exists \(\mu_{3,\rm ext}>0\) so that, for each
        \(\mu>\mu_{3,\rm ext}\), there is
        \(\ep_{3,\rm ext}=\ep_{3,\rm ext}(\mu,\nu,\fa)>0\) such that,
        for \(0<\ep<\ep_{3,\rm ext}\) and each sufficiently large \(n\),
        problem \eqref{eq-w2p-smooth-extended-system} has a unique solution 
        \( (\varphi^n,\bm u^n)\in
    H^1(\Omega_{\rm ext})\times H^2(\Omega_{\rm ext})\). The solution \( (\varphi^n,\bm u^n)\) satisfying the estimates \eqref{eq-full-linear-original-low-estimate}--\eqref{eq-full-linear-original-strong-estimate} with $\Omega$ and $\Sigma_1$ replaced by
on $\Omega_{\rm ext}$ and $\Sigma_{1,\rm ext}$, respectively, and with constants independent of $n,\ep,\mu$. 
In addition, for each fixed $n$, we extend
$(\varphi^n,u^n)$ across $x_2=\pm3$
by even-odd reflection and use
the same notation for the extensions and the extended functions satisfy
\[
    \varphi^n\in H^2(\Omega_{\rm ext}^+),\qquad
    \bm u^n\in H^3(\Omega_{\rm ext}^+),
    \quad
    \Omega_{\rm ext}^+=(0,1)\times(-4,4),
\]
where the higher-order bounds may depend on $n$.

    \end{lemma}
   \begin{proof}
  The arguments of Propositions \ref{prop-linear-equation}, \ref{prop-H-2}, Lemma \ref{lem-full-geometric-linear-H2}, and Proposition \ref{prop-full-linear-H2-original} also apply to the fixed rectangle $\Omega_{\rm ext}$ with the same boundary conditions. Since the coefficient bounds are uniform in $n$, there exist $\mu_{3,\rm ext}>0$ and $\ep_{3,\rm ext}=\ep_{3,\rm ext}(\mu,\nu,\fa)>0$ such that, for $\mu>\mu_{3,\rm ext}$ and $0<\ep<\ep_{3,\rm ext}$, problem \eqref{eq-w2p-smooth-extended-system} admits a unique solution
\[
    (\varphi^n,\bm u^n)\in
    H^1(\Omega_{\rm ext})\times H^2(\Omega_{\rm ext}),
\]
satisfying the corresponding low-order estimates uniformly in $n$.

For each fixed $n$, the coefficients and data are smooth. By even-odd reflection across $x_2=\pm3$, the difference-quotient argument of Proposition \ref{prop-H-2} and local Lam\'e regularity yield
\[
    (\varphi^n,\bm u^n)\in
    H^2(\Omega_{\rm ext}^{+})\times H^3(\Omega_{\rm ext}^{+}),
\]
where $\Omega_{\rm ext}^{+}$ is a fixed neighborhood of $\overline{\Omega_{\rm ext}}$. These higher-order bounds may depend on $n$.
\end{proof}

   From now on, enlarge $\mu_4$ and reduce $\ep_4$, if necessary, so that
\[
    \mu_4\geq
    \max\{\mu_3,\mu_{3,\rm ext},\mu_2,1+|\nu|\},
    \qquad
    \ep_4\leq\min\{\ep_3,\ep_{3,\rm ext}\}.
\]
With $n$ fixed, for simplicity, throughout the following \textit{a priori} estimates we
drop the superscript $n$ and write \((\varphi,\bm u,\gtil,\Ftil,\uha,\Up,\Phi^\ep)\) for the corresponding smooth approximate solution, data and coefficients on $\Omega_{\rm ext}$. 

	\begin{lemma}\label{lem-bounded-by-curl-u}
		For each smooth approximate solution \((\varphi^n,\bm u^n)\) given in Lemma \ref{lem-w2p-smooth-extended-regularity}, it holds that
		\begin{equation}\label{eq-step-1-w2p}
			\begin{aligned}
				&\ep^2\|\pt_2\varphi\|_{0,p;\Omega_{\rm ext}}+\ep^{2+\frac{2}{p}}(2\mu+\nu)^\frac{1}{p}\|\pt_2\varphi(1,\cdot)\|_{0,p;\Sigma_{2,\rm ext}}\\
				\leq{}& C\left(\ep^4\mu\|\curl\pt_2\bm u\|_{0,p;\Omega_{\rm ext}}
				+\ep^{4}(2\mu+\nu)\|\pt_1\varphi\|_{0,p;\Omega_{\rm ext}}\right)\\
				&+C\ep^{-1}\|\varphi_{\rm in}\|_{1,p;\Sigma_{1,\rm ext}}
				+C\ep^4\|\Ftil\|_{0,p;\Omega_{\rm ext}}
				+C\ep^4\bigl(1+(2\mu+\nu)\ep^2\bigr)
				\|\pt_2\gtil\|_{0,p;\Omega_{\rm ext}}\\
				&+C(\ep^2+\mu^{-\frac12})\|\gtil\|_{0,2;\Omega_{\rm ext}}
				+C\mu^{-\frac12}\|\Ftil\|_{0,2;\Omega_{\rm ext}}
				+C\ep^2(\ep^2+\mu^{-\frac12})
				\|\pt_2\gtil\|_{0,2;\Omega_{\rm ext}}\\
				&+C\ep^{-1}\mu^{-\frac12}
				\|\varphi_{\rm in}\|_{1,2;\Sigma_{1,\rm ext}},
			\end{aligned}
		\end{equation}
		where $C=C(\fa,\Tf,\Omega_{\rm ext},p)$ is a positive constant independent of $n$.
	\end{lemma}
    \begin{proof}
            Define
            \begin{equation*}
                 m_\varphi\coloneqq\frac1{|\Omega_{\rm ext}|}
            \int_{\Omega_{\rm ext}}\Phi^\ep\pt_2\varphi
            |\pt_2\varphi|^{p-2}\dd\bm x,\qquad
            \mathfrak h\coloneqq\Phi^\ep\pt_2\varphi
            |\pt_2\varphi|^{p-2}-m_\varphi.
            \end{equation*}
       Then, it holds that \(\int_{\Omega_{\rm ext}}\mathfrak h\dd\bm x=0\). Lemma \ref{lem-Bogovskij} gives an \(\bm\omega\) satisfying
        \begin{equation*}
            \di\bm\omega=\mathfrak h\quad\text{in }\Omega_{\rm ext},\qquad
            \bm\omega=0\quad\text{on }\partial\Omega_{\rm ext},\qquad
            \|\bm\omega\|_{1,p/(p-1);\Omega_{\rm ext}}
            \leq C\|\pt_2\varphi\|_{0,p;\Omega_{\rm ext}}^{p-1}.
        \end{equation*}
        Since the domain has finite measure, 
        \[
            |m_\varphi|\leq
            C\|\pt_2\varphi\|_{0,p-1;\Omega_{\rm ext}}^{p-1}
            \leq C\|\pt_2\varphi\|_{0,p;\Omega_{\rm ext}}^{p-1}.
        \]

        The zero trace of \(\bm\omega\) leads to the distributional identities 
        \begin{equation*}
              \langle\pt_2\Ftil,\bm\omega\rangle
            =-\int_{\Omega_{\rm ext}}\Ftil\cdot\pt_2\bm\omega\dd\bm x,\qquad
            \langle\pt_2(\Up\pt_1\bm u),\bm\omega\rangle
            =-\int_{\Omega_{\rm ext}}\Up\pt_1\bm u
            \cdot\pt_2\bm\omega\dd\bm x.
        \end{equation*}
       Note that
        \[
            \mu\Delta\bm u+(\mu+\nu)\nabla\di\bm u
            =(2\mu+\nu)\nabla\di\bm u-\mu\nabla^\perp\curl\bm u.
        \]
        Differentiating the second equation in \eqref{eq-w2p-smooth-extended-system}
        with respect to \(x_2\) and then testing the resulted equation by \(\bm\omega\) yields
        \begin{equation}\label{lem-bounded-by-curl-u-1}
            \begin{aligned}
            &\int_{\Omega_{\rm ext}}
            \bigl(\pt_2\varphi-\ep^2(2\mu+\nu)\di\pt_2\bm u\bigr)
            \di\bm\omega\dd\bm x\\
            &\quad=\mu\ep^2\langle\nabla^\perp\curl\pt_2\bm u,\bm\omega\rangle
            +\ep^2\langle\pt_2(\Up\pt_1\bm u),\bm\omega\rangle
            -\ep^2\langle\pt_2\Ftil,\bm\omega\rangle.
        \end{aligned}
        \end{equation}
        For the terms on the left side of \eqref{lem-bounded-by-curl-u-1}, we have
          \begin{equation}\label{lem-bounded-by-curl-u-2}
        \begin{aligned}
            \int_{\Omega_{\rm ext}}\pt_2\varphi\di\bm\omega\dd\bm x
            &=\int_{\Omega_{\rm ext}}\Phi^\ep|\pt_2\varphi|^p\dd\bm x
            -m_\varphi\int_{\Omega_{\rm ext}}\pt_2\varphi\dd\bm x,\\
            \int_{\Omega_{\rm ext}}\di\pt_2\bm u\di\bm\omega\dd\bm x
            &=\int_{\Omega_{\rm ext}}\Phi^\ep\pt_2\varphi
            |\pt_2\varphi|^{p-2}\di\pt_2\bm u\dd\bm x
            -m_\varphi\int_{\Omega_{\rm ext}}\di\pt_2\bm u\dd\bm x.
        \end{aligned}
         \end{equation}
		Differentiating the first equation of \eqref{eq-w2p-smooth-extended-system} with respect to \(x_2\), we obtain
		\begin{equation}\label{eq-w2p-smooth-extended-system-x-2}
			\Up\pt_{12}\varphi+\pt_2\Up\pt_1\varphi+\uha\cdot\nabla\pt_{2}\varphi+\pt_2\uha\cdot\nabla\varphi
			+\Phi^\ep\di(\pt_2\bm u)+\pt_2\Phi^\ep\di\bm u=\ep^2\pt_2 \gtil.
		\end{equation}
        Multiplying \eqref{eq-w2p-smooth-extended-system-x-2} by \(\pt_2\varphi|\pt_2\varphi|^{p-2}\) and integrating by parts gives
          \begin{equation}\label{lem-bounded-by-curl-u-3}
        \begin{aligned}
            &-\int_{\Omega_{\rm ext}}\Phi^\ep\pt_2\varphi
            |\pt_2\varphi|^{p-2}\di\pt_2\bm u\dd\bm x\\
            &\quad=\frac1p\int_{-3}^3
            \bigl[(\Up+\uha^{(1)})|\pt_2\varphi|^p\bigr]_{x_1=0}^{x_1=1}
            \dd x_2
            -\frac1p\int_{\Omega_{\rm ext}}(\di\uha)
            |\pt_2\varphi|^p\dd\bm x\\
            &\qquad+\int_{\Omega_{\rm ext}}\pt_2\varphi|\pt_2\varphi|^{p-2}
            \bigl(\pt_2\Up\pt_1\varphi+\pt_2\uha\cdot\nabla\varphi
            +\pt_2\Phi^\ep\di\bm u-\ep^2\pt_2\gtil\bigr)\dd\bm x,
         \end{aligned}
         \end{equation}
        where we have used the fact that \(\pt_1\Up=0\) and \(\uha^{(2)}=0\) at
        \(x_2=\pm3\).

Combining \eqref{lem-bounded-by-curl-u-1}--\eqref{lem-bounded-by-curl-u-2} and \eqref{lem-bounded-by-curl-u-3} leads to
\begin{align*}
    &\int_{\Omega_{\rm ext}}\Phi^\ep|\pt_2\varphi|^p\dd\bm x
    +\frac{(2\mu+\nu)\ep^2}{p}
    \int_{-3}^3(\Up+\uha^{(1)})
    |\pt_2\varphi|^p(1,x_2)\dd x_2\\
    &\quad\leq
    \frac{(2\mu+\nu)\ep^2}{p}
    \int_{-3}^3(\Up+\uha^{(1)})
    |\pt_2\varphi|^p(0,x_2)\dd x_2\\
    &\qquad+
    \frac{(2\mu+\nu)\ep^2}{p}
    \left|\int_{\Omega_{\rm ext}}
    (\di\uha)|\pt_2\varphi|^p\dd\bm x\right|
    +I_{\rm tr}+I_{\rm B}+I_{\rm av},
\end{align*}
where, for a sufficiently large constant $C$,
\begin{align*}
    I_{\rm tr}\coloneqq{}&(2\mu+\nu)\ep^2
    \left|\int_{\Omega_{\rm ext}}
    \pt_2\varphi|\pt_2\varphi|^{p-2}
    \bigl(\pt_2\Up\pt_1\varphi
    +\pt_2\uha\cdot\nabla\varphi
    +\pt_2\Phi^\ep\di\bm u
    -\ep^2\pt_2\gtil\bigr)\dd\bm x\right|,\\
    I_{\rm B}\coloneqq{}&C\Bigl(
    \ep^2\mu\|\curl\pt_2\bm u\|_{0,p;\Omega_{\rm ext}}
    +\ep^2\|\Ftil\|_{0,p;\Omega_{\rm ext}}
    +\ep^2\|\Up\pt_1\bm u\|_{0,p;\Omega_{\rm ext}}\Bigr)
    \|\pt_2\varphi\|_{0,p;\Omega_{\rm ext}}^{p-1},\\
    I_{\rm av}\coloneqq{}&C\Bigl(
    \|\pt_2\varphi\|_{0,1;\Omega_{\rm ext}}
    +\ep^2(2\mu+\nu)
    \|\nabla^2\bm u\|_{0,1;\Omega_{\rm ext}}\Bigr)
    \|\pt_2\varphi\|_{0,p-1;\Omega_{\rm ext}}^{p-1}.
\end{align*}
By the coefficient bounds established above and Young's inequality, we have
\begin{equation*}
    I_{\rm tr}\leq \frac14\|\pt_2\varphi\|_{0,p;\Omega_{\rm ext}}^p
    +C(2\mu+\nu)^p\ep^{2p}
    \|\pt_1\varphi\|_{0,p;\Omega_{\rm ext}}^p
    +C(2\mu+\nu)^p\ep^{4p}
    \bigl(
    \|\pt_2\gtil\|_{0,p;\Omega_{\rm ext}}^p
    +\|\bm u\|_{1,p;\Omega_{\rm ext}}^p
    \bigr),
\end{equation*}
and
\begin{equation*}
    I_{\rm B}\leq \frac14\|\pt_2\varphi\|_{0,p;\Omega_{\rm ext}}^p
    +C\mu^p\ep^{2p}
    \|\curl\pt_2\bm u\|_{0,p;\Omega_{\rm ext}}^p
    +C\ep^{2p}
    \bigl(
    \|\Ftil\|_{0,p;\Omega_{\rm ext}}^p
    +\|\bm u\|_{1,p;\Omega_{\rm ext}}^p
    \bigr).
\end{equation*}

For the term $I_{\rm av}$, H\"older's inequality and the estimates of Lemma~\ref{lem-w2p-smooth-extended-regularity} give
\begin{align*}
    I_{\rm av}\leq{}&
    C\Bigl(
    \|\pt_2\varphi\|_{0,2;\Omega_{\rm ext}}
    +\ep^2(2\mu+\nu)
    \|\nabla^2\bm u\|_{0,2;\Omega_{\rm ext}}\Bigr)
    \|\pt_2\varphi\|_{0,p;\Omega_{\rm ext}}^{p-1}\\
    \leq{}&
    \frac14\|\pt_2\varphi\|_{0,p;\Omega_{\rm ext}}^p
    +C(1+(2\mu+\nu)\ep^2)\ep^{-3p}\mu^{-p/2}
    \|\varphi_{\rm in}\|_{1,2;\Sigma_{1,\rm ext}}^p\\
    &+C(1+(2\mu+\nu)\ep^2)
    (\ep^2+\mu^{-1/2})^p
    \|\pt_2\gtil\|_{0,2;\Omega_{\rm ext}}^p\\
    &+C(1+(2\mu+\nu)\ep^2)\ep^{-2p}\mu^{-p/2}
    \|\Ftil\|_{0,2;\Omega_{\rm ext}}^p
    +C(1+(2\mu+\nu)\ep^2)\ep^{-2p}
    (\ep^2+\mu^{-1/2})^p
    \|\gtil\|_{0,2;\Omega_{\rm ext}}^p.
\end{align*}

Moreover, it holds that
\[
    \left|\int_{\Omega_{\rm ext}}
    (\di\uha)|\pt_2\varphi|^p\dd\bm x\right|
    \leq C\ep^2
    \|\pt_2\varphi\|_{0,p;\Omega_{\rm ext}}^p.
\]
The embedding
$H^2(\Omega_{\rm ext})\hookrightarrow
W^{1,p}(\Omega_{\rm ext})$
and Lemma~\ref{lem-w2p-smooth-extended-regularity}
give
\begin{align*}
    &\bigl(\ep^4+(2\mu+\nu)\ep^6\bigr)
    \|\bm u\|_{1,p;\Omega_{\rm ext}}
    \leq
    C\ep^{-1}\mu^{-1/2}
    \|\varphi_{\rm in}\|_{1,2;\Sigma_{1,\rm ext}}
    +C\ep^2(\ep^2+\mu^{-1/2})
    \|\pt_2\gtil\|_{0,2;\Omega_{\rm ext}}\\
    &\qquad+C(\ep^2+\mu^{-1/2})
    \|\gtil\|_{0,2;\Omega_{\rm ext}}
    +C\mu^{-1/2}\|\Ftil\|_{0,2;\Omega_{\rm ext}}.
\end{align*}

Finally, by taking $\ep$ sufficiently small, we can obtain
\eqref{eq-step-1-w2p} from the above estimates.

The proof is complete.
    \end{proof}

	\begin{proof}[Proof of Proposition \ref{prop-w-2-p}]
        The first equation in \eqref{eq-w2p-smooth-extended-system} gives
		\begin{equation}\label{eq-pt1-phi-lp}
			\begin{aligned}
				\|\pt_1\varphi\|_{0,p;\Omega_{\rm ext}}
				\leq{}& C\|\uha\|_{0,\infty;\Omega_{\rm ext}}\|\pt_2\varphi\|_{0,p;\Omega_{\rm ext}}
				+ C\left(\ep^2\|\gtil\|_{0,p;\Omega_{\rm ext}}+\|\Phi^\ep\|_{0,\infty;\Omega_{\rm ext}}\|\bm u\|_{1,p;\Omega_{\rm ext}}\right)\\
				\leq{}&  C\ep^2(\|\pt_2\varphi\|_{0,p;\Omega_{\rm ext}}+\|\gtil\|_{0,p;\Omega_{\rm ext}})+ C\|\bm u\|_{1,p;\Omega_{\rm ext}},
			\end{aligned}
		\end{equation}
        By Lemma \ref{lem-bounded-by-curl-u}, it remains to control
        \(\|\curl\pt_2\bm u\|_{0,p;\Omega_{\rm ext}}\), which is bounded
        by the \(W^{1,p}(\Omega_{\rm ext})\) norm of \(\curl\bm u\).

		\medskip\noindent\textbf{Step 1: Interior estimate of $\curl\bm u$.}
        Fix \(0<r_0<1/32\), depending only on the geometry, so that
        \([1/8,7/8]\times[-3,3]\) is covered by finitely many
        \(B_{r_0}(\bm x_0)\) whose doubled balls lie in
        \(\Omega_{\rm ext}^{+}\). Choose cutoffs \(\chi_1\), equal to
        one on these balls and supported in \(B_{2r_0}(\bm x_0)\).
        If a ball crosses \(x_2=\pm3\), use the true-wall reflection
        from Lemma \ref{lem-w2p-smooth-extended-regularity}.
        Multiplying the second equation in \eqref{eq-w2p-smooth-extended-system} by \(\chi_1\) gives
        \begin{equation}\label{eq-interior-curl-1}
            \nabla\left(\chi_1\varphi-(2\mu+\nu)\ep^2\di(\chi_1\bm u)\right)
            +\mu\ep^2\nabla^\perp(\nabla\times(\chi_1\bm u))=\bm F_1,
        \end{equation}
		where
		\begin{align*}
			\bm F_1={}&-\ep^2\chi_1\Up\pt_1\bm u
			+\chi_1\ep^2\Ftil+\varphi\nabla\chi_1\\
			&-\mu\ep^2\left(2\nabla\chi_1\cdot\nabla\bm u
			+\bm u\Delta\chi_1\right)
			-(\mu+\nu)\ep^2\left(\nabla(\bm u\cdot\nabla\chi_1)
			+\di\bm u\nabla\chi_1\right).
		\end{align*}
        Taking curl of \eqref{eq-interior-curl-1} yields
        \(-\mu\ep^2\Delta\curl(\chi_1\bm u)=\curl\bm F_1\).
        The standard elliptic estimates lead to
        \begin{equation}\label{eq-interior-curl}
          \mu\ep^2\|\curl\bm u\|_{1,p;B_{r_0}(\bm x_0)}
				\leq C\Bigl(
					\|\varphi\|_{0,p;\Omega_{\rm ext}}
					+\ep^2\|\Ftil\|_{0,p;\Omega_{\rm ext}}+(2\mu+\nu)\ep^2\|\bm u\|_{1,p;\Omega_{\rm ext}}\Bigr).  
        \end{equation}
		
        \medskip\noindent\textbf{Step 2: Boundary estimate of $\curl\bm u$ near the inlet and outlet.}
		Denote
		\begin{align*}
			B_r(\bm z)\coloneqq{}&\{\bm x\in\R^2\colon |\bm x-\bm z|<r\},\qquad
			\mathfrak{T}_r(\bm z)\coloneqq{} B_r(\bm z)\cap\{\bm x\in\R^2\colon x_1=z_1\},\\
			B_r^\pm(\bm z)\coloneqq{}&\{\bm x\in B_r(\bm z)\colon x_1\gtrless z_1\},\qquad
			(\pt B_r)^\pm(\bm z)\coloneqq{} \{\bm x\in\pt B_r(\bm z)\colon x_1\gtrless z_1\}.
		\end{align*}

        Let $\bm x_0\in\overline{\Sigma_{1,\rm ext}}$,
and choose $\chi_2\in C_c^\infty(B_{3/4}(\bm x_0))$
such that $\chi_2=1$ on $B_{1/2}(\bm x_0)$.
By reflection across $x_2=\pm3$, the corner points
become flat boundary points in $\Omega_{\rm ext}^+$,
and the reflected inlet data satisfy the corresponding
Sobolev trace estimates.

Multiplying \eqref{eq-w2p-smooth-extended-system}
by $\chi_2$, we obtain
		\begin{equation}\label{eq-boundary-curl-1}
			\Up\pt_1(\chi_2\varphi)=\chi_2(\ep^2\gtil-\uha\cdot\nabla\varphi-\Phi^\ep\di\bm u)+\Up\varphi\pt_1\chi_2,\quad\text{in }\Omega_{\rm ext}^{+},
		\end{equation}
		and
		\begin{equation}\label{eq-boundary-curl-2}
			\nabla(\chi_2\varphi)-\mu\ep^2\Delta(\chi_2\bm u)-(\mu+\nu)\ep^2\nabla\di(\chi_2\bm u)=\bm F_2,\quad \text{in }\Omega_{\rm ext}^{+},
		\end{equation}
		where
		\begin{equation*}
			\bm F_2= -\ep^2\chi_2\Up\pt_1\bm u+\chi_2\ep^2\Ftil+\varphi\nabla\chi_2
			-(\mu+\nu)\ep^2(\nabla(\bm u\cdot\nabla\chi_2)+\di \bm u\nabla\chi_2)-\mu\ep^2(2\nabla\chi_2\cdot\nabla\bm u+\bm u\Delta\chi_2).
		\end{equation*}

        Since \(\mu>\mu_4\geq1+|\nu|\),
        \[
            \mu+\nu>0,\qquad 1\leq\frac{2\mu+\nu}{\mu}\leq3.
        \]
        The normalized Lam\'e constants are uniform, and the fixed cutoff yields
        \begin{equation*}
            \|\bm F_2\|_{0,p;B_1^+(\bm x_0)}
            \leq C\Bigl( \ep^2\|\Ftil\|_{0,p;B_1^+(\bm x_0)}
            +\|\varphi\|_{0,p;B_1^+(\bm x_0)}
            +(2\mu+\nu)\ep^2\|\bm u\|_{1,p;B_1^+(\bm x_0)}
            +\ep^2\|\pt_1\bm u\|_{0,p;B_1^+(\bm x_0)}\Bigr).
        \end{equation*}
		Taking \(r=\frac{1}{2}\), \(\qq=\ep^{-2}\chi_2\varphi\), and \(\bm R=-\ep^{-2}\bm F_2\) in Lemma \ref{lem-boundary-estimate}, we have
		\begin{equation}\label{eq-boundary-curl-3}
			\ep^2\|\curl\bm W\|_{1,p;B_{\frac{1}{2}}^+(\bm x_0)} \leq C(p,\mu_2)\Bigl(\|\chi_2\varphi\|_{1-1/p,p;\mathfrak{T}_{1}(\bm x_0)}+\|\bm F_2\|_{0,p;B_1^+(\bm x_0)}+\|\pt_1(\chi_2\varphi)\|_{0,p;B_1^+(\bm x_0)}	\Bigr).
		\end{equation}

        Set \(\bm v=\chi_2\bm u-\bm W\). Then,
        \(\mu\Delta\bm v+(\mu+\nu)\nabla\di\bm v=0\) in
        \(B_1^+(\bm x_0)\), with \(\bm v=-\bm W\) on its boundary
        and \(\bm v=0\) on the flat part. The estimates for elliptic systems, together with Lemma \ref{lem-boundary-estimate}
        give, for \(k>1\),
		\begin{equation}\label{eq-boundary-curl-4}
			\|\bm v\|_{k,2;B_{\frac{1}{4}}^+(\bm x_0)}\leq C(k)\|\bm W\|_{1,2;B_\frac{39}{40}^+(\bm x_0)}\leq C(k,p,\mu_2)\ep^{-2}(\|\varphi\|_{0,2;B_1^+(\bm x_0)}+\|\bm F_2\|_{0,2;B_{1}^+(\bm x_0)}).
		\end{equation}
		        Taking \(k=3\) and using \(H^3\hookrightarrow W^{2,p}\) in two
        dimensions leads to the required \(W^{1,p}\) estimate for
        \(\curl\bm v\) on \(B_{1/4}^+(\bm x_0)\).

It follows from the first equation \eqref{eq-w2p-smooth-extended-system} that
\[
(\Up+\uha^{(1)})\pt_1(\chi_2\varphi)
    =\chi_2\bigl(
    \ep^2\gtil-\uha^{(2)}\pt_2\varphi
    -\Phi^\ep\di\bm u\bigr)
    +(\Up+\uha^{(1)})\varphi\pt_1\chi_2.
\]
       Since \(p>2\), \(W^{1,p}\hookrightarrow L^\infty\) in two
        dimensions. Therefore,
        \begin{equation}\label{eq-boundary-density-x1}
            \begin{aligned}
                \|\pt_1(\chi_2\varphi)\|_{0,p;B_1^+(\bm x_0)}
                \leq C\Bigl(
                &\ep^2\|\gtil\|_{0,p;B_1^+(\bm x_0)}
                +\|\uha\|_{1,p;B_1^+(\bm x_0)}
                 \|\pt_2\varphi\|_{0,p;B_1^+(\bm x_0)}
                \\
                &+\|\bm u\|_{1,p;B_1^+(\bm x_0)}
                +\|\varphi\|_{0,p;B_1^+(\bm x_0)}
                \Bigr).
            \end{aligned}
        \end{equation}

        Combining \eqref{eq-boundary-curl-3}--\eqref{eq-boundary-density-x1},
        and the bound for \(\bm F_2\), and using
        \(L^p(B_1^+)\hookrightarrow L^2(B_1^+)\) and
        \((2\mu+\nu)\ep^2\leq1\), we obtain
        \begin{equation}\label{eq-boundary-curl-5}
            \begin{aligned}
                \|\curl\bm u\|_{1,p;B_{\frac14}^+(\bm x_0)}
                 \leq{}&
                C\ep^{-2}
                \|\varphi_{\rm in}\|_{1-1/p,p;\Sigma_{1,\rm ext}}
                +C\ep^{-2}
                \|\uha\|_{1,p;B_1^+(\bm x_0)}
                \|\pt_2\varphi\|_{0,p;B_1^+(\bm x_0)}
                \\
                &+C\ep^{-2}
                \|\bm u\|_{1,p;B_1^+(\bm x_0)}
                +C\ep^{-2}
                \|\varphi\|_{0,p;B_1^+(\bm x_0)}
                \\
                &+C\left(
                \|\gtil\|_{0,p;B_1^+(\bm x_0)}
                +\|\Ftil\|_{0,p;B_1^+(\bm x_0)}
                \right).
            \end{aligned}
        \end{equation}

        Similarly, for \(\bm x_0\in\overline{\Sigma_{2,\rm ext}}\),
		\begin{equation}\label{eq-boundary-curl-6}
			\begin{aligned}
				\|\curl\bm u\|_{1,p;B_{\frac{1}{4}}^-(\bm x_0)}
				\leq{}& C\ep^{-2}\|\varphi(1,\cdot)\|_{1-1/p,p;\Sigma_{2,\rm ext}}+C\ep^{-2} \|\uha\|_{1,p;B_1^-(\bm x_0)}\|\pt_2\varphi\|_{0,p;B_1^-(\bm x_0)}\\
				&+ C\ep^{-2}\|\bm u\|_{1,p;B_1^-(\bm x_0)}+C\ep^{-2}\|\varphi\|_{0,p;B_1^-(\bm x_0)}\\
				&+C(\|\gtil\|_{0,p;B_1^-(\bm x_0)}+\|\Ftil\|_{0,p;B_1^-(\bm x_0)}).
			\end{aligned}
		\end{equation}

        A fixed finite covering of \(\overline{\Omega_{\rm ext}}\) together with \eqref{eq-boundary-curl-5}--\eqref{eq-boundary-curl-6} now gives
        \begin{equation}\label{eq-global-curl-w1p}
            \begin{aligned}
                \mu\ep^2\|\curl\bm u\|_{1,p;\Omega_{\rm ext}}
                \leq{}&C\mu\Bigl(
                \|\varphi_{\rm in}\|_{1-1/p,p;\Sigma_{1,\rm ext}}
                +\|\varphi(1,\cdot)\|_{1-1/p,p;\Sigma_{2,\rm ext}}\\
                &\quad+\ep^2\|\pt_2\varphi\|_{0,p;\Omega_{\rm ext}}
                +\|\bm u\|_{1,p;\Omega_{\rm ext}}
                +\|\varphi\|_{0,p;\Omega_{\rm ext}}\\
                &\quad+\ep^2\|\gtil\|_{0,p;\Omega_{\rm ext}}
                +\ep^2\|\Ftil\|_{0,p;\Omega_{\rm ext}}\Bigr),
            \end{aligned}
        \end{equation}
        where we have used \(\|\uha\|_{1,p;\Omega_{\rm ext}}\leq C\ep^2\), \(\mu\geq1\).

        Since \(\|\curl\pt_2\bm u\|_{0,p;\Omega_{\rm ext}}
        \leq\|\curl\bm u\|_{1,p;\Omega_{\rm ext}}\), substituting
        \eqref{eq-global-curl-w1p} and \eqref{eq-pt1-phi-lp} into
        \eqref{eq-step-1-w2p}, and then reducing \(\ep_4\) so that
        \(C\mu\ep^2\leq1/4\), we get
			\begin{align*}
				&\ep^2\|\pt_2\varphi\|_{0,p;\Omega_{\rm ext}}
				+\ep^{2+\frac{2}{p}}(2\mu+\nu)^\frac{1}{p}
				\|\pt_2\varphi(1,\cdot)\|_{0,p;\Sigma_{2,\rm ext}}\\
			\leq{}&C\ep^2\mu\left(
			\|\varphi_{\rm in}\|_{1-1/p,p;\Sigma_{1,\rm ext}}
			+\|\varphi(1,\cdot)\|_{1-1/p,p;\Sigma_{2,\rm ext}}\right)\\
			&+C\ep^2\mu\|\bm u\|_{1,p;\Omega_{\rm ext}}
			+C\ep^2\mu\|\varphi\|_{0,p;\Omega_{\rm ext}}
			+C\ep^4\mu\left(\|\gtil\|_{0,p;\Omega_{\rm ext}}
			+\|\Ftil\|_{0,p;\Omega_{\rm ext}}\right)\\
			&+C\ep^4\bigl(1+(2\mu+\nu)\ep^2\bigr)
			\|\pt_2\gtil\|_{0,p;\Omega_{\rm ext}}
			+C\ep^{-1}\|\varphi_{\rm in}\|_{1,p;\Sigma_{1,\rm ext}}\\
			&+C(\ep^2+\mu^{-\frac12})\|\gtil\|_{0,2;\Omega_{\rm ext}}
			+C\mu^{-\frac12}\|\Ftil\|_{0,2;\Omega_{\rm ext}}
			+C\ep^2(\ep^2+\mu^{-\frac12})
			\|\pt_2\gtil\|_{0,2;\Omega_{\rm ext}}\\
			&+C\ep^{-1}\mu^{-\frac12}
			\|\varphi_{\rm in}\|_{1,2;\Sigma_{1,\rm ext}}.
		\end{align*}

        For the outlet trace, we have
        \[
            \|f\|_{1,p;\Sigma_{2,\rm ext}}
            \leq C\bigl(\|\pt_2f\|_{0,p;\Sigma_{2,\rm ext}}
            +\|f\|_{0,2;\Sigma_{2,\rm ext}}\bigr).
        \]
        Then, interpolation, Young's inequality and Lemma
        \ref{lem-w2p-smooth-extended-regularity} give
        \begin{equation}\label{eq-boundary-W2p-outlet}
            \begin{aligned}
                  C\ep^2\mu\|\varphi(1,\cdot)\|_{1-1/p,p;\Sigma_{2,\rm ext}}
            \leq{}&C\ep^2\mu
            \|\varphi(1,\cdot)\|_{0,2;\Sigma_{2,\rm ext}}^{\frac{2}{3p-2}}
            \|\varphi(1,\cdot)\|_{1,p;\Sigma_{2,\rm ext}}^{\frac{3p-4}{3p-2}}\\
            \leq{}&\frac{\ep^{2+\frac2p}(2\mu+\nu)^{1/p}}4
            \|\pt_2\varphi(1,\cdot)\|_{0,p;\Sigma_{2,\rm ext}}\\
            \quad+C(\mu)\ep^{\frac4p-1}\|\varphi(1,\cdot)\|_{0,2;\Sigma_{2,\rm ext}} \leq{}&\frac{\ep^{2+\frac2p}(2\mu+\nu)^{1/p}}4
            \|\pt_2\varphi(1,\cdot)\|_{0,p;\Sigma_{2,\rm ext}}\\
            &+C(\mu)\ep^{\frac4p-1}\Bigl(
            (\ep^2+\mu^{-1/2})\|\gtil\|_{0,2;\Omega_{\rm ext}}
            +\mu^{-1/2}\|\Ftil\|_{0,2;\Omega_{\rm ext}}\\
            &\hspace{9em}+\ep^{-1}\mu^{-1/2}
            \|\varphi_{\rm in}\|_{1,2;\Sigma_{1,\rm ext}}\Bigr).
            \end{aligned}
        \end{equation}
        Under \(\mu\ep^{4/p}\leq1\), Young's inequality leads to
        \begin{equation}\label{eq-interior-W2p-u}
            \begin{aligned}
                   C\ep^2\mu\|\bm u\|_{1,p;\Omega_{\rm ext}}
            \leq{}&C\ep^2\mu\|\bm u\|_{1,2;\Omega_{\rm ext}}^{\frac{p}{2(p-1)}}
            \|\bm u\|_{2,p;\Omega_{\rm ext}}^{\frac{p-2}{2(p-1)}}
                   \leq{} a\mu\ep^4\|\bm u\|_{2,p;\Omega_{\rm ext}}
            +C(a)\mu\ep^{\frac4p}\|\bm u\|_{1,2;\Omega_{\rm ext}}\\
            \leq{}&a\mu\ep^4\|\bm u\|_{2,p;\Omega_{\rm ext}}
            +C(a)\mu^{-1/2}\Bigl(
            \ep^{-1}\|\varphi_{\rm in}\|_{1,2;\Sigma_{1,\rm ext}}
            +\|\gtil\|_{0,2;\Omega_{\rm ext}}
            +\|\Ftil\|_{0,2;\Omega_{\rm ext}}\Bigr),
            \end{aligned}
        \end{equation}
            where \(a>0\) is a constant.

        For \(\varphi\), requiring also \(C(\mu)\ep^2\leq1\), we have
        \begin{equation}\label{eq-interior-W2p-phi}
            \begin{aligned}
                  C\ep^2\mu\|\varphi\|_{0,p;\Omega_{\rm ext}}
            \leq{}&C\ep^2\mu\|\varphi\|_{0,2;\Omega_{\rm ext}}^{\frac2p}
            \|\varphi\|_{1,2;\Omega_{\rm ext}}^{1-\frac2p}
                  \leq{} \ep^2\|\nabla\varphi\|_{0,2;\Omega_{\rm ext}}
            +C(\mu)\ep^2\|\varphi\|_{0,2;\Omega_{\rm ext}}\\
            \leq{}&C\ep^{-1}\mu^{-1/2}\|\varphi_{\rm in}\|_{1,2;\Sigma_{1,\rm ext}}
            +C(\ep^2+\mu^{-1/2})\ep^2\|\pt_2\gtil\|_{0,2;\Omega_{\rm ext}}\\
            &+C\mu^{-1/2}\|\Ftil\|_{0,2;\Omega_{\rm ext}}
            +C(\ep^2+\mu^{-1/2})\|\gtil\|_{0,2;\Omega_{\rm ext}}.
            \end{aligned}
        \end{equation}
                The restriction \(2<p<4\) gives \(4/p-1>0\), so the factor
        \(C(\mu)\ep^{4/p-1}\) can be made small after fixing \(\mu\).
        The estimates \eqref{eq-interior-W2p-u}--\eqref{eq-interior-W2p-phi} yield
			\begin{equation}\label{eq-w-2-p-mixed-pressure}
			\begin{aligned}
			&\ep^2\|\pt_2\varphi\|_{0,p;\Omega_{\rm ext}}+\ep^{2+\frac{2}{p}}(2\mu+\nu)^\frac{1}{p}\|\pt_2\varphi(1,\cdot)\|_{0,p;\Sigma_{2,\rm ext}}\\
			\leq{}&a\mu\ep^4\|\bm u\|_{2,p;\Omega_{\rm ext}}+C\ep^{-1}\|\varphi_{\rm in}\|_{1,p;\Sigma_{1,\rm ext}}
			    +C\ep^{4}\mu\left(\|\gtil\|_{0,p;\Omega_{\rm ext}}
			    +\|\Ftil\|_{0,p;\Omega_{\rm ext}}\right)\\
				&+C\ep^4\bigl(1+(2\mu+\nu)\ep^2\bigr)
				\|\pt_2\gtil\|_{0,p;\Omega_{\rm ext}}\\
				&+C\bigl(1+C(\mu)\ep^{\frac4p-1}\bigr)
				\left((\ep^2+\mu^{-\frac12})\|\gtil\|_{0,2;\Omega_{\rm ext}}
				+\mu^{-\frac12}\|\Ftil\|_{0,2;\Omega_{\rm ext}}\right.\\
				&\hspace{7em}\left.
				+\ep^2(\ep^2+\mu^{-\frac12})
				\|\pt_2\gtil\|_{0,2;\Omega_{\rm ext}}
				+\ep^{-1}\mu^{-\frac12}
				\|\varphi_{\rm in}\|_{1,2;\Sigma_{1,\rm ext}}\right).
							\end{aligned}
			\end{equation}

      It follows from symmetric reflection across $x_2=\pm3$
        and the interior and flat-boundary Lam\'e
          $W^{2,p}$ estimates that
          \begin{equation}
            \label{eq-lame-estimates}
             \ep^2\mu\|\bm u\|_{2,p;\Omega_{\rm ext}}
    \leq C\left(
    \|\nabla\varphi\|_{0,p;\Omega_{\rm ext}}
    +\ep^2\|\Ftil\|_{0,p;\Omega_{\rm ext}}
    +\ep^2\|\bm u\|_{1,p;\Omega_{\rm ext}}
    \right).
          \end{equation}

        Multiply by \(\ep^2\) and use \eqref{eq-pt1-phi-lp},
        \eqref{eq-interior-W2p-u}, \eqref{eq-w-2-p-mixed-pressure}, and \eqref{eq-lame-estimates}. Choose \(a\) small enough and then reduce
        \(\ep_4\) to absorb the resulting
        \(\ep^4\mu\|\bm u\|_{2,p;\Omega_{\rm ext}}\) term.
        The resulting mixed estimate is
        \begin{equation}\label{eq-w2p-mixed-ext}
            \begin{aligned}
			&\ep^2\|\nabla\varphi\|_{0,p;\Omega_{\rm ext}}
			+\ep^{2+\frac2p}(2\mu+\nu)^{\frac1p}
			\|\pt_2\varphi(1,\cdot)\|_{0,p;\Sigma_{2,\rm ext}}
			+\ep^4\mu\|\bm u\|_{2,p;\Omega_{\rm ext}}\\
		\leq{}&C\ep^{-1}\|\varphi_{\rm in}\|_{1,p;\Sigma_{1,\rm ext}}
			+C\mu\ep^4\left(
			\|\gtil\|_{0,p;\Omega_{\rm ext}}+\|\Ftil\|_{0,p;\Omega_{\rm ext}}\right)\\
			&+C\ep^4(1+\mu\ep^2)\|\pt_2\gtil\|_{0,p;\Omega_{\rm ext}}
			+C\left(1+C(\mu)\ep^{\frac4p-1}\right)
			\left((\ep^2+\mu^{-\frac12})\|\gtil\|_{0,2;\Omega_{\rm ext}}
			+\mu^{-\frac12}\|\Ftil\|_{0,2;\Omega_{\rm ext}}\right.\\
			&\hspace{8em}\left.
			+\ep^2(\ep^2+\mu^{-\frac12})
			\|\pt_2\gtil\|_{0,2;\Omega_{\rm ext}}
			+\ep^{-1}\mu^{-\frac12}
			\|\varphi_{\rm in}\|_{1,2;\Sigma_{1,\rm ext}}\right),
		\end{aligned}
        \end{equation}

       Thus, requiring \(C(\mu)\ep^{4/p-1}\leq1\) and
        \(\mu\ep^2+\mu^{3/2}\ep^4\leq1\) and enlarging the \(L^2\) data norms to their
        \(L^p\) counterparts gives
		\begin{align*}
			&\ep^2\|\nabla\varphi\|_{0,p;\Omega_{\rm ext}}+\ep^{2+\frac{2}{p}}(2\mu+\nu)^\frac{1}{p}\|\pt_2\varphi(1,\cdot)\|_{0,p;\Sigma_{2,\rm ext}}
			+\ep^{4}\mu\|\bm u\|_{2,p;\Omega_{\rm ext}}\\
			\leq{}& C\ep^{-1}\|\varphi_{\rm in}\|_{1,p;\Sigma_{1,\rm ext}}
			+C(\ep^2+\mu^{-\frac{1}{2}})\ep^2\|\pt_2\gtil\|_{0,p;\Omega_{\rm ext}}
			+C(\ep^2+\mu^{-\frac{1}{2}})\|\gtil\|_{0,p;\Omega_{\rm ext}}
					+C\mu^{-\frac{1}{2}}\|\Ftil\|_{0,p;\Omega_{\rm ext}}.
		\end{align*}

       To discuss the convergence of the sequence, we now restore the superscript \(n\). The uniform estimate \eqref{eq-w2p-mixed-ext} and the inequality
        \[
            \|\varphi^n\|_{0,p;\Omega_{\rm ext}}
            \leq C\bigl(\|\varphi_{\rm in}^n\|_{0,p;\Sigma_{1,\rm ext}}
            +\|\pt_1\varphi^n\|_{0,p;\Omega_{\rm ext}}\bigr)
        \]
        yield, for fixed \(\ep,\mu\), a subsequence with
        \begin{gather*}
            \varphi^n\rightharpoonup\varphi_{\rm ext}^{\infty}
            \ \text{in }W^{1,p}(\Omega_{\rm ext}),\qquad
            \bm u^n\rightharpoonup\bm u_{\rm ext}^{\infty}
            \ \text{in }W^{2,p}(\Omega_{\rm ext}),\\
            \varphi^n\to\varphi_{\rm ext}^{\infty}
            \ \text{in }L^p(\Omega_{\rm ext}),\qquad
            \bm u^n\to\bm u_{\rm ext}^{\infty}
            \ \text{in }W^{1,p}(\Omega_{\rm ext}), \quad \text{as } n \to \infty.
        \end{gather*}
        The outlet tangential derivatives also converge weakly in
        \(L^p(\Sigma_{2,\rm ext})\). Testing against smooth functions
        identifies their limit with the derivative of the limiting trace.

        The prescribed data \(\gtil^n,\Ftil^n,\varphi_{\rm in}^n\)
        converge to their reflected limits in \(W^{1,p}(\Omega_{\rm ext})\),
        \(L^p(\Omega_{\rm ext})\), and \(W^{1,p}(\Sigma_{1,\rm ext})\),
        respectively. Also \(\uha^n\to\uha_{\rm ext}\) in
        \(W^{2,p}(\Omega_{\rm ext})\), while \(\Up^n\to\Up_{\rm ext}\)
        and \(\Phi^{\ep,n}\to\Phi^\ep_{\rm ext}\) in
        \(L^\infty(\Omega_{\rm ext})\). Thus the coefficient
        products and boundary traces in
        \eqref{eq-w2p-smooth-extended-system} pass to the limit, giving
        the unregularized reflected problem on \(\Omega_{\rm ext}\).

        The even-odd extension of the original solution from Proposition
        \ref{prop-full-linear-H2-original} belongs to
        \(H^1(\Omega_{\rm ext})\times H^2(\Omega_{\rm ext})\) and,
        by its free-slip traces, solves the same reflected problem
        without interface measures. By uniqueness of the linear problem on
$\Omega_{\rm ext}$, we have
\[
    (\varphi_{\rm ext}^{\infty},\bm u_{\rm ext}^{\infty})
    =(\varphi_{\rm ext},\bm u_{\rm ext}).
\]
By weak lower semicontinuity and the uniform
bounds on the extended data,
\eqref{eq-w2p-mixed-ext} passes to the limit.
Restricting the estimate to $\Omega$ and
the outlet trace to $\Sigma_2$ yields
\eqref{eq-w-2-p}.

This completes the proof of Proposition~\ref{prop-w-2-p}.
\end{proof}
	
	The proof also gives the following mixed-norm form of the estimate.  We
	record it separately because retaining the \(L^2\) norms in its last
	lines is important in the nonlinear iteration.
	\begin{corollary}\label{cor-w-2-p-mixed}
		Under the assumptions of Proposition~\ref{prop-w-2-p}, it holds that
		\begin{align*}
			&\ep^2\|\nabla\varphi\|_{0,p;\Omega}
			+\ep^{2+\frac2p}(2\mu+\nu)^{\frac1p}
			\|\pt_2\varphi(1,\cdot)\|_{0,p;\Sigma_2}
			+\ep^4\mu\|\bm u\|_{2,p;\Omega}\\
		\leq{}&C\ep^{-1}\|\varphi_{\rm in}\|_{1,p;\Sigma_1}
			+C\mu\ep^4\left(
			\|\gtil\|_{0,p;\Omega}+\|\Ftil\|_{0,p;\Omega}\right)\\
			&+C\ep^4(1+\mu\ep^2)\|\pt_2\gtil\|_{0,p;\Omega}
			+C\left(1+C(\mu)\ep^{\frac4p-1}\right)
			\left((\ep^2+\mu^{-\frac12})\|\gtil\|_{0,2;\Omega}
			+\mu^{-\frac12}\|\Ftil\|_{0,2;\Omega}\right.\\
			&\hspace{8em}\left.
			+\ep^2(\ep^2+\mu^{-\frac12})
			\|\pt_2\gtil\|_{0,2;\Omega}
			+\ep^{-1}\mu^{-\frac12}
			\|\varphi_{\rm in}\|_{1,2;\Sigma_1}\right),
		\end{align*}
		where \(C\) is a positive constant independent of \(\ep\), while the positive constant \(C(\mu)\) is allowed to depend on the viscosity coefficient \(\mu\).
	\end{corollary}
   \begin{proof}
    This follows by restricting the limiting form
    of \eqref{eq-w2p-mixed-ext} to $\Omega$ and $\Sigma_2$.
\end{proof}
\section{Nonlinear Problem}\label{sect-nonlinear}
	In this section we prove the main result, Theorem~\ref{thm-main}, via a fixed point argument.

    Denote 
	\begin{align*}
		\mathcal{X}={}&\{(\varphi,\bm u)|\,\varphi\in L^2(\Omega),\ \bm u\in H^1(\Omega)\},\qquad\|(\varphi,\bm u)\|_{\mathcal{X}}\triangleq\|\varphi\|_{0,2;\Omega}+\|\bm u\|_{1,2;\Omega},\\
		\mathcal{Y}={}&\{(\varphi,\bm u)|\,\varphi\in W^{1,p}(\Omega),\ \bm u\in W^{2,p}(\Omega)\},\qquad\|(\varphi,\bm u)\|_{\mathcal{Y}}\triangleq\|\varphi\|_{1,p;\Omega}+\ep^2\|\bm u\|_{2,p;\Omega},
	\end{align*}
	and introduce the closed affine subspace
    \begin{equation*}
        \mathcal{Y}_{\rm ad}=\{(\varphi,\bm u)\in\mathcal{Y}:\;\varphi|_{\Sigma_1}=\varphi_{\rm in},\ \bm u=0\ \hbox{on }\Sigma_i\ (i=1,2),\ \bm u^{(2)}=0,\ \pt_2\bm u^{(1)}=0\ \hbox{on }\Sigma_0\}.
    \end{equation*}
		Set
	\begin{equation}\label{eq-fixed-point-set}
		\begin{aligned}
		\mathcal{K}_{M,\ep}=\bigl\{(\varphi,\bm u)\in\mathcal{Y}_{\rm ad}:\;&
		\|(\varphi,\bm u)\|_{\mathcal X}\leq M,\\
		&\|\bm u\|_{0,p;\Omega}+\ep^2\|\bm u\|_{1,p;\Omega}\leq M,\qquad
		\ep^2\|\varphi\|_{1,p;\Omega}
		+\ep^4\|\bm u\|_{2,p;\Omega}\leq M\bigr\}.
		\end{aligned}
	\end{equation}

By the two-dimensional Gagliardo--Nirenberg inequalities,
the bounds in \eqref{eq-fixed-point-set} imply
\begin{equation}\label{eq-fixed-point-interpolation}
    \begin{aligned}
        \|\varphi\|_{0,p;\Omega}
        &\leq C\|\varphi\|_{0,2;\Omega}^{\frac{p}{2(p-1)}}
        \|\varphi\|_{1,p;\Omega}^{\frac{p-2}{2(p-1)}}
        \leq C(M)\ep^{-\frac{p-2}{p-1}},\\
        \|\bm u\|_{0,p;\Omega}
        &\leq C\|\bm u\|_{1,2;\Omega}\leq CM,\qquad
        \|\bm u\|_{1,p;\Omega} \leq C\|\bm u\|_{1,2;\Omega}^{\frac{p}{2(p-1)}}
        \|\bm u\|_{2,p;\Omega}^{\frac{p-2}{2(p-1)}}
        \leq C(M)\ep^{-\frac{2(p-2)}{p-1}}.
    \end{aligned}
\end{equation} In particular,
	\[
		\ep^2\|\bm u\|_{1,p;\Omega}
		\leq C(M)\ep^{\frac{2}{p-1}}.
	\]
    The embedding \(\mathcal Y\hookrightarrow\mathcal X\) is compact.
    To prove closedness, let \((\varphi_j,\bm u_j)\in\mathcal K_{M,\ep}\)
    converge to \((\varphi,\bm u)\) in \(\mathcal X\). For fixed \(\ep\),
    the sequence is bounded in \(W^{1,p}(\Omega)\times W^{2,p}(\Omega)\),
    so, after taking a subsequence,
    \[
        \varphi_j\rightharpoonup\varphi\quad\text{in }W^{1,p}(\Omega),\qquad
        \bm u_j\rightharpoonup\bm u\quad\text{in }W^{2,p}(\Omega).
    \]
    Weak lower semicontinuity preserves the first and third bounds in
    \eqref{eq-fixed-point-set}. Applying \eqref{eq-fixed-point-interpolation}
    to velocity differences gives \(\bm u_j\to\bm u\) strongly in
    \(W^{1,p}(\Omega)\), preserving the middle bound. The continuous
    trace maps and the weak convergence above preserve
    \[
        \varphi|_{\Sigma_1}=\varphi_{\rm in},\qquad
        \bm u=0\ \text{on }\Sigma_i\ (i=1,2),\qquad
        u^{(2)}=\pt_2u^{(1)}=0\ \text{on }\Sigma_0.
    \]
    In particular, the trace maps
\[
u\mapsto u^{(2)}|_{\Sigma_0}
\quad\text{and}\quad
u\mapsto \partial_2u^{(1)}|_{\Sigma_0}
\]
are continuous from $W^{2,p}(\Omega;\mathbb R^2)$
into $W^{2-1/p,p}(\Sigma_0)$ and
$W^{1-1/p,p}(\Sigma_0)$, respectively.
Hence, both free-slip conditions
are preserved under weak convergence
in $W^{2,p}$. Thus, \(\mathcal K_{M,\ep}\) is closed in the Banach space
    \(\mathcal X\), and
    \((\mathcal K_{M,\ep},\|\cdot\|_{\mathcal X})\) is complete.
	The set is also nonempty for all sufficiently small \(\ep\).  Indeed, a
	bounded right inverse of the trace on \(\Sigma_1\), applied to
	\(\varphi_{\rm in}\), together with the zero velocity, belongs to
	\(\mathcal Y_{\rm ad}\). Moreover, condition (ii) of Theorem~\ref{thm-main} and \eqref{eq-varphi-in} give
	\(\|\varphi_{\rm in}\|_{1,p;\Sigma_1}\leq\ep^2\), so all three
	bounds in \eqref{eq-fixed-point-set} hold after reducing \(\ep\).

    For a fixed \((\phitil,\util)\in\mathcal K_{M,\ep}\), let
    \begin{equation*}
           \uha
        =\ubar+\sum_{k=1}^4\ep^{2k}\bm u_{2k}+\ep^8\util,\qquad
        \gtil=-\ep^{-2}g(\phitil,\util),\qquad
        \Ftil=-\ep^{-2}\bm F(\phitil,\util).
    \end{equation*}
 We denote by $(\varphi,\bm u)$ the unique
strong solution of \eqref{eq-full-linear-original}
with $h=\gtil$, $\bm H=\Ftil$. The goal is to show that \((\varphi,\bm u)\in\mathcal K_{M,\ep}\) for suitable \(M\) and sufficiently small \(\ep\).

	\subsection{Uniform boundedness}

	\begin{lemma}\label{lem-uniform-bound}
		There exists \(\mu_4>0\) such that, for each fixed
		\(\mu>\mu_4\), one can choose \(M=M(\mu,\nu)>1\) and
		\(\ep_4=\ep_4(\mu,\nu ,M)>0\), so that for every
		\((\phitil,\util)\in\mathcal K_{M,\ep}\), the unique strong solution
		\((\varphi,\bm u)\) of \eqref{eq-full-linear-original} belongs to
		\(\mathcal K_{M,\ep}\), whenever
		\(0<\ep<\ep_4\). 
	\end{lemma}
	\begin{proof}
		For \((\phitil,\util)\in\mathcal K_{M,\ep}\), Sobolev embedding and
		\eqref{eq-g-F} give
		\begin{equation}\label{eq-source-term-p}
			\begin{aligned}
			\ep^{-2}\|g(\phitil,\util)\|_{0,p;\Omega}
			&\leq C\left(1+\|\phitil\|_{0,p;\Omega}
			+\|\util\|_{0,p;\Omega}
			+\ep^6\|\phitil\|_{1,p;\Omega}\|\util\|_{1,p;\Omega}
			+\ep^8\|\phitil\|_{0,p;\Omega}\right),
			\\
			\ep^{-2}\|g(\phitil,\util)\|_{1,p;\Omega}
			&\leq C\left(1+\|\phitil\|_{1,p;\Omega}
			+\|\util\|_{1,p;\Omega}
			+\ep^6\|\phitil\|_{1,p;\Omega}\|\util\|_{2,p;\Omega}
			+\ep^8\|\phitil\|_{1,p;\Omega}\right),\\
			\ep^{-2}\|\bm F(\phitil,\util)\|_{0,p;\Omega}
			&\leq C\Bigl[1+\ep^2+\ep^{10}
			(\|\phitil\|_{1,p;\Omega}+\|\util\|_{1,p;\Omega})
			+\|\phitil\|_{0,p;\Omega}+\|\util\|_{1,p;\Omega}\\
			&\qquad+\ep^8\bigl(\|\phitil\|_{1,p;\Omega}\|\util\|_{1,p;\Omega}
			+\|\util\|_{1,p;\Omega}^2\bigr)
			+\ep^{16}\|\phitil\|_{1,p;\Omega}\|\util\|_{1,p;\Omega}^2\Bigr],
			\end{aligned}
		\end{equation}
	where we used \(\|\bm v\cdot\nabla\bm v\|_{0,p}
		\leq C\|\bm v\|_{1,p}^2\)  from
		\(W^{1,p}(\Omega)\hookrightarrow L^\infty(\Omega)\).
		Note that \((\varphi_2,\bm u_2)\) are uniformly
		bounded for large \(\mu\).  For each fixed \(\mu\), the remaining
		profiles are fixed smooth polynomials.  Hence, after reducing
		\(\ep_4(\mu,\nu,M)\), we may arrange
		\begin{equation}\label{eq-profile-coefficient-uniform}
			\ep^{-2}\left(
				\|\bm V^\ep-\bm u_0\|_{2,p;\Omega}
				+\|\Phi^\ep-1\|_{2,p;\Omega}\right)
                +\|\bm V^\ep\|_{2,p;\Omega}
				+\|\Phi^\ep\|_{2,p;\Omega}\leq C_*,
		\end{equation}
		where \(C_*\) is independent of both \(\ep\) and all sufficiently
		large \(\mu\).  For fixed large $\mu$, the higher-order profiles
$(\varphi_{2k},\bm u_{2k})$, $2\leq k\leq4$,
are controlled by reducing $\ep_4$, since their
contributions to \eqref{eq-profile-coefficient-uniform}
carry the factors $\ep^{2k-2}$. The remainders $\bm R_1,\bm R_2$
are bounded by a positive constant $C_0=C_0(\mu,\nu)$.

		Set
		\[
			h=-\ep^{-2}g(\phitil,\util),\qquad
			\bm H=-\ep^{-2}\bm F(\phitil,\util).
		\]
		The first and third bounds in \eqref{eq-fixed-point-set}, together
		with \eqref{eq-fixed-point-interpolation}--\eqref{eq-profile-coefficient-uniform}, imply
		\begin{equation}\label{eq-source-term-layered-1}
			\begin{aligned}
				\|h\|_{0,p;\Omega}
				&\leq C(\mu,\nu,M)\ep^{-\frac{p-2}{p-1}},\\
				\|\pt_2h\|_{0,p;\Omega}
				&\leq C(\mu,\nu,M)\ep^{-2},\qquad
				\|\bm H\|_{0,p;\Omega} \leq C(\mu,\nu,M)\ep^{-\frac{2(p-2)}{p-1}},
			\end{aligned}
		\end{equation}
        and
        \begin{equation}\label{eq-source-term-layered-2}
			\begin{aligned}
				\|h\|_{0,2;\Omega}+\|\bm H\|_{0,2;\Omega}
				&\leq C_0(\mu,\nu)+C_*M
				+C(\mu,\nu)
				\left(\ep^2M+\ep^4M^2+\ep^{10}M^3\right),\\
				\ep^2\|\pt_2h\|_{0,2;\Omega}
				&\leq C_*M+C_0(\mu,\nu)\ep^2 +C(\mu,\nu)
				\left(\ep^2M+\ep^2M^2\right).
			\end{aligned}
		\end{equation} 
        Indeed, \eqref{eq-fixed-point-set} and \eqref{eq-fixed-point-interpolation} 
 give
\[
    \|\phitil\|_{0,p;\Omega}
    \leq C(M)\ep^{-\frac{p-2}{p-1}},
    \qquad
    \|\util\|_{1,p;\Omega}
    \leq C(M)\ep^{-\frac{2(p-2)}{p-1}}.
\]
By $W^{1,p}\hookrightarrow L^\infty$, we have
\[
    \ep^6\|\phitil\|_{1,p}\|\util\|_{1,p}
    \leq C(M)\ep^{\frac{2p}{p-1}},
    \qquad
    \ep^6\|\phitil\|_{1,p}\|\util\|_{2,p}
    \leq M^2.
\]
The remaining higher-order terms are controlled
using their positive powers of $\ep$, together with \eqref{eq-source-term-p}, yielding \eqref{eq-source-term-layered-1}. Furthermore, the first inequality in \eqref{eq-source-term-layered-2}
follows from the $L^2$ bounds in
\eqref{eq-fixed-point-set}. Differentiating
$g$ in \eqref{eq-g-F} and using
\eqref{eq-fixed-point-set} and
\eqref{eq-profile-coefficient-uniform}
gives the second inequality.

		Now, we note that
		\[
			\left\|\ubar+\bm V^\ep+\ep^8\util
			-\bm u_0\right\|_{2,p;\Omega}
			\leq C_*\ep^2+C\ep^{10}
			+M\ep^4
			\leq (C_*+2)\ep^2,
		\]
		where in the last inequality we have reduced \(\ep_4\) so that
		\(M\ep^2+C\ep^8\leq1\).  Thus, the constant
		\(\fa=C_*+2\) in the linear estimates is independent of \(M\) and
		of large \(\mu\). Thus, Proposition~\ref{prop-full-linear-H2-original}--\ref{prop-w-2-p}, and Corollary
\ref{cor-w-2-p-mixed} apply. Combining \eqref{eq-full-linear-original-low-estimate}
and \eqref{eq-source-term-layered-2} with
$\|\varphi_{\rm in}\|_{1,2;\Sigma_1}
\leq \ep^2$, we obtain
\begin{equation}\label{eq-self-map-low}
   \|(\varphi,\bm u)\|_{\mathcal X}
        \leq
        CC_*\mu^{-\frac12}M
        +C_0(\mu,\nu)\mu^{-\frac12}
        +C(\mu,\nu,M)\ep^2
        +C\ep\mu^{-\frac12}.
\end{equation}

		Next, Corollary \ref{cor-w-2-p-mixed},
		\eqref{eq-source-term-layered-1}, and
		\(\|\varphi_{\rm in}\|_{1,p;\Sigma_1}
		\leq\ep^2\) give
		\begin{equation}\label{eq-self-map-high}
			\ep^2\|\nabla\varphi\|_{0,p;\Omega}
			+\ep^4\mu\|\bm u\|_{2,p;\Omega}
			\leq C\ep
			+CC_*\mu^{-\frac12}M
			+C_0(\mu,\nu)\mu^{-\frac12}
			+C(\mu,\nu,M)
			\left(\ep^{\frac4p-1}+\ep^{\frac{2}{p-1}}\right).
		\end{equation}
        Since \(2<p<4\), it holds that
        \[
            \frac4p-1>0,\qquad \frac{2}{p-1}>0.
        \]
        
Let $C_{\rm E}\geq1$ be sufficiently large
for the inlet-trace Poincar\'e inequality
\begin{equation}\label{eq-fixed-point-density-trace}
    \|\varphi\|_{1,p;\Omega}
    \leq C_{\rm E}\bigl(
    \|\nabla\varphi\|_{0,p;\Omega}
    +\|\varphi_{\rm in}\|_{1-1/p,p;\Sigma_1}
    \bigr).
\end{equation}
By condition (ii) of Theorem~\ref{thm-main}
and \eqref{eq-varphi-in}, \(C_{\rm E}\ep^2
    \|\varphi_{\rm in}\|_{1-1/p,p;\Sigma_1}
    \leq CC_{\rm E}\ep^4\).

    At this stage, enlarge $\mu_4$, independently of $M$,
so that
\[
    CC_*\mu^{-\frac12}
    \leq \frac{1}{8C_{\rm E}}
    \qquad \text{for }\mu>\mu_4.
\]
Then, for each fixed $\mu>\mu_4$, choose
$M=M(\mu,\nu)>1$ such that
\[
    C_0(\mu,\nu)\mu^{-\frac12}
    \leq \frac{M}{8C_{\rm E}}.
\]
Finally, reduce $\ep_4(\mu,\nu,M)$
so that the sum of the $\ep$-dependent terms
in each of \eqref{eq-self-map-low} and
\eqref{eq-self-map-high} is at most
$M/(8C_{\rm E})$, and
$CC_{\rm E}\ep^4\leq M/8$, which is possible since $2<p<4$.

Combining \eqref{eq-self-map-low}--\eqref{eq-fixed-point-density-trace},
and using $\mu>1$, we obtain
\[
    \|(\varphi,\bm u)\|_{\mathcal X}
    \leq\frac{M}{2C_{\rm E}},\qquad
    \ep^2\|\varphi\|_{1,p;\Omega}
    +\ep^4\|\bm u\|_{2,p;\Omega}
    \leq\frac M2.
\]

		It remains to verify the middle line of
		\eqref{eq-fixed-point-set}.  From \eqref{eq-self-map-low} and the preceding
		parameter choices, we have
		\(\|\bm u\|_{0,p;\Omega}\leq M/2\).  Applying the velocity
		interpolation inequality in \eqref{eq-fixed-point-interpolation} gives
		\[
			\ep^2\|\bm u\|_{1,p;\Omega}
			\leq C(M)\ep^{\frac{2}{p-1}}.
		\]
		A final reduction of \(\ep_4\) makes this quantity at most \(M/2\), guaranteeing \((\varphi,\bm u)\in\mathcal K_{M,\ep}\).

        The proof is complete.
	\end{proof}

	\subsection{Contraction in the low-order norm}
	
We now prove that the map is a contraction on $\mathcal K_{M,\ep}$.

	\begin{lemma}\label{lem-nonlinear-difference-source}
		Let \((\phitil,\util),(\phitil',\util')\in
		\mathcal K_{M,\ep}\), and put
        \[\delta\phitil=\phitil-\phitil', \qquad
		   \delta\util=\util-\util'.
        \] 
         Let
		\((\varphi,\bm u)\) and \((\varphi',\bm u')\) be the corresponding
		solutions of \eqref{eq-full-linear-original}, and set
		\[
			\delta g=g(\phitil,\util)-g(\phitil',\util'),
			\qquad
			\delta\bm F=\bm F(\phitil,\util)-\bm F(\phitil',\util').
		\]
		If \(0<\ep<\ep_4\), then
		\begin{align}
			\ep^{-2}\|\delta g\|_{0,2;\Omega}
			+\ep^{-2}\|\delta\bm F\|_{0,2;\Omega}
			&\leq\left(C_*+C(\mu,\nu,M)\ep^2\right)
			\bigl(\|\delta\phitil\|_{0,2;\Omega}
			+\|\delta\util\|_{1,2;\Omega}\bigr),
			\label{eq-difference-source-estimate}\\
			\ep^6\|\delta\util\cdot\nabla\varphi'\|_{0,2;\Omega}
			&\leq C(M)\ep^4\|\delta\util\|_{1,2;\Omega}.
			\label{eq-difference-transport-estimate}
		\end{align}
			\end{lemma}
	\begin{proof}
    Since $\bm R_1$ and $\bm R_2$ are independent
    of \((\phitil,\util),(\phitil',\util')\), they cancel when taking differences.
    By \eqref{eq-g-F}, 
    \begin{equation*}
         \delta g=
            \delta\phitil\,\di\bm V^\ep
            +\nabla\Phi^\ep\cdot\delta\util
            +\delta\phitil\,\di\ubar+\ep^8\bigl(
            \delta\phitil\,\di\util
            +\phitil'\di\delta\util
            \bigr).
    \end{equation*} 
    Since $\di\bm u_0=0$,
    \eqref{eq-profile-coefficient-uniform} gives
    \[
        \|\di\bm V^\ep\|_{1,p;\Omega}
        +\|\nabla\Phi^\ep\|_{1,p;\Omega}
        \leq C_*\ep^2,
    \]
    which, together with
    $\|\ubar\|_{2,p;\Omega}
    \leq C\ep^{10}$,
    \eqref{eq-fixed-point-set}, and
    $W^{1,p}\hookrightarrow L^\infty$, yields
    \[
        \ep^{-2}\|\delta g\|_{0,2;\Omega}
        \leq
        \left(C_*+C(\mu,\nu,M)\ep^2\right)
        \|(\delta\phitil,\delta\util)\|_{\mathcal X}.
    \]

By \eqref{eq-fixed-point-set}, \eqref{eq-profile-coefficient-uniform}, $W^{1,p}(\Omega)\hookrightarrow L^\infty(\Omega)$, 
$H^1(\Omega)\hookrightarrow L^{\frac{2p}{p-2}}(\Omega)$,
and $\|\ubar\|_{2,p;\Omega}\leq C\ep^{10}$, we obtain
\[
    \ep^{-2}\|\delta\bm{\LL}_2\|_{0,2;\Omega} \leq C_*
        \|(\delta\phitil,\delta\util)\|_{\mathcal X},\qquad
        \ep^{-2}\|\delta\bm{\QQ}_2\|_{0,2;\Omega} \leq C(\mu,\nu,M)\ep^2
        \|(\delta\phitil,\delta\util)\|_{\mathcal X},
\]
which leads to
\eqref{eq-difference-source-estimate}.

    Finally, by H\"older's inequality,
    $H^1(\Omega)\hookrightarrow
    L^{\frac{2p}{p-2}}(\Omega)$, and
    \eqref{eq-fixed-point-set},
    \[
        \ep^6
            \|\delta\util\cdot\nabla\varphi'\|_{0,2;\Omega}
            \leq C\ep^6
            \|\delta\util\|_{1,2;\Omega}
            \|\nabla\varphi'\|_{0,p;\Omega}
            \leq C(M)\ep^4
            \|\delta\util\|_{1,2;\Omega},
    \]
    giving \eqref{eq-difference-transport-estimate}.
\end{proof}

\begin{lemma}\label{lem-contraction}
    After increasing $\mu_4$ and decreasing $\ep_4$
    if necessary, let
    $(\phitil,\util),\allowbreak(\phitil',\util')\in\mathcal K_{M,\ep}$,
    and denote by $(\varphi,\bm u)$ and
    $(\varphi',\bm u')$ the corresponding solutions
    of \eqref{eq-full-linear-original}. Then
    \[
        \|(\varphi-\varphi',\bm u-\bm u')\|_{\mathcal X}
        \leq\frac12
        \|(\phitil-\phitil',\util-\util')\|_{\mathcal X}.
    \]
\end{lemma}
	\begin{proof}		
Set \(\delta\varpi=\varpi-\varpi'\) with \(\varpi\in\{\phitil,\,\util,\,\varphi,\,\bm u\}\).
		Subtracting the first equations of
\eqref{eq-full-linear-original}
for \((\phitil,\util),\,(\phitil',\util')\), we obtain
		\begin{equation}\label{eq-difference-fixed-point}
			\begin{aligned}
				(\ubar+\bm V^\ep+\ep^8\util)\cdot\nabla\delta\varphi
				+\Phi^\ep\di\delta\bm u
				={}&-\delta g-\ep^8
				\delta\util\cdot\nabla\varphi',\\
				\ep^2\Up\pt_1\delta\bm u+\nabla\delta\varphi
				-\ep^2\mu\Delta\delta\bm u
				-\ep^2(\mu+\nu)\nabla\di\delta\bm u
				={}&-\delta\bm F.
			\end{aligned}
		\end{equation}
		In addition, \(\delta\varphi\) and \(\delta\bm u\) satisfy homogeneous boundary data. 

Since $(\delta\varphi,\delta\bm u)\in
H^1(\Omega)\times H^2(\Omega)$ is already a
strong solution, the low-order estimate
\eqref{eq-full-linear-original-low-estimate}
applies to the $L^2$ source terms
\[
h=-\ep^{-2}\delta g
-\ep^6\delta\util\cdot\nabla\varphi',
\qquad
\bm H=-\ep^{-2}\delta\bm F,
\]
as its proof does not require derivatives of
$\gtil$. Consequently,
\[
\|(\delta\varphi,\delta\bm u)\|_{\mathcal X}
\le C(\ep^2+\mu^{-1/2})\|h\|_{0,2;\Omega}
+C\mu^{-1/2}\|\bm H\|_{0,2;\Omega}.
\]
Combining this with
\eqref{eq-difference-source-estimate} and
\eqref{eq-difference-transport-estimate}, we obtain

\[
  \|(\delta\varphi,\delta\bm u)\|_{\mathcal X}
        \leq
        C(\ep^2+\mu^{-1/2})
        \left(C_*+C(\mu,\nu,M)\ep^2\right)
               \|(\delta\phitil,\delta\util)\|_{\mathcal X}.
\]
 
		Enlarging \(\mu_4\) so that \(CC_*\mu^{-1/2}\leq1/4\), if necessary, for each fixed \(\mu>\mu_4\) and the resulting \(M\), a further
		reduction of \(\ep_4(\mu,\nu,M)\) implies
        \[
            C(\ep^2+\mu^{-1/2})
            \bigl(C_*+C(\mu,\nu,M)\ep^2\bigr)
            \leq\frac14+\frac14=\frac12.
        \]
        The proof is complete.
	\end{proof}

	It follows from Section \ref{sect-linear} that each
	$(\phitil,\util)\in\mathcal K_{M,\ep}$ determines a unique strong
	solution $(\varphi,\bm u)$ of \eqref{eq-full-linear-original}.  Lemma
	\ref{lem-uniform-bound} and preservation of the boundary conditions
	therefore yield the map
\begin{equation}\label{eq-map-F}
    \mathcal F:\mathcal K_{M,\ep} \rightarrow\mathcal K_{M,\ep},\qquad
    (\phitil,\util) \mapsto(\varphi,\bm u).
\end{equation}

    \begin{corollary}\label{cor-perturbative-uniqueness}
        Under the parameter choices of Lemma \ref{lem-contraction}, if
        \((\varphi_i,\bm u_i)\in\mathcal K_{M,\ep}\), \(i=1,2\), are
        strong solutions of \eqref{eq-nonlinear}, then
        \((\varphi_1,\bm u_1)=(\varphi_2,\bm u_2)\).
    \end{corollary}
    \begin{proof}
        By uniqueness for the frozen linear problem, both pairs are
        fixed points of \(\mathcal F\) in \eqref{eq-map-F}. Lemma
        \ref{lem-contraction} gives
        \begin{equation*}
            \|(\varphi_1-\varphi_2,\bm u_1-\bm u_2)\|_{\mathcal X} =\|\mathcal F(\varphi_1,\bm u_1)-\mathcal F(\varphi_2,\bm u_2)\|_{\mathcal X}
            \leq\frac12
            \|(\varphi_1-\varphi_2,\bm u_1-\bm u_2)\|_{\mathcal X}.
        \end{equation*}
        Hence, the two pairs coincide.
    \end{proof}

	We are in a position to prove the main theorem.
	
\begin{proof}[Proof of Theorem~\ref{thm-main}]
    Based on Lemmas \ref{lem-uniform-bound} and
    \ref{lem-contraction}, Banach's fixed-point theorem yields a unique fixed point
    $(\varphi,\bm u)\in\mathcal K_{M,\ep}$ of the map \eqref{eq-map-F}, where $M$ is a suitable positive constant independent of $\ep$. The fixed point $(\varphi,\bm u)$ indeed solves the system \eqref{eq-nonlinear}. Setting
    \[
         \rho^\ep=\Phi^\ep+\ep^8\varphi,
        \qquad
       \bm U^\ep=\bm V^\ep+\ubar+\ep^8\bm u,
    \]
    we obtain a strong solution \((\rho^\ep,\bm U^\ep)\) to \eqref{eq-3DCNS}. The uniqueness of the strong solution \((\rho^\ep,\bm U^\ep)\) is guaranteed by the Corollary~\ref{cor-perturbative-uniqueness}. Noting that \(\|\ubar\|_{2,p;\Omega}\leq C\ep^{10}\), the estimate \eqref{main-estimate-1} follows from \eqref{eq-fixed-point-set} and \eqref{eq-profile-coefficient-uniform}.  It remains to show \eqref{main-estimate-2}. Since \(\ep^4\|\bm u\|_{2,p;\Omega}+\ep^2\|\varphi\|_{1,p;\Omega} \leq M\), it is obtained from the \eqref{eq-expansion-0} that  
    \[
        \begin{aligned}
            &\left\|
            \frac{\bm U^\ep-\bm u_0}{\ep^2}
            -\bm u_2
            \right\|_{2,p;\Omega}
            +\left\|
            \frac{\rho^\ep-1}{\ep^2}
            -\varphi_2
            \right\|_{1,p;\Omega}\\
            &\qquad\leq
            C\ep^2
            +\ep^{-2}\|\ubar\|_{2,p;\Omega}
            +\ep^6\|\bm u\|_{2,p;\Omega}
            +\ep^6\|\varphi\|_{1,p;\Omega}
            \leq
            C\ep^2+C\ep^8
            +M(\ep^2+\ep^4)
            \leq C\ep^2.
        \end{aligned}
    \]

    The proof is complete.
\end{proof}

	\appendix
	\section{Solutions to linear systems for the lower orders}\label{app-A}

			\begin{lemma}\label{lem-lower-order}
		There exist $(\varphi_{2k},\bm u_{2k})$, $k=1,\,2,\,3,\,4$ so that
		\begin{equation*}
					\sum_{\substack{0\leq k,\,l\leq m\\
		k+l=m}}\di(\varphi_{2k}\bm u_{2l})=0,
		\end{equation*}
		and
		\begin{equation*}
			 \nabla\varphi_{2m}
- \mu\Delta\bm u_{2m-2} - (\mu+\nu)\nabla\di\bm u_{2m-2}
 + \sum_{\substack{i+j+l=m-1\\ i,j,l\ge 0}} \varphi_{2i}\bm u_{2j}\cdot \nabla\bm u_{2l} = \bm 0,
		\end{equation*}
			with 
			\begin{equation}\label{eq-expansion-boundary-condition}
			\bm u_{2k}^{(2)}(x_1,\pm1)=0,\quad \pt_2\bm u_{2k}^{(1)}(x_1,\pm1)=0,	\qquad\text{for }k=1,\,2,\,3,\,4.
			\end{equation}
					\end{lemma}
	\begin{proof}
		The equations are equivalent to 
		\begin{equation}\label{eq-lower-order-0}
			\begin{aligned}
				\nabla \varphi_2={}&\mu\Delta \bm u_0+(\mu+\nu)\nabla\di \bm u_0,\\
				\di \bm u_2={}&-\nabla\varphi_2\cdot\bm u_0,\qquad
				\nabla\varphi_4={} \mu\Delta \bm u_2+(\mu+\nu)\nabla\di \bm u_2-\bm u_2\cdot\nabla\bm u_0-\bm u_0\cdot\nabla\bm u_2,\\
			\di \bm u_4={}&-\nabla\varphi_2\cdot\bm u_2-\nabla\varphi_4\cdot\bm u_0-\varphi_2\di \bm u_2,\\
			\nabla \varphi_6={}&\mu\Delta \bm u_4+(\mu+\nu)\nabla\di \bm u_4-\bm u_4\cdot\nabla\bm u_0-\bm u_2\cdot\nabla\bm u_2
			-\bm u_0\cdot\nabla\bm u_4
			-\varphi_2\bm u_2\cdot\nabla\bm u_0
			-\varphi_2\bm u_0\cdot\nabla\bm u_2,\\
			\di \bm u_6={}&-\nabla\varphi_2\cdot\bm u_4-\nabla\varphi_4\cdot\bm u_2-\nabla\varphi_6\cdot\bm u_0-\varphi_4\di \bm u_2-\varphi_2\di \bm u_4, \\
			 \nabla\varphi_8={}&\mu\Delta\bm u_6+(\mu+\nu)\nabla\di \bm u_6
			-\left(\bm u_0\cdot\nabla\bm u_6+\bm u_6\cdot\nabla\bm u_0\right)-\left(\bm u_2\cdot\nabla\bm u_4+\bm u_4\cdot\nabla\bm u_2\right)\\
			&-\varphi_2\left(\bm u_0\cdot\nabla\bm u_4+\bm u_2\cdot\nabla\bm u_2+\bm u_4\cdot\nabla\bm u_0\right)-\varphi_4\left(\bm u_0\cdot\nabla\bm u_2+\bm u_2\cdot\nabla\bm u_0\right),\\
			\di \bm u_8={}&-\nabla\varphi_2\cdot\bm u_6-\nabla\varphi_4\cdot\bm u_4-\nabla\varphi_6\cdot\bm u_2-\nabla\varphi_8\cdot\bm u_0
			-\varphi_6\di \bm u_2-\varphi_4\di \bm u_4-\varphi_2\di \bm u_6.
			\end{aligned}
		\end{equation}
			For the first two equations of \eqref{eq-lower-order-0}, we rewrite them into 
		\begin{equation*}
			\nabla (\varphi_2-\Pbar)=
			\bm0,\qquad
			\di (\bm u_2+\varphi_2\bm u_0)=0.
		\end{equation*}
			Then, we take 
			\begin{equation*}
				\varphi_2=-\frac{3 \alpha  \mu  \Tf (x_1-2)}{2   (\alpha +3 \mu )},\qquad \bm u_2=-\varphi_2\bm u_0+(\mathfrak{a}_2(x_2)+x_1 \mathfrak{b}'_2(x_2),-\mathfrak{b}_2(x_2))^\top.
			\end{equation*}
			The third equation in \eqref{eq-lower-order-0} can be reformulated as 
			\begin{equation*}
				\nabla\left(\varphi_4-(\mu+\nu)\di \bm u_2\right)=\mu\Delta \bm u_2-\bm u_2\cdot\nabla\bm u_0-\bm u_0\cdot\nabla\bm u_2.
			\end{equation*}
			To obtain \(\varphi_4\), it is required that 
			\begin{equation*}
				\curl \left(\mu\Delta \bm u_2-\bm u_2\cdot\nabla\bm u_0-\bm u_0\cdot\nabla\bm u_2\right)=0,
			\end{equation*}
			which together with the boundary conditions 
			\begin{equation*}
				\bm u_{2}^{(2)}(x_1,\pm1)=0,\qquad \pt_2\bm u_{2}^{(1)}(x_1,\pm1)=0,
			\end{equation*}
			 lead to
			\begingroup\small
			\begin{align*}
				\mathfrak{a}_2(x_2)={}&\frac{3 \alpha ^2 \Tf^2 x_2^2 \left(-240 \mu  (\alpha +3 \mu )-15 \mu  \Tf \left(x_2^2-2\right)+2 \alpha  \Tf \left(x_2^4-5 x_2^2+7\right)\right)}{320 (\alpha +3 \mu )^3},\\
				\mathfrak{b}_2(x_2)={}&\frac{3 \alpha ^2 \mu  \Tf^2 x_2^3}{8 (\alpha +3 \mu )^2}-\frac{3 \alpha ^2 \mu  \Tf^2 x_2}{8 (\alpha +3 \mu )^2}.
			\end{align*} 
			\endgroup
			Thus,
			\begingroup\footnotesize
			\begin{align*}
				\bm u_2^{(1)}={}&\kern-3pt\frac{3 \alpha  \Tf^2 \left(\alpha  \Tf x_2^2 \left(2 \alpha  \left(x_2^4-5 x_2^2+7\right)-15 \mu  \left(x_2^2-2\right)\right)+80 \mu  (\alpha +3 \mu ) (\alpha  (x_1-3)+3 \mu  (x_1-2))\right)}{320 (\alpha +3 \mu )^3},\\
				\bm u_2^{(2)}={}&-\frac{3 \alpha ^2 \mu  \Tf^2 x_2 \left(x_2^2-1\right)}{8 (\alpha +3 \mu )^2},\\
			\varphi_4={}&-\frac{3 \alpha  \mu  \Tf^2 }{40 (\alpha +3 \mu )^3}\Big(\Tf x_1 \left(4 \alpha ^2+30 \alpha  \mu +45 \mu ^2\right)
			+15 (\alpha +3 \mu ) \left(-2 \mu  (\mu +\nu )+\alpha  \mu  \left(2 x_2^2-1\right)+\alpha  \nu  \left(x_2^2-1\right)\right)\Big).
			\end{align*}
			\endgroup
			
			The remaining profiles
$(\varphi_6,\bm u_4)$, $(\varphi_8,\bm u_6)$, and $\bm u_8$
are explicit polynomials in $(x_1,x_2)$ with coefficients depending
on $(\mu,\nu,\alpha,\Tf)$, and they can be obtained in a similar way. The details are omitted here for brevity.

			\end{proof}
	\section{Some Lemmas}

	\begin{theorem}\label{thm-shauder-fixed-point}
		Let \(T\) be a compact mapping of a Banach space \(\mathfrak{B}\) into itself, and
		suppose there exists a constant \(M\) such that
		\begin{equation*}
			\|x\|_{\mathfrak{B}} < M
		\end{equation*}
		for all \(x\in\mathfrak{B}\) and \(\sigma\in[0,1]\) satisfying \(x = \sigma Tx\). Then \(T\) has a fixed point. 
	\end{theorem}

	\begin{lemma}\label{lem-Bogovskij}
		Suppose that \(\mathfrak{D}\subset \R^d\) is starlike with respect to some ball inside, and that \(1<p<\infty\) and \(d\geq 2\). Then, there is a constant \(C>0\), depending only on \(d,\, p\), and \(\mathfrak{D}\), such that for any \(\mathfrak{h}\in L^p(\mathfrak{D})\) with \(\int_{\mathfrak{D}}\mathfrak{h}\dd \bm x=0\), there exists a vector field \(\bm \omega\in W_{0}^{1,p}(\mathfrak{D})\) satisfying
		\begin{equation}\label{eq-Bogovskij-1}
			\di \bm \omega= \mathfrak{h}, \quad
				\text{in }\mathfrak{D},\qquad
				\bm \omega= 0, \quad
				\text{on }\pt \mathfrak{D},
		\end{equation}
		and 
		\begin{equation}\label{eq-Bogovskij-2}
			\|\bm \omega\|_{1,p;\mathfrak{D}}\leq C\|\mathfrak{h}\|_{0,p;\mathfrak{D}}.
		\end{equation}
	\end{lemma}

\begin{lemma}[Generalized Stokes estimate on a rectangle]
\label{lem-generalized-stokes-H2}
Let
\[
    \mathcal R=(0,1)\times(-1,1),
\]
and denote
\[
    \Gamma_s=(0,1)\times\{-1,1\},
    \qquad
    \Gamma_D=\{0,1\}\times(-1,1).
\]
Let $\mu>0$, $\bm f\in L^2(\mathcal R;\mathbb R^2)$ and
$g\in H^1(\mathcal R)$. Suppose
$(\bm w,\pi)\in H^1(\mathcal R;\mathbb R^2)\times L^2(\mathcal R)$
is a weak solution of
\[
\left\{
\begin{aligned}
    -\mu\Delta\bm w+\nabla\pi&=\bm f,
        &&\text{in }\mathcal R,\\
    \di\bm w&=g,
        &&\text{in }\mathcal R,\\
    \bm w&=\bm0,
        &&\text{on }\Gamma_D,\\
    w^{(2)}=0,\qquad \pt_2w^{(1)}&=0,
        &&\text{on }\Gamma_s,
\end{aligned}
\right.
\]
where the free-slip condition on $\Gamma_s$ is understood in the
weak sense. Then
\[
    \bm w\in H^2(\mathcal R;\mathbb R^2),
    \qquad
    \pi\in H^1(\mathcal R)
\]
modulo an additive constant, and
\[
    \mu\|\bm w\|_{2,2;\mathcal R}
    +\inf_{b\in\mathbb R}\|\pi-b\|_{1,2;\mathcal R}
    \leq
    C\left(
        \|\bm f\|_{0,2;\mathcal R}
        +\mu\|g\|_{1,2;\mathcal R}
    \right),
\]
where \(C=C(\mathcal R)\).
\end{lemma}

\begin{proof}
Since $\bm w\cdot\bm n=0$ on $\partial\mathcal R$,
\[
    \int_{\mathcal R}g\,\dd\bm y
    =
    \int_{\partial\mathcal R}\bm w\cdot\bm n\,\dd s
    =0.
\]
Hence, Lemma \ref{lem-Bogovskij} is applicable. The standard energy estimate, the Bogovskii operator and the pressure
inf--sup inequality first give
\begin{equation}\label{eq-generalized-stokes-low-order}
    \mu\|\bm w\|_{1,2;\mathcal R}
    +\inf_{b\in\mathbb R}\|\pi-b\|_{0,2;\mathcal R}
    \leq
    C\left(
        \|\bm f\|_{0,2;\mathcal R}
        +\mu\|g\|_{0,2;\mathcal R}
    \right).
\end{equation}

Reflect $w^{(1)},\pi,g,f^{(1)}$ evenly and
$w^{(2)},f^{(2)}$ oddly across $y_2=\pm1$.
By the weak formulation, the reflected functions satisfy the same
Stokes system across the former slip boundaries. Hence, the horizontal
boundaries become interior interfaces, while the four original
corners become ordinary points on the flat Dirichlet boundaries
$y_1=0,1$.

We may therefore cover $\overline{\mathcal R}$ by finitely many
interior balls and flat-boundary half-balls. Applying the standard
interior and smooth-boundary $H^2$ regularity estimates for the Stokes
system, see \cite[Chapter IV, Section 4 and Theorem IV.5.1]{Galdi2011},
and using a partition of unity, we obtain
\begingroup\small
\[
\begin{aligned}
    \mu\|\bm w\|_{2,2;\mathcal R}
    +\inf_{b\in\mathbb R}\|\pi-b\|_{1,2;\mathcal R}
    \leq C\Big(
        \|\bm f\|_{0,2;\mathcal R}
        +\mu\|g\|_{1,2;\mathcal R}
        +\mu\|\bm w\|_{1,2;\mathcal R}
        +\inf_{b\in\mathbb R}\|\pi-b\|_{0,2;\mathcal R}
    \Big).
\end{aligned}
\]
\endgroup
Estimate \eqref{eq-generalized-stokes-low-order} completes the proof.
\end{proof}

\begin{lemma}[Estimates for the coordinate corrections]
        \label{lem-geometric-correction-basic}
        Assume \eqref{as:2}. For the input and output differences appearing
        in \eqref{eq-inner-geometric-difference}, the coordinate corrections satisfy
        \begin{equation}\label{eq-inner-geometric-source-bounds}
            \begin{aligned}
                \|\mathcal C_{\uha}[\delta\f\bm u]\|_{0,2;\Omega^*}
                &\leq C_{\fa}\ep^2\|\delta\f\bm u\|_{1,2;\Omega^*},\\
                \|\mathcal C_{\uha}[\delta\f\bm u]\|_{1,2;\Omega^*}
                &\leq C_{\fa}\ep^4\|\delta\f\bm u\|_{1,2;\Omega^*}+C_{\fa}\ep^2\|\delta\f\bm u\|_{2,2;\Omega^*},\\
                \|\mathcal M_{{\rm ve},\uha}[\delta\f\bm u]\|_{0,2;\Omega^*}
                &\leq C_{\fa}\ep^2(1+\mu+|\nu|)\|\delta\f\bm u\|_{2,2;\Omega^*},\\
                \|\mathcal M_{{\rm pr},\uha}[\delta\f\varphi]\|_{0,2;\Omega^*}
                &\leq C_{\fa}\ep^2\|\nabla\delta\f\varphi\|_{0,2;\Omega^*}.
            \end{aligned}
        \end{equation}
        With the weak test \(\Phi^\ep\delta\bm u\), we also have
        \begin{equation}\label{eq-geometric-correction-weak-bounds}
            \begin{aligned}
                \left|\langle\mathcal M_{{\rm pr},\uha}[\delta\f\varphi],\Phi^\ep\delta\bm u\rangle\right|
                &\leq C_{\fa}\ep^2\|\delta\f\varphi\|_{0,2;\Omega^*}
                \|\delta\bm u\|_{1,2;\Omega^*},\\
                \left|\langle\mathcal M_{{\rm ve},\uha}[\delta\f\bm u],\Phi^\ep\delta\bm u\rangle\right|
                &\leq C_{\fa}\ep^2(1+\mu+|\nu|)
                \|\delta\f\bm u\|_{1,2;\Omega^*}\|\delta\bm u\|_{1,2;\Omega^*}.
            \end{aligned}
        \end{equation}
        Viewed as elements of \(V^\star\), the corrections also satisfy
        \begin{equation}\label{eq-geometric-correction-dual-bounds}
            \|\mathcal M_{{\rm pr},\uha}[\delta\f\varphi]\|_{V^\star} \leq C_{\fa}\ep^2\|\delta\f\varphi\|_{0,2;\Omega^*},\qquad
                \|\mathcal M_{{\rm ve},\uha}[\delta\f\bm u]\|_{V^\star} \leq C_{\fa}\ep^2(1+\mu+|\nu|)
                \|\delta\f\bm u\|_{1,2;\Omega^*}.
        \end{equation}
        Here, \(C_{\fa}\) depends only on
        \(\fa,\Tf,\Omega^*\), and \(\uha\) remains fixed.
    \end{lemma}
    \begin{proof}
        By \eqref{eq-transformation-coefficient-bound}, we have 
		\begin{align*}
			\left\|\frac{\pt y_2}{\pt x_1}\right\|_{0,\infty;\Omega^*} +\left\|\frac{\pt y_2}{\pt x_2}-1\right\|_{0,\infty;\Omega^*}
			\leq{}&C_{\fa}\ep^2,\qquad
			\left\|\frac{\pt y_2}{\pt x_1}\right\|_{1,p;\Omega^*} +\left\|\frac{\pt y_2}{\pt x_2}-1\right\|_{1,p;\Omega^*} 
			\leq{} C_{\fa}\ep^2,\\
			\left\|\frac{\pt^2 y_2}{\pt x_1^2}\right\|_{0,p;\Omega^*}
			+\left\|\frac{\pt^2 y_2}{\pt x_2\pt x_1}\right\|_{0,p;\Omega^*} +\left\|\frac{\pt^2 y_2}{\pt x_2^2}\right\|_{0,p;\Omega^*} 
			\leq{}& C_{\fa}\ep^2.
		\end{align*}
	
		Recalling \eqref{eq-geometric-correction}, we have 
		\begin{align*}
			\|\mathcal C_{\uha}[\delta\f\bm u]\|_{0,2;\Omega^*}
			={}&\left\|-\Phi^\ep\left(
            \frac{\pt y_2}{\pt x_1}\pt_2\delta\f u^{(1)}
            +\left(\frac{\pt y_2}{\pt x_2}-1\right)\pt_2\delta\f u^{(2)}\right)\right\|_{0,2;\Omega^*}\\
            \leq{}&\|\Phi^\ep\|_{0,\infty;\Omega^*}
            \left\|\frac{\pt y_2}{\pt x_1}\right\|_{0,\infty;\Omega^*}\left\|\pt_2\delta\f u^{(1)}\right\|_{0,2;\Omega^*}\\
            &+\|\Phi^\ep\|_{0,\infty;\Omega^*}\left\|\frac{\pt y_2}{\pt x_2}-1\right\|_{0,\infty;\Omega^*}\left\|\pt_2\delta\f u^{(2)}\right\|_{0,2;\Omega^*}.
		\end{align*}
		Thus, by \eqref{eq-Phi-smallness}, 
		it follows that 
		\begin{equation*}
		\|\mathcal C_{\uha}[\delta\f\bm u]\|_{0,2;\Omega^*}\leq	C_{\fa}\ep^2\|\delta\f\bm u\|_{1,2;\Omega^*}.
		\end{equation*}
		
		Moreover, the product rule in the continuity correction gives, for \(j=1,2\), 
        \begin{align*}
            \pt_j \mathcal C_{\uha}[\delta\f\bm u]
            ={}&-\pt_j\Phi^\ep
            \frac{\pt y_2}{\pt x_1}\pt_2\delta\f u^{(1)}
            -\pt_j\Phi^\ep\left(\frac{\pt y_2}{\pt x_2}-1\right)\pt_2\delta\f u^{(2)}\\
            & -\Phi^\ep \pt_j\left(\frac{\pt y_2}{\pt x_1}\right)\pt_2\delta\f u^{(1)}
            -\Phi^\ep\frac{\pt y_2}{\pt x_1}\pt_{j2}\delta\f u^{(1)}\\
            &-\Phi^\ep\pt_j\left(\frac{\pt y_2}{\pt x_2}-1\right)\pt_2\delta\f u^{(2)}
            -\Phi^\ep\left(\frac{\pt y_2}{\pt x_2}-1\right)\pt_{j2}\delta\f u^{(2)}\\
			\coloneq{}&\sum_{i=1}^6 I_{g,\delta\f\bm u,i}.
        \end{align*}
 Then, we deduce from \eqref{eq-transformation-coefficient-bound},
 \eqref{eq-Phi-smallness}, and Sobolev's imbedding that
		\begin{align*}
		\|I_{g,\delta\f\bm u,1}\|_{0,2;\Omega^*}\leq{}&
			\|\pt_j\Phi^\ep\|_{0,\infty;\Omega^*}\left\|\frac{\pt y_2}{\pt x_1}\right\|_{0,\infty;\Omega^*}\|\delta\f u^{(1)}\|_{1,2;\Omega^*}
		\leq{} C_{\fa}\ep^4\|\delta\f u^{(1)}\|_{1,2;\Omega^*},\\
		\|I_{g,\delta\f\bm u,3}\|_{0,2;\Omega^*}\leq{}&\|\Phi^\ep\|_{0,\infty;\Omega^*}\left\|\pt_j\left(\frac{\pt y_2}{\pt x_1}\right)\right\|_{0,p;\Omega^*}\|\pt_2\delta\f u^{(1)}\|_{0,\frac{2p}{p-2};\Omega^*}
		\leq{} C_{\fa}\ep^2\|\delta\f u^{(1)}\|_{2,2;\Omega^*},\\
		\|I_{g,\delta\f\bm u,4}\|_{0,2;\Omega^*}\leq{}&\|\Phi^\ep\|_{0,\infty;\Omega^*}\left\|\frac{\pt y_2}{\pt x_1}\right\|_{0,\infty;\Omega^*}\|\pt_j\pt_2\delta\f u^{(1)}\|_{0,2;\Omega^*}
		\leq{} C_{\fa}\ep^2\|\delta\f u^{(1)}\|_{2,2;\Omega^*}.
		\end{align*}
		Treating \(I_{g,\delta\f\bm u,2},\,I_{g,\delta\f\bm u,5},\,I_{g,\delta\f\bm u,6}\) similarly, we obtain 
		\begin{equation*}
			 \|\mathcal C_{\uha}[\delta\f\bm u]\|_{1,2;\Omega^*}
                \leq C_{\fa}\ep^4\|\delta\f\bm u\|_{1,2;\Omega^*}+C_{\fa}\ep^2\|\delta\f\bm u\|_{2,2;\Omega^*}.
		\end{equation*}
		The last two estimates in \eqref{eq-inner-geometric-source-bounds} follow similarly from
\eqref{eq-geometric-correction}, \eqref{eq-transformation-coefficient-bound},
H\"older's inequality, and
\(H^1(\Omega^*)\hookrightarrow L^{2p/(p-2)}(\Omega^*)\).

		   \medskip 
        It remains to prove the weak estimates. Since
        \(\Phi^\ep\delta\bm u\in V\), we have
        \begin{align*}
            \left\langle
            \mathcal M_{{\rm pr},\uha}[\delta\f\varphi],
            \Phi^\ep\delta\bm u
            \right\rangle
			={}&
            -\int_{\Omega^*}
            \pt_2\delta\f\varphi
            \left[
            \frac{\pt y_2}{\pt x_1}
            \Phi^\ep\delta u^{(1)}
            +
            \left(\frac{\pt y_2}{\pt x_2}-1\right)
            \Phi^\ep\delta u^{(2)}
            \right]\dd\bm y\\
			={}&
            \int_{\Omega^*}
            \delta\f\varphi\,
            \pt_2\left[
            \frac{\pt y_2}{\pt x_1}
            \Phi^\ep\delta u^{(1)}
            +
            \left(\frac{\pt y_2}{\pt x_2}-1\right)
            \Phi^\ep\delta u^{(2)}
            \right]\dd\bm y,
        \end{align*}
        where we used the fact that the boundary term produced by integration in \(y_2\) vanishes, for 
        \[
            \frac{\pt y_2}{\pt x_1}=0,
            \qquad
            \delta u^{(2)}=0
            \qquad\text{on }\Sigma_0^*.
        \]
    
        Using H\"older's inequality,
        \(H^1(\Omega^*)\hookrightarrow
        L^{2p/(p-2)}(\Omega^*)\),
        \eqref{eq-transformation-coefficient-bound}, and
        \eqref{eq-Phi-smallness}, we obtain
        \begin{align*}
            &\left|
            \left\langle
            \mathcal M_{{\rm pr},\uha}[\delta\f\varphi],
            \Phi^\ep\delta\bm u
            \right\rangle
            \right|
            \leq
            C\|\delta\f\varphi\|_{0,2;\Omega^*}
            \left[
            \left(
            \left\|\pt_2\frac{\pt y_2}{\pt x_1}\right\|_{0,p;\Omega^*}
            +
            \left\|\pt_2\left(
            \frac{\pt y_2}{\pt x_2}-1
            \right)\right\|_{0,p;\Omega^*}
            \right)
            \|\Phi^\ep\delta\bm u\|_{0,\frac{2p}{p-2};\Omega^*}
            \right.\\
            &\hspace{10em}\left.
            +
            \left(
            \left\|\frac{\pt y_2}{\pt x_1}\right\|_{0,\infty;\Omega^*}
            +
            \left\|\frac{\pt y_2}{\pt x_2}-1\right\|_{0,\infty;\Omega^*}
            \right)
            \|\pt_2(\Phi^\ep\delta\bm u)\|_{0,2;\Omega^*}
            \right]\\
            &\quad\leq
            C_{\fa}\ep^2
            \|\delta\f\varphi\|_{0,2;\Omega^*}
            \|\delta\bm u\|_{1,2;\Omega^*}.
        \end{align*}
          
For the velocity correction, we integrate terms containing
\(\pt_{12}\delta\f\bm u\) by parts in \(y_1\); the boundary terms at
\(y_1=0,1\) vanish because the test trace is zero there.
Terms containing \(\pt_{22}\delta\f\bm u\) are integrated by parts in
\(y_2\). For the test \(\bm v=\Phi^\ep\delta\bm u\), the wall terms
vanish using \(v^{(2)}=0\), \(\pt_2\delta\f u^{(1)}=0\), and
\(\pt y_2/\pt x_1=0\) on \(\Sigma_0^*\), as appropriate to each term.
The remaining terms are estimated using
\eqref{eq-transformation-coefficient-bound} and \eqref{eq-Phi-smallness},
H\"older's inequality, and Sobolev embedding. Hence,
		\begin{equation*}
			 \left|
            \left\langle
            \mathcal M_{{\rm ve},\uha}[\delta\f\bm u],
            \Phi^\ep\delta\bm u
            \right\rangle
            \right|
            \leq
            C_{\fa}\ep^2(1+\mu+|\nu|)
            \|\delta\f\bm u\|_{1,2;\Omega^*}
            \|\delta\bm u\|_{1,2;\Omega^*}.
		\end{equation*}
               This proves \eqref{eq-geometric-correction-weak-bounds}.
        To establish the dual norms, take any \(\bm v\in V\). The same
        boundary cancellations give
        \begin{align*}
            \langle\mathcal M_{{\rm pr},\uha}[\delta\f\varphi],\bm v\rangle
            &=\int_{\Omega^*}\delta\f\varphi\,
            \pt_2\left[\frac{\pt y_2}{\pt x_1}v^{(1)}
            +\left(\frac{\pt y_2}{\pt x_2}-1\right)v^{(2)}\right]\dd\bm y,\\
            \left|\langle\mathcal M_{{\rm pr},\uha}[\delta\f\varphi],\bm v\rangle\right|
            &\leq C_{\fa}\ep^2\|\delta\f\varphi\|_{0,2;\Omega^*}
            \bigl(\|\nabla\bm v\|_{0,2;\Omega^*}
            +\|\bm v\|_{0,2p/(p-2);\Omega^*}\bigr)
            \leq C_{\fa}\ep^2\|\delta\f\varphi\|_{0,2;\Omega^*}
            \|\bm v\|_{1,2;\Omega^*}.
        \end{align*}
        For the velocity correction, integration of each second derivative
        once gives an \(L^\infty\) coefficient multiplying
        \(\nabla\delta\f\bm u\,\nabla\bm v\), or an \(L^p\) coefficient
        multiplying \(\nabla\delta\f\bm u\,\bm v\). The vertical test trace
        is zero; on the walls the transverse boundary terms vanish by
        \(v^{(2)}=0\), \(\pt_2\delta\f u^{(1)}=0\), and
        \(\pt y_2/\pt x_1=0\). Hence
        \[
            \left|\langle\mathcal M_{{\rm ve},\uha}[\delta\f\bm u],\bm v\rangle\right|
            \leq C_{\fa}\ep^2(1+\mu+|\nu|)\|\delta\f\bm u\|_{1,2;\Omega^*}
            \|\bm v\|_{1,2;\Omega^*}.
        \]
        Taking the supremum over tests with \(\|\bm v\|_{1,2;\Omega^*}=1\)
        proves \eqref{eq-geometric-correction-dual-bounds}.
    \end{proof}

	\begin{lemma}\label{lem-boundary-estimate}
		Assume that \(\bm x_0=(0,-1)\) and \(\qq=0\) on
        \[
            \{B_{\frac{r}{10}}(\bm x),\,\bm x\in(\pt B_{2r})^+(\bm x_0)\}.
        \]
        Then, for \(\qq\in H^1(B_{2r}^+(\bm x_0))\), \(\pt_1\qq,\,\bm R\in L^p(B_{2r}^+(\bm x_0))\), there exists a solution \(\bm W\) to \eqref{eq-lame-boundary}
which satisfies
		\begin{equation}\label{eq-lame-boundary}
			\mu\Delta \bm W+(\mu+\nu)\nabla\di \bm W= \nabla\qq+\bm R, \quad
				\text{in }B_{2r}^+(\bm x_0),\qquad
				\bm W= \bm 0, \quad
				\text{on }\mathfrak{T}_{2r}(\bm x_0).		
		\end{equation} 
		Moreover, as $\mu>\mu_2$, it holds that 
		\begin{equation}\label{eq-boundary-estimate-1}
			\begin{aligned}
				\|\pt_1\bm W\|_{1,p;(B_r^+(\bm x_0))}\leq{}& C\bigl(\|\qq(0,\cdot)\|_{1-\frac{1}{p},p;\mathfrak{T}_{2r}(\bm x_0)}+\|\bm R\|_{0,p;B_{2r}^+(\bm x_0)}
				+\|\pt_1\qq\|_{0,p;B_{2r}^+(\bm x_0)}\bigr),	\\
				\|{\rm curl\,}\bm W\|_{1,p;(B_r^+(\bm x_0))}
				\leq{}& C\bigl(\|\qq(0,\cdot)\|_{1-\frac{1}{p},p;\mathfrak{T}_{2r}(\bm x_0)}+\|\bm R\|_{0,p;B_{2r}^+(\bm x_0)}
				+\|\pt_1\qq\|_{0,p;B_{2r}^+(\bm x_0)}\bigr),\\\|\bm W\|_{1,2;B_{\frac{39}{20}r}^+(\bm x_0)}\leq{}& C(\|\qq\|_{0,2;B_{2r}^+(\bm x_0)}+\|\bm R\|_{0,2;B_{2r}^+(\bm x_0)}),
			\end{aligned}	
		\end{equation}
		where \(C=C(p,r,\mu_2)\).
	\end{lemma}
	\begin{proof}
		The first two estimates follow from
\cite[Lemma 2.9 and Corollary 2.10]{GuoJiangZhou2015},
applied to the same five-term Lam\'e construction.
The last \(H^1\) estimate is precisely the corresponding
\(L^2\)-based bound used in
\cite[(2.98)]{GuoJiangZhou2015}.
		Indeed, after enlarging \(\mu_2\), if necessary, we may
		assume that \(\mu_2\geq1+|\nu|\). Hence, for every \(\mu>\mu_2\),
		\[
			1\leq\frac{2\mu+\nu}{\mu}\leq3.
		\]
		Setting \(\bm Z=\mu\bm W\), we obtain the normalized Lam\'e system
		\[
			\Delta\bm Z+\frac{\mu+\nu}{\mu}\nabla\di\bm Z
			=\nabla\qq+\bm R.
		\]
		The constants in the kernel and elliptic estimates used in the cited
		proofs are therefore uniform for \(\mu>\mu_2\). Those estimates first
		give \eqref{eq-boundary-estimate-1} with its left-hand sides multiplied by
		\(\mu\); the stated bounds then follow from
		\(\mu^{-1}\leq\mu_2^{-1}\).
	\end{proof}

\section*{Acknowledgments}
The first author was supported by National Natural Science Foundation of China (Grant No. 12601407) and China Postdoctoral Science Foundation (Grant No. 2026M793363). The second author was supported by National Natural Science Foundation of China (Grant No. 12131007). The authors would like to appreciate Jie Kuang and Chunhui Zhou for helpful discussions. 

    \vspace{2ex}

    \textbf{Data and code availability} This article has no associated data.

\vspace{2ex}

\section*{Declarations} 
\textbf{Use of AI tools} The authors used AI tools to discuss wording
and presentation, refine the language of selected paragraphs, and
adapt the manuscript's LaTeX formatting to the SIAM template.
The authors assume responsibility for all content.
\vspace{1ex}

\textbf{Conflict of interest} The authors declare that there are no Conflict of interest.

\end{document}